\documentclass[a4paper,reqno,12pt]{amsart}
\usepackage[T1]{fontenc}
\usepackage{amsmath,mathtools,amssymb,mathptmx,fullpage}
\usepackage{microtype,xcolor}
\definecolor{ink}{RGB}{23,63,84}
\usepackage[colorlinks=true,linkcolor=ink,citecolor=ink,urlcolor=ink,
 pdftitle={Critical Besov data and sharp decay for the full compressible Navier--Stokes equations with vacuum},pdfauthor={Thai Duong Do and Dao Quang Khai}]{hyperref}
\allowdisplaybreaks[2]
\numberwithin{equation}{section}
\newtheorem{theorem}{Theorem}[section]
\newtheorem{prop}[theorem]{Proposition}
\theoremstyle{definition}
\newtheorem{definition}[theorem]{Definition}
\newcommand{\R}{\mathbb R}
\newcommand{\vd}{\operatorname{div}}
\newcommand{\tr}{\operatorname{tr}}
\newcommand{\curl}{\operatorname{curl}}
\newcommand{\La}{\mathcal L}
\newcommand{\dd}{\mathrm d}
\newcommand{\eps}{\varepsilon}
\newcommand{\norm}[2]{\lVert #1\rVert_{#2}}
\newcommand{\dt}{D_t}
\newcommand{\E}{\mathcal E}
\newcommand{\bD}{\mathfrak D}
\newcommand{\CZ}{\mathcal R}

\usepackage{courier}
\newtheorem{corollary}[theorem]{Corollary}
\newcommand{\PG}{\mathbb Q}
\title[Critical Besov data, vacuum and decay]{Critical Besov data and sharp decay for the full compressible Navier--Stokes equations with vacuum}
\author[T.~D.~Do]{Thai Duong Do}
\address[Thai Duong Do]{Institute for Artificial Intelligence, VNU University of Engineering and Technology, 144 Xuan Thuy Street, Hanoi, Vietnam}
\address[Thai Duong Do]{Department of Mathematics, National University of Singapore, 10 Lower Kent Ridge Road, Singapore 119076, Singapore}
\email{\href{mailto:dtduong@vnu.edu.vn}{dtduong@vnu.edu.vn}, \href{mailto:dtduong@nus.edu.sg}{dtduong@nus.edu.sg}}
\author[D.~Q.~Khai]{Dao Quang Khai}
\address[Dao Quang Khai]{Institute of Mathematics, Vietnam Academy of Science and Technology, 18 Hoang Quoc Viet, 10072 Hanoi, Vietnam}
\email{\href{mailto:khaitoantin@gmail.com}{khaitoantin@gmail.com}, \href{mailto:dqkhai@math.ac.vn}{dqkhai@math.ac.vn}}
\date{January 2, 2027}
\subjclass[2020]{Primary 35Q30, 76N10. Secondary 35B40, 35B65, 35K65}
\keywords{Full compressible Navier--Stokes equations, vacuum, Besov spaces, initial traces, optimal decay}
\begin{document}
\begin{abstract}
We prove local existence and uniqueness of solutions to the
three-dimensional full compressible Navier--Stokes equations with
interior vacuum and a positive far-field state, without initial
compatibility conditions. We take the density perturbation in the Besov space $B^{3/2}_{2,1}$ or $H^1\cap W^{1,3}$
with Dini continuity in the latter case, the velocity in $B^{1/2}_{2,1}$
and the temperature perturbation in $B^{-1/2}_{2,1}$ or in a weighted
$L^2$ space. We also establish a criterion for global existence and
consider velocities in the Sobolev space $H^\beta$ for $1/2<\beta\le1$. Necessary
conditions on the initial momentum and the density-weighted temperature
perturbation show that the Besov summability indices for the velocity
and temperature are sharp in our solution class. For the global solutions
considered here, we characterize the $L^2$ decay bound $O(t^{-s/2})$,
$0<s\le5/2$, in terms of the low frequencies of the initial
conservative perturbation.
\end{abstract}
\maketitle
\setcounter{tocdepth}{1}
\tableofcontents

\section{Introduction}
We consider the full compressible Navier--Stokes system on $\R^3$.
Let $\rho$, $u$ and $\theta$ denote the density, velocity and
absolute temperature. We write $\dot f=\dt f=\partial_t f+u\cdot\nabla f$
for the material derivative and $f_t=\partial_t f$. With far-field state $(1,0,1)$, the equations are
\begin{equation}\label{pde}
 \rho_t+\vd(\rho u)=0,\quad
 \rho\dot u=\La u-\nabla P,\quad
 c_v\rho\dot\theta=\kappa\Delta\theta+Q(\nabla u)-P\vd u
\end{equation}
Here $P=R\rho\theta$ is the pressure, $\mu,\lambda$ are the viscosity
coefficients, $\kappa$ is the heat conductivity, $R$ is the gas constant
and $c_v$ is the specific heat at constant volume. The Lam\'e operator
and the viscous heating rate are given by
$$
 \La u=\mu\Delta u+(\mu+\lambda)\nabla\vd u,\qquad
 Q(M)=\tfrac\mu2|M+M^\top|^2+\lambda(\tr M)^2.
$$
Here $M$ is a real $3\times3$ matrix, $M^\top$ is its transpose
and $\tr M$ is its trace. We use $M:N=\sum_{i,j}M_{ij}N_{ij}$ and $|M|^2=M:M$. We write $Q=Q(\nabla u)$.
We assume $\mu,\kappa,R,c_v>0$, $2\mu+3\lambda\ge0$, and put
$\nu=2\mu+\lambda$, $\gamma=1+R/c_v$.
In particular, $Q\ge0$. The initial values of $\rho,u,\theta$ are denoted
by $\rho_0,u_0,\theta_0$.
Let $a=\rho-1$, $\vartheta=\theta-1$, with initial values
$a_0,\vartheta_0$, and $G(r)=r\log r-r+1$, with $G(0)=1$.
Unless otherwise indicated, spatial integrals and norms are over $\R^3$.
We use $\norm{\cdot}p$ for the $L^p$ norm, with Euclidean norms on
vectors and arrays. We write $W^{k,p}$ for the usual Sobolev space and
$H^s$ for the $L^2$ Sobolev space of order $s\in\R$.
We use the energy quantities
\begin{equation}\label{energy}
 \mathcal K=\int\big(\tfrac12\rho |u|^2+RG(\rho)\big)\,\dd x,\qquad
 \mathcal D_0=\mathcal K(0)+\norm{\rho_0\vartheta_0}{H^{-1}}^2 .
\end{equation}
Set $\E=\mathcal K+\tfrac{c_v}2\int\rho \vartheta^2$ and
$\E_0=\E(0)$ when the weighted quadratic thermal energy is defined.

We denote the inhomogeneous and homogeneous Besov spaces by
$B^s_{p,r}$ and $\dot B^s_{p,r}$, respectively, and the homogeneous
$L^2$ Sobolev space by $\dot H^s$. Section~\ref{initial} specifies
the norms. We write $A_1\simeq A_2$ or $A_1\asymp A_2$ if
$cA_1\le A_2\le CA_1$ for some constants $c,C>0$.
Matsumura and Nishida \cite[Theorem 7.1]{MN} proved global existence
and uniqueness for small $H^3$ perturbations of a constant state
with positive density and temperature. For positive far-field density and temperature,
Huang and Li \cite[Theorems 1.1 and 1.2]{HL} allowed vacuum and
large oscillations under a small energy condition. Their classical
solution requires two initial compatibility conditions. Their weak
existence theorem dispenses with both conditions and assumes a bound
on $\norm{\nabla u_0}2$.

For the full system in the presence of vacuum, Cho and Kim
\cite[Theorem 1 and Remark 2]{CK} proved local existence and uniqueness
under two compatibility conditions. Their regularity class (14) requires
$\sqrt\rho\,u_t$ and $\sqrt\rho\,e_t$ to remain bounded in $L^2$
up to the initial time, where $e$ is the specific internal energy.
They showed that both conditions are necessary in this class.
In three-dimensional exterior domains, Li, Li and L\"u
\cite[Theorem 1.1 and Remark 1.3]{LLL} obtained global classical
solutions with $H^2$ initial velocity and only the momentum
compatibility condition.

Li and Zheng
\cite[Theorem 1.1 and Remark 1.2(ii)]{LZ} proved local existence and
uniqueness on bounded domains with $H^1_0$ initial velocity, weighted
thermal data and no compatibility conditions. Their Cauchy problem
in Remark 1.2(ii) uses $\sqrt{\rho_0}\theta_0\in L^2$. With our
far-field state, the corresponding weighted condition is on
$\theta_0-1$.
Zhang, Wen and Liang \cite{ZWL} studied global strong solutions of
the three-dimensional Cauchy problem with vacuum and without
initial compatibility conditions.

For vacuum at infinity, Wen and Zhu
\cite[Theorem 2.2.1]{WZ} obtained global strong solutions for
sufficiently small initial mass under two compatibility conditions.
J.~Li \cite[Theorem 1.1]{Li} used a scaling invariant smallness
condition involving $\norm{\rho_0}3$. Wen \cite{Wen}
obtained global well-posedness under a different scaling invariant
smallness condition. Lai, Xu and Zhang \cite{LXZ} proved local
well-posedness and studied exponential decay for
heat-conductive fluids with vacuum. Both $\int\rho_0$ and
$\norm{\rho_0}3$ are infinite for our far-field state.

Danchin \cite{Dloc,Dgl} established local well-posedness in critical
spaces for densities close to a positive constant and global
well-posedness near a stable equilibrium. For the full system near
$(1,0,1)$, Danchin and He \cite[Theorem 5.1]{DH} obtained a global
small-data result in Besov spaces based on $L^p$. In dimension three with $p=2$, the low frequencies
of all three perturbations have order $1/2$ in the homogeneous
Besov scale $\dot B^s_{2,1}$. At high frequencies the orders for density,
velocity and temperature are $3/2$, $1/2$ and $-1/2$, respectively.
Chikami and Danchin \cite[Theorems 1.1 and 1.2]{CD} used these
last three orders at all frequencies in dimension three with $p=2$.
They assume $\inf\rho_0>0$ and the far-field state $(1,0,0)$.
Their Theorem 1.1 treats the total energy in Lagrangian coordinates,
and Theorem 1.2 recovers the temperature in Eulerian coordinates.

For the state $(1,0,1)$ at infinity, we work at these three orders
in inhomogeneous Besov spaces and allow interior vacuum. No smallness assumption is needed for our local result. Since the momentum and internal
energy do not determine the velocity and temperature on the vacuum
set, we prescribe the traces of $\rho u$ and $\rho(\theta-1)$.
We also consider initial temperatures with finite weighted quadratic
energy, which need not belong to the unweighted Besov space. The main
new ingredient is an estimate obtained by testing the heat equation with
$(\rho/\tau-\Delta)^{-1}(\rho\vartheta)$ on $[0,\tau]$, where the inverse
is taken in the weak $H^1$ sense as in Section~\ref{adjsect}.
This estimate applies to both classes of thermal data. It also allows us
to apply the small-energy estimates of Huang and Li from a positive
time, even when the initial quadratic thermal energy is infinite. The
Lipschitz norm of the velocity is controlled by summing spatial mean
oscillations of the density, the effective viscous flux and the
temperature along the flow.

For the full system, Chen, Miao and Zhang \cite[Theorem 1.2]{CMZ}
obtained norm inflation of the temperature in homogeneous critical
Besov spaces for $p>3$. Aoki and Iwabuchi \cite[Theorem 1.1]{AI}
treated $p=3$. At $p=2$, the construction of Yu and Li
\cite[Theorem 1.1]{YL} uses zero initial temperature
and smooth velocities $u_{0,N}$ with
$\norm{u_{0,N}}{\dot B^{1/2}_{2,\infty}}\simeq1$ and times
$t_N\to0$ for which
$\norm{u_N(t_N)-u_{0,N}}{\dot B^{1/2}_{2,\infty}}$ stays bounded
away from zero. Here $u_N$ is the corresponding velocity. Theorems~\ref{halfob} and \ref{heatob} give two
fixed profiles, one for the velocity and one for the temperature
perturbation. Every positive multiple of either profile precludes
local existence in our class. Indeed, every solution in
Definition~\ref{class} satisfies $\Delta^{-1}\vd(\rho_0u_0)\in C_0(\R^3)$
and $(1-\Delta)^{-1}(\rho\vartheta)\in W^{1,1}(0,T;C_0(\R^3))$.
Here $C_0(\R^3)$ consists of continuous functions vanishing at infinity,
and $\Delta^{-1}\vd$ denotes the potential with symbol
$-i\xi^\top/|\xi|^2$ for $\xi\ne0$, taken in $L^6$ for $L^2$ input.
The resolvent $(1-\Delta)^{-1}$ has symbol $(1+|\xi|^2)^{-1}$,
where $\xi$ is the Fourier variable. We also obtain a one-sided bound on the velocity potential under
weaker assumptions.

Near a positive equilibrium, Danchin and Xu
\cite[Theorem 2.1]{DX} and Shi and Xu
\cite[Theorem 1.1 and Corollary 1.1]{SX} obtained decay estimates
in critical spaces. In dimension three, the latter result with
$p=2$ gives $L^2$ decay of order $t^{-s/2}$ for $0<s\le3/2$
under additional smallness of the low frequencies of the initial
perturbations in $\dot B^{-s}_{2,\infty}$. Zhai and Chen
\cite[Theorem 1.3 and Remark 1.4]{ZC} retained smallness in the
critical norms and required only finiteness of an additional
low frequency $\dot B^{-s}_{2,1}$ norm. For $p=2$ and $1/2<s<3/2$,
their bounds give decay of order $t^{-s/2}$ for $(a,u)$ in $L^2$
and $t^{-(s-1/2)/2}$ for $\vartheta$ in $\dot H^{-1/2}$.
Gao, Wei and Yao \cite[Theorems 2.3 and 2.5]{GWY} proved $H^1$ decay
of order $t^{-s/2}$ for $0<s<3/2$ and $(a_0,u_0,\vartheta_0)\in\dot H^{-s}$.
They assume $\mu>\lambda/2$ and uniform bounds on a global smooth
solution with positive density and temperature.

For small critical data in the barotropic system, Brandolese, Shou, Xu
and Zhang \cite[Theorem 1.2 and (1.15)]{BSXZ} characterized a uniform
low frequency bound and decay in hybrid Besov norms in terms of the
low frequencies of the data. They also related these conditions to
Fourier integrals over shrinking balls. For the full system,
Theorem~\ref{decay} characterizes the $L^2$ bound $O(t^{-s/2})$,
$0<s\le5/2$, by a low frequency condition on the initial conservative
perturbation \eqref{cons}. For $s>3/2$ the kinetic energy affects this condition.

For the incompressible equations in the whole space, Schonbek
\cite{Sch} introduced the Fourier splitting method for the $L^2$ decay of
weak solutions, and Wiegner \cite{Wie} related their decay to that of the
heat flow. Brandolese \cite{Bra} characterized the data for which
solutions of a class of dissipative systems satisfy two-sided algebraic
bounds. Fujigaki and Miyakawa \cite{FM} studied the asymptotic profiles,
and Miyakawa and Schonbek \cite[Theorem A]{MS} characterized decay faster
than $t^{-(n+2)/4}$ in dimension $n$ by the first moments of the data and
the space-time integrals of the products $u_iu_k$. For integrable
initial conservative perturbations of zero mean and finite first
absolute moment, Theorem~\ref{decay} characterizes $L^2$ decay
$o(t^{-5/4})$ by the vanishing of the $5\times3$ matrix $\mathbf M$ of Section~\ref{large},
which combines the initial first moments and the integrated nonlinear fluxes.

Corresponding questions have been studied for other systems of
Navier--Stokes type. For the barotropic equations with vacuum, Cho,
Choe and Kim \cite{CCK} proved unique solvability under a compatibility
condition. Gong, Li, Liu and Zhang \cite{GLLZ} and Huang \cite{Hu}
removed this condition for local strong solutions. For densities bounded away from
zero, Danchin \cite{Dbar} proved global well-posedness in critical
Besov spaces near a constant state, and Danchin, Fanelli and Paicu
\cite{DFP} considered initial densities that are only close to a constant
in $L^\infty$.

For the incompressible equations, the critical theory goes back to Fujita
and Kato \cite{FK}. For the inhomogeneous incompressible system, Zhang
\cite{Zh} constructed global solutions for bounded densities with a
positive lower bound and small velocities in $\dot B^{1/2}_{2,1}$, and
Danchin and Wang \cite[Theorems 1.7 and 1.9]{DW} proved their uniqueness.
Their uniqueness criterion allows vacuum in dimension three. Abidi, Gui
and Zhang \cite{AGZ} refined the existence result for large densities.
Danchin and Mucha \cite{DM} treated bounded nonnegative densities and
$H^1$ velocities without compatibility conditions, and Hao, Shao, Wei and
Zhang \cite[Theorem 1.2]{HSWZ} obtained global well-posedness for bounded
nonnegative densities and small velocities in $\dot H^{1/2}(\R^3)$.
In that system the pressure is a Lagrange multiplier. For the full
compressible system with $\rho_0=\theta_0=1$, Theorem~\ref{halfob} shows
that smallness in $H^{1/2}$ does not suffice in our solution class.

Among systems with additional couplings, Zhang, Guo and Fang \cite{ZGF}
considered local existence for the heat-conductive compressible
magnetohydrodynamic equations without compatibility conditions.  For fluids of Korteweg type we refer to Danchin and
Desjardins \cite{DD} and to Chikami and Kobayashi \cite{ChK}, who proved
global existence and optimal $L^2$ decay in critical spaces. We do not
consider these couplings here.

\subsection{Initial data and solution class}\label{initial}
We normalize the Fourier transform by
$$
 \widehat f(\xi)=(2\pi)^{-3/2}\int f(x)e^{-ix\cdot\xi}\,\dd x.
$$
The norms in $H^s$ and $\dot H^s$ are the $L^2$ norms of
$(1+|\xi|^2)^{s/2}\widehat f$ and $|\xi|^s\widehat f$, respectively.
We fix a smooth inhomogeneous dyadic partition of unity with a low
frequency block $\Delta_{-1}$ and annular blocks $\Delta_k$ at
$|\xi|\simeq2^k$, $k\ge0$. For $1\le p,r\le\infty$, we put
$$
 \norm f{B^s_{p,r}}=\norm{\Delta_{-1}f}p+
 \norm{(2^{ks}\norm{\Delta_k f}p)_{k\ge0}}{\ell^r},
 \qquad B^s=B^s_{2,1}(\R^3).
$$
Here $\ell^r$ is the usual sequence space, with the supremum norm
for $r=\infty$. For $\dot B^s_{p,r}$ we use only annular blocks,
indexed by $k\in\mathbb Z$. Homogeneous norms are understood modulo
polynomials.

Write $B_r(x)=B(x,r)$ for the ball of radius $r$ centered at $x$ and $B_r=B_r(0)$,
using the same notation in frequency space. We write $\partial_j=\partial/\partial x_j$ and use
$(\nabla u)_{ij}=\partial_j u_i$, $(m\otimes u)_{ij}=m_i u_j$
and $(\vd M)_i=\partial_j M_{ij}$ for any matrix with three columns. Repeated spatial indices in
component formulas are summed from $1$ to $3$.
We write $I$ for the identity matrix, $\mathrm{Id}$ for the identity map
and $\nabla^k f$ for the array of all ordered spatial derivatives
of order $k$. The notation $[A,B]=AB-BA$ denotes a commutator.

The bilinear pairing $\langle\cdot,\cdot\rangle$ extends $\int fg$ by duality, with
the Euclidean inner product for real vectors and arrays.
For a Banach space $E$ we write $L^p_t E=L^p(0,T;E)$,
$C_t E=C([0,T];E)$ and $H^1_t E=H^1(0,T;E)$.
On a specified time interval we use that interval instead and may
omit the subscript $t$ in $L^p_t E$. The sum $E_1+E_2$ carries the
infimum of $\norm{f_1}{E_1}+\norm{f_2}{E_2}$ over $f=f_1+f_2$.
We write $W^{1,1}(0,T;E)$ for integrable $E$-valued functions with
integrable distributional time derivative, using their absolutely
continuous representatives. Positive constants $c,C$ may vary from line to line. Subscripts
as in $C_K$ and $C_T$ indicate additional dependence.

Fix $\bar\rho>2$. For the existence results we assume
\begin{equation}\label{data}
 0\le\rho_0\le\bar\rho,\qquad \theta_0\ge0,\qquad
 u_0\in B^{1/2},\qquad a_0=\rho_0-1,\quad \vartheta_0=\theta_0-1 .
\end{equation}
We assume one of the following density conditions
\begin{align}
 & a_0\in B^{3/2},\label{bdens}\\
 & a_0\in H^1\cap W^{1,3},\qquad
 \sum_{k\ge0}\sup_{|x-y|\le2^{-k}}|\rho_0(x)-\rho_0(y)|<\infty .
 \label{dini}
\end{align}
Condition \eqref{dini} holds for $a_0\in H^1\cap W^{1,q}$,
$3<q\le6$, by interpolation and Morrey's inequality.
Independently, we assume one of the following thermal conditions
\begin{equation}\label{thermal}
 \textup{(i)}\quad \vartheta_0\in B^{-1/2}
 \qquad\text{or}\qquad
 \textup{(ii)}\quad \sqrt{\rho_0}\,\vartheta_0\in L^2 .
\end{equation}
In (ii) we take $\theta_0$ measurable and finite a.e. In (i) its
nonnegativity is understood in distributions, so it may be a locally
finite measure. In both cases $\rho_0 \vartheta_0\in B^{-1/2}$.
Under either density assumption, $a_0\in C_0(\R^3)\cap H^1\cap W^{1,3}$.
Under condition \eqref{bdens} this follows from Bernstein's inequality
after summation over the blocks, and under condition \eqref{dini} it
follows from uniform continuity and $a_0\in L^2$. A bounded function with
gradient in $L^3$ is a multiplier on $L^2,H^1$, hence on $H^{-1}$
by duality and on $B^{\pm1/2}$ by real interpolation. Approximating
$a_0$ by mollification both uniformly and in $W^{1,3}$ shows that
this product agrees with the measure product in (i). In case (ii) it
suffices to note that $\rho_0 \vartheta_0\in L^2$.

The shift in condition \eqref{thermal}\textup{(ii)} is essential.
Indeed, $\rho_0\theta_0-1=a_0+\rho_0\vartheta_0\in H^{-1/2}$.
If $\sqrt{\rho_0}\theta_0\in L^2$, then $\rho_0\theta_0\in L^2$,
which would imply $1\in H^{-1/2}(\R^3)$.

The following definition applies whenever the initial traces in the
first line of \eqref{reg} are defined in the indicated spaces.
Conditions \eqref{data}--\eqref{thermal} are hypotheses for existence.
\begin{definition}\label{class}
A solution on $[0,T]$ has $\rho,\theta\ge0$ a.e.\ for $t>0$, satisfies \eqref{pde}
in distributions on $\R^3\times(0,T)$ and a.e., and has the following regularity. With
$g(t)=1+\norm{\nabla u}\infty+\norm \vartheta\infty$ we require
\begin{equation}\label{reg}
 \begin{aligned}
 &a\in C_t(H^1\cap W^{1,3}\cap L^\infty),\quad
 \sqrt\rho\,u\in C_t L^2,\quad \rho \vartheta\in C_t H^{-1/2},\\
 &u\in L^2_tH^1\cap L^1_t W^{1,\infty},\qquad
 g+tg^2+\sqrt t\,\norm{\nabla \vartheta}\infty\in L^1(0,T),\\
 &\sqrt\rho\,\vartheta,\ \nabla u,\ \rho \vartheta\ \text{belong respectively to }
 L^2_t L^2,\ L^2_t L^3,\ L^2_t L^3,\\
 &\int_0^T\left[t^{-1/2}\norm{\nabla u}2^2+\sqrt t\,\big(\norm{\nabla u}6^2+\norm{\nabla \vartheta}2^2\big)\right]\dd t<\infty .
 \end{aligned}
\end{equation}
The first line of \eqref{reg} has initial values $a_0,\sqrt{\rho_0}u_0,\rho_0\vartheta_0$.
On every $[\tau,T]$ with $0<\tau<T$ we require
$u,\vartheta\in L^\infty H^2$ and $u_t,\vartheta_t\in L^2H^1$.
\end{definition}

\subsection{Existence and initial traces}
For $0<S\le1$ put $r_j=\sqrt S\,2^{-j}$, $j\ge0$. For $f\in L^2$
and $\tau>0$ define $k_f(\tau)\ge0$ and the initial data profiles by
\begin{equation}\label{size}
\begin{aligned}
 k_f(\tau)^2&=\int\min(1,\tau|\xi|^2)|\widehat f(\xi)|^2\,\dd\xi,\qquad
 c_j=r_j^{-1/2}k_{u_0}(r_j^2),\\
 p_j&=\inf_\zeta\left(\sqrt{r_j}\norm{\sqrt{\rho_0}\zeta}2+
       r_j^{-1/2}\norm{\rho_0 \vartheta_0-\rho_0\zeta}{H^{-1}}\right),\\
 \Pi_S^{u}(u_0)&=\sum_{j\ge0}c_j,\qquad
 \Pi_S=\Pi_S^u(u_0)+\sum_{j\ge0}p_j.
\end{aligned}
\end{equation}
The infimum is taken over $\zeta\in L^2(\rho_0\,\dd x)$. In $\Pi_S^u(v)$ we use $v$ in place of $u_0$.
When the upper time varies,
$r_j(s),c_j(s),p_j(s)$ denote the same quantities with $s$ in
place of $S$. We will show that
$\Pi_S$ is finite and tends to zero with $S$ under either thermal
assumption in \eqref{thermal}. Section~\ref{adjsect} identifies $\sqrt{r_j}p_j$ up to constants
with the dual norm associated with $\rho_0/r_j^2-\Delta$.

\begin{theorem}\label{main}
Assume conditions \eqref{data} and \eqref{thermal} together with
either \eqref{bdens} or \eqref{dini}. There is a unique local solution in
Definition~\ref{class}. On every compact interval of existence,
\begin{equation}\label{bestr}
 \begin{aligned}
 &\rho u\in C_tB^{1/2},\qquad \vartheta\in L^1_t B^{3/2},\qquad
 \rho \vartheta,\ P-R\in W^{1,1}(0,T;B^{-1/2}),\\
 &\lim_{t\downarrow0} t^{1/4}
   \left(\norm{\nabla u(t)}2+\norm{\sqrt{\rho}\, \vartheta(t)}2\right)=0 .
 \end{aligned}
\end{equation}
The initial values of $\rho u,\rho \vartheta$ are $\rho_0 u_0,\rho_0 \vartheta_0$.
Under condition \eqref{bdens} we also have
\begin{equation}\label{enhanced}
 a\in C_tB^{3/2},\qquad u\in L^1_tB^{5/2},\qquad
 \rho u\in W^{1,1}(0,T;B^{1/2}).
\end{equation}
In case \eqref{thermal}\textup{(ii)}, $\rho \vartheta,P-R\in C_t(L^2+L^{3/2})$.
If $\inf\rho_0>0$, then $u\in C_tB^{1/2}$ and $\vartheta\in C_t B^{-1/2}$
with initial values $u_0,\vartheta_0$.

There exist $S_0\in(0,1]$ and $\eta>0$ depending only on the physical
parameters and $\bar\rho$ such that for each $0<S\le S_0$
there is $\eps(S)>0$ depending only on $S$ and the same parameters
for which
\begin{equation}\label{small}
 \Pi_S\le\eta,\qquad \mathcal D_0\le\eps(S)
\end{equation}
imply global existence with $0\le\rho\le4\bar\rho$.
In case \eqref{thermal}\textup{(ii)} the same conclusion holds if
\begin{equation}\label{smallW}
 \Pi_S^{u}(u_0)\le\eta/2,\qquad \E_0\le\eps_1(S)
\end{equation}
for a positive $\eps_1(S)$ with the same dependence.
\end{theorem}

For condition \eqref{smallW} take $\zeta=\vartheta_0$ in formula \eqref{size}. Then
$\sum p_j\le C S^{1/4}\norm{\sqrt{\rho_0}\vartheta_0}2$ and
$\mathcal D_0\le C\E_0$ by definition \eqref{energy}. Thus condition \eqref{smallW} implies \eqref{small}
for sufficiently small $\eps_1(S)$. If $u_0,\vartheta_0$ are changed only
inside an open vacuum region, the conservative traces are unchanged.
By uniqueness, all such admissible extensions lead to the same solution.

In case \eqref{thermal}\textup{(i)}, condition \eqref{small} holds for
$S=S_0$ if $\norm{\nabla\rho_0}3$ is bounded and
$\norm{a_0}2+\norm{u_0}{B^{1/2}}+\norm{\vartheta_0}{B^{-1/2}}$ is small
depending on this bound, by estimate \eqref{profile} below. In general the
choice of $S$ can depend on the distribution of the data over
frequencies. Indeed, the convergence $\Pi_S^{u}(v)\to0$ as
$S\downarrow0$ is not uniform on bounded subsets of $B^{1/2}$.
Fix $M>0$ and take $v_N$ supported in Fourier space on $N\le|\xi|\le2N$ with
$\norm{v_N}2=M N^{-1/2}$. Then $\norm{v_N}{B^{1/2}}\simeq M$
for $N\ge2$. For each $S$, if $N\sqrt S\ge1$, choose $j\ge0$
such that $1\le Nr_j<2$. The corresponding term in \eqref{size}
is at least $M/\sqrt2$, even though $\norm{v_N}2\to0$.
This observation concerns only the sufficient condition \eqref{smallW}
and does not exclude a different global criterion that is uniform on
bounded sets.

Condition \eqref{small} allows both $\nabla u_0$ and
$\sqrt{\rho_0}\,\vartheta_0$ to lie outside $L^2$.
Let $\varphi,\chi$ be nonnegative smooth cutoffs supported in the
unit ball and equal to one near zero, with $\varphi\le1$. Take
$|x_*|=3$, $3/2\le\alpha<2$ and
$$
 \rho_0=1-\varphi((x-x_*)/\delta),\qquad
 u_0=\eps\chi(x)|x|^{-3/4}\mathbf e_1,\qquad
 \vartheta_0=\eps\chi(x)|x|^{-\alpha},
$$
where $\mathbf e_1$ is the first coordinate vector. For $0<\delta<1$,
$\norm{\nabla\rho_0}3$ is fixed and $\norm{a_0}2=O(\delta^{3/2})$.
Near zero, $|\nabla u_0|=(3\eps/4)|x|^{-7/4}$, so
$u_0\in W^{1,5/3}$ and $\nabla u_0\notin L^2$ for every $\eps>0$.
By Bernstein's inequality on each annulus, we have
$$
 2^{k/2}\norm{\Delta_k u_0}2
 \le C2^{-k/5}\norm{\nabla u_0}{5/3}.
$$
Choose $3/2<p<3/\alpha$. Then
$\vartheta_0\in L^p\hookrightarrow B^{-1/2}$ since $3(1/p-1/2)<1/2$.
By estimate \eqref{profile}, $\Pi_{S_0}\le C\eps$ and
$\mathcal D_0\le C(\delta^3+\eps^2)$.
Thus condition \eqref{small} holds for sufficiently small $\delta,\eps>0$,
although $\int\rho_0\vartheta_0^2=\infty$ since $\rho_0=1$ near zero.

Conversely, let $\rho_0$ be smooth, equal to $|x|^2$ near zero,
positive elsewhere and equal to one outside the unit ball. Take
$\vartheta_0=\chi(x)|x|^{-9/4}$. Then $\int\rho_0 \vartheta_0^2<\infty$ but
$\vartheta_0\notin H^{-1/2}$, hence $\vartheta_0\notin B^{-1/2}$. Indeed,
testing against $\chi(x/r)$ gives a pairing comparable to $r^{3/4}$
as $r\downarrow0$, while $\norm{\chi(\cdot/r)}{H^{1/2}}\le Cr$.
Thus the two thermal assumptions are independent in the presence
of vacuum.

The density spaces $B^{3/2}$ and $H^1\cap W^{1,q}$, $q>3$, are also
incomparable. To see this, set $y_j=(4j,0,0)$ for $j\ge1$. Consider
the two perturbations
$$
 \sum_{j\ge1}j^{-2}\varphi(2^j(x-y_j)),\qquad
 \sum_{j\ge1}2^{-5j/4}\varphi(x-y_j)\cos(2^j x_1).
$$
The first belongs to $B^{3/2}$ by dyadic scaling, since the
homogeneous norm of each dilate is constant and its $L^2$ norm
decreases. The disjoint supports give an infinite $L^q$ norm of
its gradient for $q>3$. The second belongs to $H^1\cap W^{1,q}$
by absolute summation. On a smaller ball about $y_j$ where the
cutoff is one, translation by $2^{-j}$ in the first coordinate
changes its first derivative by at least $c2^{-j/4}$ in $L^2$
for large $j$, by integration of a squared sinusoid. This contradicts
the $O(2^{-j/2})$ difference bound for $H^{1/2}$ gradients.
Thus the second perturbation does not belong to $H^{3/2}$, and
in particular lies outside $B^{3/2}$. Both perturbations can be
scaled by a fixed small constant to meet the density bounds.

\subsection{Sobolev data and the velocity endpoint}

For the isentropic equations, Huang, Li and Xin
\cite[Theorem 1.1 and Remark 1.5]{HLX} used a bound on
$\norm{u_0}{\dot H^\beta}$, $1/2<\beta\le1$, to fix the energy
threshold for global classical solutions. They also required
higher derivatives of $u_0$ and a momentum compatibility condition.
For the full system, Theorem~\ref{main} and estimates with time
weights give the following result with $H^\beta$ as the only
regularity assumption on $u_0$.
\begin{corollary}\label{sob}
Let $3<q\le6$, $1/2<\beta\le1$ and $M>0$. Assume
\begin{equation}\label{sobdat}
 \begin{aligned}
 &0\le\rho_0\le\bar\rho,\quad a_0\in H^1\cap W^{1,q},\quad
 \theta_0\ge0,\quad \sqrt{\rho_0}\,\vartheta_0\in L^2,\\
 &u_0\in H^\beta,\qquad \norm{u_0}{\dot H^\beta}\le M .
 \end{aligned}
\end{equation}
There is a unique local solution in Definition~\ref{class}.
There exists $\eps>0$ depending only on $\beta,M,\bar\rho$ and
the physical parameters such that $\E_0\le\eps$ gives a global
solution with $\rho\le4\bar\rho$.
Put $p_\beta=6/(3-2\beta)$, $q_*=\min(q,p_\beta)$ and
$s_\beta=2\beta-3/2$. On each compact interval of existence,
\begin{equation}\label{sobtr}
 \begin{aligned}
 &a\in C_t W^{1,q_*},\qquad \rho u\in C_tH^\beta,\qquad
 u\in L^1_tW^{2,p}\quad(3<p\le q_*,\ p<p_\beta),\\
 &\int_0^T t^{1-\beta}\norm{\sqrt{\rho}\,\dot u}2^2\,\dd t<\infty
 \quad(\beta\le1),\qquad
 \int_0^T t^{-\beta}\norm{\nabla u}2^2\,\dd t<\infty
 \quad(\beta<1).
 \end{aligned}
\end{equation}
If $\beta<3/4$, put $\alpha=-s_\beta$. Then
\begin{equation}\label{lowheat}
 \begin{aligned}
 &\rho \vartheta,\ P-R\in C_t(L^2+L^{p_\beta/2})\subset C_t H^{-\alpha},
 \qquad \lim_{t\downarrow0}t^{\alpha/2}\norm{\sqrt{\rho}\,\vartheta(t)}2=0,\\
 &\int_0^T\left(t^{\alpha-1}\norm{\sqrt{\rho}\, \vartheta}2^2+
                 t^\alpha\norm{\nabla \vartheta}2^2\right)\dd t<\infty .
 \end{aligned}
\end{equation}
If $\beta\ge3/4$, then $\sqrt\rho\,\vartheta\in C_tL^2$, $\vartheta\in L^2_tH^1$
and $P-R\in C_t L^2$. If in addition $\vartheta_0\in H^s$ with
$0<s\le s_\beta$, then
\begin{equation}\label{press}
 P-R\in C_t H^s,\qquad \int_0^T t^{-s}\norm{\nabla \vartheta}2^2\,\dd t<\infty.
\end{equation}
When $\beta=1$ the velocity extends continuously to zero in $H^1$
with value
\begin{equation}\label{projection}
 u_*=\underset{v\in H^1,\ \rho_0(v-u_0)=0}{\operatorname{argmin}}
 \int\left(\mu|\nabla v|^2+(\mu+\lambda)|\vd v|^2\right)\dd x .
\end{equation}
In this case on each finite interval of existence we also have
\begin{equation}\label{strong1}
 \begin{aligned}
 &u\in L^2_t H^2,\quad
 \sqrt t\,u\in L^\infty_t H^2\cap L^2_t W^{2,q},\\
 &\sqrt t\,\vartheta\in L^\infty_t H^1\cap L^2_t H^2,\quad
 t\vartheta\in L^\infty_t H^2\cap L^2_t W^{2,6},\\
 &\sqrt\rho\,u_t,\ \sqrt{t\rho}\,\vartheta_t\in L^2_t L^2,\quad
 \sqrt t\,u_t,\ t\vartheta_t\in L^2_t H^1 .
 \end{aligned}
\end{equation}
For all $\beta$ as above, if $\inf\rho_0>0$, then $u\in C_t H^\beta$ and $\vartheta$ has the indicated
continuity of $P-R$, with initial values $u_0,\vartheta_0$.
\end{corollary}

Indeed, $H^\beta\hookrightarrow B^{1/2}$ by the Cauchy--Schwarz inequality on
frequency blocks. Since $\min(1,y^2)\le y^{2\beta}$ for $y\ge0$,
\begin{equation}\label{bbeta}
 \Pi_S^{u}(u_0)\le
 \frac{S^{(\beta-1/2)/2}}{1-2^{1/2-\beta}}\norm{u_0}{\dot H^\beta}.
\end{equation}
Choose $S$ in condition \eqref{smallW} using this bound. For $3/4\le\beta\le1$ one may also
use estimate \eqref{bbeta} at $3/4$ to choose the energy threshold in terms
of $\norm{u_0}{\dot H^{3/4}}$ and the fixed parameters alone.
Section~\ref{sobproof} proves the additional regularity.
We denote the energy $C_0$ of Huang and Li \cite[(1.8)]{HL} by
$$
 \E_{\rm HL}(0)=\E_0+c_v\int\rho_0(\theta_0-1-\log\theta_0)\,\dd x .
$$
We write $\E_{\rm HL}(t)$ for the same expression at time $t$.
When $\beta=1$, $\norm{\nabla u_0}2\le M$ and $\vartheta_0\in H^1$,
smallness of $\E_{\rm HL}(0)$ suffices without either compatibility
condition. The logarithmic term is taken to be zero on vacuum.
The energy may be infinite for data covered by
Corollary~\ref{sob}, for instance if $\rho_0=1$, $u_0=0$ and
$\theta_0=1-\varphi(x/\delta)$ with the cutoff above and $\delta$
small.

For each $\beta>1/2$ the inclusions
\begin{equation}\label{strict}
 H^\beta\subsetneq B^{1/2}_{2,1}\subsetneq H^{1/2}
\end{equation}
are strict. For the first, take disjoint Fourier annuli at $2^{3j}$
with velocity blocks of $L^2$ norm $2^{-3j/2}j^{-2}$ for $j\ge1$.
Their sum belongs to $B^{1/2}_{2,1}$ and to no $H^\beta$ with
$\beta>1/2$. The inclusion $B^{1/2}_{2,1}\subset H^{1/2}$ follows
from $\ell^1\subset\ell^2$. The next theorem proves strictness of the second inclusion in \eqref{strict} and shows its relevance to existence.

\begin{theorem}\label{halfob}
There exists a velocity
$$
 v\in \left(H^{1/2}\cap\bigcap_{1<r\le\infty}B^{1/2}_{2,r}\right)
       \setminus B^{1/2}_{2,1}
$$
such that for every $\delta>0$ the data $\rho_0=\theta_0=1$,
$u_0=\delta v$ admit no local solution in Definition~\ref{class}.

More generally, for these data consider the continuity and momentum
equations in distributions with $P=R\rho\theta\ge0$. Assume the
density regularity in \eqref{reg}, the positive-time regularity
of $u,\vartheta$ in Definition~\ref{class}, and
$\nabla u\in L^1_{\rm loc}((0,T];L^\infty)$. Then it is impossible
to have simultaneously
\begin{equation}\label{halfclass}
 0<c\le\rho\le C,\qquad \rho u(t)\to u_0\ \text{in }L^2,\qquad
 u\in L^\infty_t L^3,\qquad \nabla u\in L^1_t L^\infty .
\end{equation}
The same conclusion holds if the last two conditions are replaced by
$\int_0^T\norm{\nabla u}2\norm{\nabla u}6\,\dd t<\infty$.
\end{theorem}

As $\delta\downarrow0$ the velocities tend to zero in $H^{1/2}$
and in each fixed $B^{1/2}_{2,r}$ with $r>1$.
This rules out a theorem for all data in any of these spaces
in the class of Definition~\ref{class}. Since $H^{1/2}\hookrightarrow B^\beta_{2,1}$ for $\beta<1/2$, the
example also rules out lowering the order while keeping the summability
index one.

The velocity in Theorem~\ref{halfob} is a gradient. Thus the
example leaves open the choice of summability for the divergence-free
part alone. For the barotropic system in dimension three with
$p=2$, Danchin and He \cite[Theorem 1.1, (1.8)]{DH} allowed this
part in $\dot B^{1/2}_{2,r}\cap\dot B^{-1}_{\infty,1}$,
$1\le r\le\infty$, for small data, while retaining
$\dot B^{1/2}_{2,1}$ for the potential part.

The summability index of the temperature is sharp in the same sense.
\begin{theorem}\label{heatob}
For every solution on $[0,T]$ in Definition~\ref{class}, we have
$$
 (1-\Delta)^{-1}(\rho\vartheta)\in W^{1,1}(0,T;C_0(\R^3))
 \subset C([0,T];C_0(\R^3))
$$
with initial value $(1-\Delta)^{-1}(\rho_0\vartheta_0)\in C_0(\R^3)$.
There exists a function $w\ge0$ with
$$
 w\in \left(L^{3/2}\cap\bigcap_{1<r\le\infty}B^{-1/2}_{2,r}\right)
       \setminus B^{-1/2}_{2,1}
$$
such that for every $\delta>0$ the data $\rho_0=1$, $u_0=0$,
$\theta_0=1+\delta w$ admit no local solution in Definition~\ref{class}.
\end{theorem}

In particular, there is no existence theorem in this class for all
nonnegative initial temperatures with $\vartheta_0\in H^{-1/2}$, even
when $\vartheta_0$ is small, $\rho_0=1$ and $u_0=0$. The proof is given
in Section~\ref{heatobstruction}. We do not assert optimality of the
density index.

\subsection{Large time}\label{large}
Set
\begin{equation}\label{cons}
 m=\rho u,\quad d_{\rm kin}=\frac{\rho |u|^2}{2c_v},\quad z=\rho \vartheta+d_{\rm kin},\quad
 U=(a,m,z),\qquad
 \mathcal N(t)=\norm{(a,u,\vartheta)(t)}2 .
\end{equation}
The third block $z$ is obtained by subtracting $c_v\rho$ from the
total energy density and dividing by $c_v$.
We write $m_0,d_{{\rm kin},0},z_0,U_0$ for the initial values $m_0=\rho_0u_0$,
$d_{{\rm kin},0}=\rho_0|u_0|^2/(2c_v)$, $z_0=\rho_0\vartheta_0+d_{{\rm kin},0}$ and $U_0=(a_0,m_0,z_0)$.
For $s>0$ and $\widehat f\in L^2_{\rm loc}$, set
$$
 \mathcal B_s(f)=\sup_{0<r\le1} r^{-s}\norm{\widehat f}{L^2(B_r)}.
$$
This definition applies to scalar and vector data. The quantity $\mathcal B_s(U_0)$ is comparable to
$$
 \sup_{j\le0}2^{-js}
 \norm{\widehat U_0}{L^2(2^{j-1}<|\xi|\le2^j)} .
$$
One bound follows by inclusion, and the other by summing the
squared annular bounds over $j\le k$ and choosing $2^{k-1}<r\le2^k$.
This gives the low frequency $\dot B^{-s}_{2,\infty}$ condition.
Changing the fixed cutoff does not affect finiteness, since
$U_0\in L^1+H^{-1/2}$ implies $\widehat U_0\in L^2_{\rm loc}$.

For the endpoint criterion, we order the components of $U$ as
$(a,m_1,m_2,m_3,z)$, where $m_i$ is the $i$th component of $m$. Let $\mathbb S=\mu(\nabla u+(\nabla u)^\top)+
\lambda(\vd u)I$ be the viscous stress. Define the $5\times3$
flux matrix $\mathbb G$ by its three block rows
$$
 \mathbb G_a=0,\quad \mathbb G_m=m\otimes u-Rd_{\rm kin} I,\quad
 \mathbb G_z=\big((\gamma\rho\vartheta+d_{\rm kin})u-\mathbb S u/c_v\big)^\top .
$$
For the global solutions below with $U_0, |x|U_0\in L^1$ and
$\int U_0=0$, define the $5\times3$ matrix
$$
 \mathbf M=\int U_0\otimes x\,\dd x+
    \int_0^\infty\!\int\mathbb G(t,x)\,\dd x\,\dd t .
$$
The rows follow the order of $U$, so
$(U_0\otimes x)_{ik}=(U_0)_i x_k$ for $1\le i\le5$, $1\le k\le3$. We prove convergence of the
flux integral in Section~\ref{decaysect}.
\begin{theorem}\label{decay}
Let $(\rho,u,\theta)$ be a global solution given by
Theorem~\ref{main} under condition \eqref{small} or \eqref{smallW}, or a
classical solution of Huang and Li \cite[Theorem 1.1]{HL}.
For $0<s\le5/2$ we have
\begin{equation}\label{deciff}
 \mathcal N(t)=O(t^{-s/2})\quad(t\to\infty)
       \quad\Longleftrightarrow\quad \mathcal B_s(U_0)<\infty.
\end{equation}
If $U_0\in L^1$, then $\mathcal N(t)=O(t^{-3/4})$, and
\begin{equation}\label{little}
 \mathcal N(t)=o(t^{-3/4})\quad\Longleftrightarrow\quad \int U_0=0 .
\end{equation}
A nonzero integral gives a matching lower bound for all large times.
If $U_0,|x|U_0\in L^1$ and $\int U_0=0$, then
$\mathcal N(t)=O(t^{-5/4})$. In this case,
$\mathcal N(t)=o(t^{-5/4})$ if and only if $\mathbf M=0$.
\end{theorem}

For small $L^1\cap H^3$ perturbations and constant transport
coefficients, Matsumura and Nishida \cite[(1.7)--(1.9)]{MN79}
obtained the rate $t^{-3/4}$ in $H^2$. Chen and Pan
\cite[Theorem 1.1, (1.3) and (1.5)]{CP} considered small
$L^1\cap H^3$ data in conservative variables. In our normalization
their total energy perturbation is $c_v(a+z)$. When
$\int (m_0,c_v(a_0+z_0))\ne0$, they obtained matching $L^2$ bounds of
order $t^{-3/4}$ separately for the density perturbation, momentum
and total energy perturbation. Their error relative to the linearized
solution is $O(t^{-5/4})$ in $L^2$. When $\int U_0=0$, the
nonlinear terms can determine the leading order of the solution
itself. Proposition~\ref{opt} gives smooth data with $\widehat U_0=0$
on $B_1$ for which $\mathcal N(t)\asymp t^{-5/4}$.

We compare this criterion with a low frequency condition on the
primitive variables as in \cite{DX,SX}. In case
\eqref{thermal}\textup{(i)} let $V_0=(a_0,u_0,\vartheta_0)$. Then
$$
 U_0-V_0=(0,a_0u_0,a_0\vartheta_0+\rho_0|u_0|^2/(2c_v)).
$$
The momentum correction and the kinetic energy are integrable.
For the remaining product, the definition of the Fourier transform gives
$$
 |\widehat{a_0\vartheta_0}(\xi)|
 =(2\pi)^{-3/2}|\langle \vartheta_0,a_0 e^{-ix\cdot\xi}\rangle|
 \le C\norm{\vartheta_0}{H^{-1/2}}\norm{a_0}{H^1},\qquad |\xi|\le1 .
$$
To justify the pairing, we approximate $a_0$ by smooth compactly
supported functions uniformly and in $H^1\cap W^{1,3}$.
The products converge in distributions by Section~\ref{initial},
and the pairings converge uniformly on $B_1$. Thus
$\norm{\widehat U_0-\widehat V_0}{L^2(B_r)}\le C r^{3/2}$
for $0<r\le1$. Hence $\mathcal B_s(U_0)$ and $\mathcal B_s(V_0)$
are finite simultaneously for $0<s\le3/2$.

For $s>3/2$ both implications fail. Take $\rho_0=\theta_0=1$
and a nonzero real Schwartz velocity supported in Fourier space
on $2\le|\xi|\le3$, with amplitude small enough for condition
\eqref{small}. Then $\mathcal B_s(V_0)=0$, but
$\int z_0=\norm{u_0}2^2/(2c_v)>0$ gives $\mathcal B_s(U_0)=\infty$
and $\mathcal N(t)\asymp t^{-3/4}$ by Theorem~\ref{decay}.
Conversely, the example in Proposition~\ref{opt} has
$\mathcal B_s(U_0)=0$ and $\int\vartheta_0<0$, hence
$\mathcal B_s(V_0)=\infty$.

In particular, under the hypotheses of Huang and Li \cite[Theorem 1.1]{HL}
with $(a_0,u_0,\vartheta_0)\in L^1$ one has
\begin{equation}\label{question}
 \norm{(\rho-1,u,\theta-1)(t)}2\le C(1+t)^{-3/4},\qquad t\ge0 .
\end{equation}
Indeed, boundedness of $\rho_0$ and finite kinetic energy give
$U_0\in L^1$. Continuity in $L^2$ gives estimate \eqref{question}
on bounded intervals. For global solutions of Theorem~\ref{main} with
$U_0\in L^1$ the same estimate holds for $t\ge1$.

Where a journal title links to the authors' version of the article,
we use the numbering of that version for results, formulas and pages.

Sections~\ref{est} and \ref{dens} give the uniform energy,
Lipschitz and Besov estimates. Section~\ref{sec:limit} completes
the proof of Theorem~\ref{main}. Section~\ref{sobproof} treats
Sobolev data and the two obstructions. Section~\ref{decaysect}
proves the decay criterion and its sharpness.

\section{Uniform estimates at the critical exponent}\label{est}
We first consider initial perturbations in $H^3$ with both $\rho_0$ and $\theta_0$
bounded away from zero. Lemma 2.1 of Huang and Li
\cite[estimates (2.2)--(2.5)]{HL} gives a local classical solution
with positive density and temperature.
Our estimates before continuation are independent of the positive
lower bounds, higher norms and initial thermal $L^2$ energy. Put
$$
 \begin{aligned}
 &X=\norm{\nabla u}2,\quad Y=\norm{\sqrt\rho\,\dot u}2,\quad
 H_{\vartheta}=\norm{\nabla \vartheta}2,\quad W_\vartheta=\norm{\sqrt\rho\, \vartheta}2,\\
 &Z=\norm{\nabla\dot u}2,\quad D=\norm{\sqrt\rho\,\dot\theta}2,\quad
 B_{\vartheta}=\norm{\nabla^2 \vartheta}2,\quad N=\norm{\nabla\dot\theta}2,\\
 &L_0=1+X+W_\vartheta,\qquad A=L_0+Y+H_{\vartheta} .
 \end{aligned}
$$
For a scalar function $b$ of time and an interval $I$ set
$\norm b{2,I}=(\int_I |b(t)|^2\,\dd t)^{1/2}$. A prime on a
time-dependent quantity denotes differentiation in time.
Suppose on $[0,S]$, $S\le1$, that
\begin{equation}\label{base}
 0<\rho\le2\bar\rho,\qquad
 \sup_{[0,S]}\mathcal K\le K,\qquad 1+\mathcal K(0)\le K/2 .
\end{equation}
Constants below may depend on $K,\bar\rho$ and the physical
constants. On this density range $G(\rho)$ is comparable to $a^2$.
Testing the momentum equation by $u$ and multiplying the mass equation by
$G'(\rho)=\log\rho$, for which $\rho G'(\rho)-G(\rho)=a$, we have
$$
 \frac{\dd}{\dd t}\int\tfrac12\rho|u|^2+\mu X^2+(\mu+\lambda)\norm{\vd u}2^2
 =R\int(a+\rho\vartheta)\vd u,\qquad
 \frac{\dd}{\dd t}\int G(\rho)=-\int a\vd u .
$$
We multiply the second identity by $R$ and add it to the first. The terms
containing $a\vd u$ cancel. Since $\mu+\lambda\ge\mu/3>0$ and
$|\int\rho\vartheta\vd u|\le CW_\vartheta X$, Young's inequality gives
\begin{equation}\label{kin}
 \mathcal K'+cX^2\le C W_\vartheta^2 .
\end{equation}
Let $f\in H^1$. We estimate $f$ separately on $\{\rho\ge1/2\}$ and on
$E=\{\rho<1/2\}$. On the first set $|f|\le\sqrt2\,\sqrt\rho\,|f|$. On $E$ we
have $|a|>1/2$, hence $|E|\le4\norm a2^2$, and by H\"older's inequality and
the Sobolev inequality on $\R^3$
$$
 \norm f{L^2(E)}\le|E|^{1/3}\norm f6\le C\norm a2^{2/3}\norm{\nabla f}2 .
$$
Adding the two bounds gives
\begin{equation}\label{poincare}
 \norm f2\le C\big(\norm{\sqrt\rho\,f}2+
                     \norm a2^{2/3}\norm{\nabla f}2\big).
\end{equation}

\subsection{Differential inequalities}
We introduce the effective viscous flux $F=\nu\vd u-(P-R)$ and the
vorticity $\omega=\curl u$.
Since $\Delta u=\nabla\vd u-\curl\omega$, the momentum equation reads
$\rho\dot u=\nabla F-\mu\curl\omega$. Taking the divergence and the curl gives
$$
 \Delta F=\vd(\rho\dot u),\qquad \mu\Delta\omega=\curl(\rho\dot u).
$$
By the $L^p$ boundedness of the Riesz transforms,
\begin{equation}\label{ell}
 \norm{\nabla F}p+\norm{\nabla\omega}p\le C_p\norm{\rho\dot u}p,
 \qquad \norm{\nabla u}6\le C(1+Y+H_{\vartheta})
\end{equation}
for $1<p<\infty$. For the second estimate we bound $\norm{\nabla u}6$ by
$C(\norm{\vd u}6+\norm\omega6)\le C(\norm F6+\norm{P-R}6+\norm\omega6)$, apply
the Sobolev inequality to $F,\omega$ and use
$P-R=R(a+\rho \vartheta)$, where $\norm a6\le C$ and
$\norm{\rho\vartheta}6\le CH_{\vartheta}$.
Let $\mathcal F=\nu^{-1}\norm F2^2+\mu\norm\omega2^2$.
We first prove
\begin{align}
 \mathcal F'+cY^2&\le C\big(1+H_{\vartheta}^2+X^6+W_\vartheta^2(1+X^4)\big),\label{flux}\\
 (W_\vartheta^2)'+cH_{\vartheta}^2&\le C\big(1+W_\vartheta^2(1+X^4)+X^3(1+Y)+X^6\big).
 \label{basicb}
\end{align}
We test the momentum equation by $u_t=\dot u-u\cdot\nabla u$. Since
$\int\La u\cdot u_t=-\frac12\frac{\dd}{\dd t}(\mu\norm\omega2^2+\nu\norm{\vd u}2^2)$
and $-\int\nabla P\cdot u_t=\frac{\dd}{\dd t}\int(P-R)\vd u-\int P_t\vd u$, we get
$$
 \tfrac12\frac{\dd}{\dd t}\Big(\mu\norm\omega2^2+\nu\norm{\vd u}2^2
   -2\int(P-R)\vd u\Big)+Y^2
 =-\int P_t\vd u+\int\rho\dot u\cdot(u\cdot\nabla u).
$$
By the definition of $F$,
$$
 \nu\norm{\vd u}2^2-2\int(P-R)\vd u
 =\nu^{-1}\big(\norm F2^2-\norm{P-R}2^2\big),\qquad
 \vd u-\nu^{-1}(P-R)=\nu^{-1}F .
$$
Moving the time derivative of $\nu^{-1}\norm{P-R}2^2$ to the right-hand side, we obtain
$$
 \tfrac12\mathcal F'+Y^2=-\nu^{-1}\int FP_t+
       \int\rho\dot u\cdot(u\cdot\nabla u).
$$
The mass and temperature equations give
$P_t=-\vd(Pu)+(\gamma-1)(\kappa\Delta\vartheta+Q-P\vd u)$, so that after
integration by parts
$$
 -\int FP_t=-\int Pu\cdot\nabla F
 +(\gamma-1)\int\big(\kappa\nabla F\cdot\nabla\vartheta-FQ+FP\vd u\big).
$$
We use the bounds $\norm{\rho \vartheta}3\le
C\sqrt{W_\vartheta H_{\vartheta}}$, $\norm F6\le CY$ and
$\norm F2\le C(X+\norm{P-R}2)\le CL_0$. Writing
$P=R\rho+R\rho\vartheta$ and using $\norm{\rho u}2\le C_K$ and
$\norm{\rho\vartheta u}2\le\norm{\rho\vartheta}3\norm u6$, we have
$$
 \norm{Pu}2\le C_K(1+X\sqrt{W_\vartheta H_{\vartheta}}),\qquad
 \left|\int FP\vd u\right|\le C X(L_0+Y\sqrt{W_\vartheta H_{\vartheta}}).
$$
By interpolation and \eqref{ell},
$$
 \norm{\nabla u}3\le X^{1/2}\norm{\nabla u}6^{1/2},\qquad
 \norm{\nabla u}{12/5}^2\le X^{3/2}\norm{\nabla u}6^{1/2}
                    \le CX^{3/2}(1+Y+H_{\vartheta})^{1/2}.
$$
Hence the remaining terms satisfy
\begin{align*}
 \left|\int\nabla F\cdot\nabla\vartheta\right|&\le CYH_{\vartheta},\qquad
 \left|\int FQ\right|\le C\norm F6\norm{\nabla u}{12/5}^2
          \le CYX^{3/2}(1+Y+H_{\vartheta})^{1/2},\\
 \left|\int\rho\dot u\cdot(u\cdot\nabla u)\right|
 &\le CY\norm u6\norm{\nabla u}3\le CYX^{3/2}(1+Y+H_{\vartheta})^{1/2}.
\end{align*}
For $\eta>0$ Young's inequality gives
\begin{align*}
 YX\sqrt{W_\vartheta H_{\vartheta}}&\le\eta Y^2+C_\eta(H_{\vartheta}^2+X^4W_\vartheta^2),\\
 YX^{3/2}(1+Y+H_{\vartheta})^{1/2}&\le\eta Y^2+C_\eta(X^3+X^3Y+X^3H_{\vartheta})
   \le2\eta Y^2+C_\eta(1+H_{\vartheta}^2+X^6),
\end{align*}
and $XL_0\le C(1+X^6+W_\vartheta^2)$. Choosing $\eta$ small, we
obtain \eqref{flux}.

We next test the thermal equation by $\vartheta$. This gives
$$
 \frac{c_v}2(W_\vartheta^2)'+\kappa H_{\vartheta}^2
 =\int\vartheta Q-R\int\rho\vartheta\vd u-R\int\rho\vartheta^2\vd u .
$$
By H\"older's inequality and interpolation between $L^2$ and $L^6$,
$$
 \left|\int\rho\vartheta\vd u\right|\le CW_\vartheta X,\qquad
 \left|\int\rho\vartheta^2\vd u\right|\le\norm{\sqrt\rho\,\vartheta}4^2X
     \le CW_\vartheta^{1/2}H_{\vartheta}^{3/2}X ,
$$
$$
 \left|\int\vartheta Q\right|\le C\norm\vartheta6\norm{\nabla u}{12/5}^2
     \le CH_{\vartheta}X^{3/2}(1+Y+H_{\vartheta})^{1/2}.
$$
By Young's inequality, the second bound is at most
$\eta H_{\vartheta}^2+C_\eta X^4W_\vartheta^2$ and the third at most
$\eta H_{\vartheta}^2+C_\eta(X^3+X^3Y+X^6)$. This proves inequality \eqref{basicb}.

We adapt the material derivative estimates of Huang and Li
\cite[Section 3]{HL} so as to make explicit the dependence on $X$ and $W_\vartheta$, which
may be unbounded as $t\downarrow0$.
With $U_\vartheta=\kappa H_{\vartheta}^2/2-\int \vartheta Q$,
\begin{align}
 B_{\vartheta}&\le C(D+L_0^{1/2}A^{3/2}),\qquad
 |U_\vartheta-\kappa H_{\vartheta}^2/2|\le \kappa H_{\vartheta}^2/4+C L_0^3 A,\label{ellb}\\
 (Y^2)'+cZ^2&\le C(D^2+L_0 A^3),\label{yprime}\\
 U_\vartheta'+cD^2&\le\eta Z^2+C_\eta L_0 A^3,\label{uprime}\\
 (D^2)'+c N^2&\le C L_0 A(B_{\vartheta}^2+Z^2+D^2)+C L_0^2 A^4 .
 \label{dprime}
\end{align}
By interpolation,
$\norm{\nabla u}3^2\le CL_0 A$,
$\norm{\nabla u}{12/5}^4\le CL_0^3 A$,
$\norm{\nabla u}{18/5}^3\le CL_0 A^2$ and
$\norm{\nabla u}4^2+\norm{\theta\nabla u}2\le CL_0^{1/2}A^{3/2}$.
Indeed, $\norm{\nabla u}6\le CA$ by \eqref{ell}, and the exponents follow from
$$
 \norm{\nabla u}3^2\le X\norm{\nabla u}6,\quad
 \norm{\nabla u}{12/5}^4\le X^3\norm{\nabla u}6,\quad
 \norm{\nabla u}{18/5}^3\le X\norm{\nabla u}6^2,\quad
 \norm{\nabla u}4^2\le X^{1/2}\norm{\nabla u}6^{3/2}.
$$
For the last bound we also use
$\norm{\theta\nabla u}2\le X+\norm\vartheta6\norm{\nabla u}3
 \le X+CH_{\vartheta}\sqrt{L_0A}$ and $1\le L_0\le A$.
The heat equation gives
$$
 \kappa B_{\vartheta}=\kappa\norm{\Delta\vartheta}2
 =\norm{c_v\rho\dot\theta-Q+P\vd u}2
 \le C\big(D+\norm{\nabla u}4^2+\norm{\theta\nabla u}2\big),
$$
and
$$
 \left|\int\vartheta Q\right|\le C\norm\vartheta6\norm{\nabla u}{12/5}^2
 \le CH_{\vartheta}(L_0^3A)^{1/2}\le\tfrac\kappa4H_{\vartheta}^2+CL_0^3A .
$$
These two estimates prove \eqref{ellb}.
For $\bD f=\dot f+f\vd u$ one has
$\bD\partial_j f=\partial_j\bD f-\partial_k((\partial_j u_k)f)$
and $\bD P=R\rho\dot\theta$.
The mass equation gives $\bD(\rho f)=\rho\dt f$ and
$\int\bD f=\frac{\dd}{\dd t}\int f$ for smooth $f$ with sufficient decay.
We apply $\bD$ to the momentum equation and test the result by $\dot u$.
By the commutator formula and
$\dt\partial_ju_i=\partial_j\dot u_i-\partial_ju_k\partial_ku_i$, we have
$$
 \rho\dt\dot u=\La\dot u+\vd\mathbb E,\qquad
 |\mathbb E|\le C\big(|\nabla u|^2+P|\nabla u|+\rho|\dot\theta|\big).
$$
The last two terms in the bound for the matrix field $\mathbb E$ come from
$\bD\nabla P=\nabla(\bD P)-\partial_k((\nabla u_k)P)$. Therefore
$$
 \tfrac12(Y^2)'+\mu Z^2+(\mu+\lambda)\norm{\vd\dot u}2^2
 \le CZ\big(\norm{\nabla u}4^2+\norm{\theta\nabla u}2+D\big)
 \le CZ\big(L_0^{1/2}A^{3/2}+D\big).
$$
Young's inequality proves \eqref{yprime}.

We now test the heat equation by $\dot\theta=\vartheta_t+u\cdot\nabla\vartheta$.
Integration by parts gives
$$
 \int\Delta\vartheta\,\dot\theta=-\tfrac12(H_{\vartheta}^2)'
 -\int\partial_j\vartheta\,\partial_ju_k\,\partial_k\vartheta
 +\tfrac12\int\vd u\,|\nabla\vartheta|^2 .
$$
We also write $\int Q\dot\theta=(\int \vartheta Q)'-\int \vartheta\,\bD Q$, which
follows from $\int\bD(\vartheta Q)=\int(\dot\theta Q+\vartheta\bD Q)$. This gives
$$
 U_\vartheta'+c_v D^2\le C\big[
 H_{\vartheta}\sqrt{L_0A}(B_{\vartheta}+Z)+L_0^{1/2}A^{3/2}D+H_{\vartheta} L_0 A^2\big].
$$
Indeed, the diffusion error is bounded by
$C\norm{\nabla u}3\norm{\nabla\vartheta}2\norm{\nabla\vartheta}6\le
C\norm{\nabla u}3H_{\vartheta}B_{\vartheta}$. Since
$|\bD Q|\le C(|\nabla u||\nabla\dot u|+|\nabla u|^3)$,
$$
 \left|\int\vartheta\,\bD Q\right|
 \le C\norm\vartheta6\big(\norm{\nabla u}3Z+\norm{\nabla u}{18/5}^3\big)
 \le CH_{\vartheta}\big(\sqrt{L_0A}\,Z+L_0A^2\big).
$$
The pressure work is at most $C\norm{\theta\nabla u}2D$.
To deduce \eqref{uprime}, we use $H_{\vartheta}\le A$ and \eqref{ellb} to obtain
$$
 H_{\vartheta}\sqrt{L_0A}\,(B_{\vartheta}+Z)\le\eta(D^2+Z^2)+C_\eta L_0A^3,\qquad
 L_0^{1/2}A^{3/2}D\le\eta D^2+C_\eta L_0A^3,
$$
and absorb the terms containing $D^2$ on the left.

Finally, we apply $\bD$ to the thermal equation. By the commutator formula, the
diffusion commutator
$\bD\Delta\vartheta-\Delta\dot\theta$ is the divergence of
$((\vd u)I-\nabla u-(\nabla u)^\top)\nabla \vartheta$.
The pressure terms are bounded pointwise by
$C(\rho|\dot\theta||\nabla u|+P|\nabla\dot u|+P|\nabla u|^2)$.
When the equation is tested by $\dot\theta$, the last of these terms
satisfies
$$
 \int P|\nabla u|^2|\dot\theta|
 \le CN\big(\norm{\nabla u}{12/5}^2+
             \norm{\rho \vartheta}3\norm{\nabla u}4^2\big)
 \le C N L_0 A^2 .
$$
Here we have written $P=R\rho+R\rho \vartheta$ and used
$\norm{\dot\theta}6\le CN$ and $\norm{\rho \vartheta}3\le C\sqrt{L_0 A}$.
Similarly, by the weighted Cauchy--Schwarz inequality, the part of
$P|\nabla\dot u|$ containing $R\rho$ contributes at most $CZD$. The other terms are bounded by
\begin{align*}
 \norm{\nabla\dot\theta}2\norm{\nabla u}3\norm{\nabla\vartheta}6
 &\le CN\sqrt{L_0A}\,B_{\vartheta},\\
 \int|\bD Q||\dot\theta|
 &\le CN\big(\norm{\nabla u}3Z+\norm{\nabla u}{18/5}^3\big)
  \le CN\big(\sqrt{L_0A}\,Z+L_0A^2\big),\\
 \int\rho|\dot\theta|^2|\nabla u|&\le CDN\norm{\nabla u}3
  \le CN\sqrt{L_0A}\,D,\\
 \int\rho|\vartheta||\nabla\dot u||\dot\theta|
 &\le C\norm{\rho\vartheta}3ZN\le CN\sqrt{L_0A}\,Z .
\end{align*}
The total error is therefore bounded by
$$
 CN[\sqrt{L_0 A}(B_{\vartheta}+Z+D)+L_0 A^2]+C ZD .
$$
We absorb $N^2$ by Young's inequality. Since $L_0A\ge1$, we also have
$ZD\le L_0A(Z^2+D^2)$. This proves inequality \eqref{dprime}.

The preceding computations require only the regularity in Huang and Li
\cite[Lemma 2.1, (2.3)]{HL} on compact intervals where $\rho$
is bounded away from zero. Indeed, for $w=(u,\vartheta)$ we have
$w\in C_tH^3\cap L^2_tH^4$. Dividing the equations by $\rho$ gives
$w_t\in L^2_tH^2$. Differentiating once in time and using
$\rho_t\in C_tH^2$ gives $w_{tt}\in L^2_tL^2$. Thus
$\dot w\in L^2_tH^2\cap H^1_tL^2$, and the computations are justified by regularization in time.

\subsection{A weighted estimate for the temperature}\label{adjsect}
Write $f=Q-P\vd u$. If $\int_0^S\norm u\infty^2\,\dd t\le1$,
then for $0<\tau\le S$ and any $\zeta\in L^2(\rho_0\,\dd x)$ we claim
\begin{equation}\label{back}
 \norm{W_\vartheta}{2,(0,\tau)}\le C\left[
  \sqrt\tau\,\norm{\sqrt{\rho_0}\zeta}2+
  \norm{\rho_0\vartheta_0-\rho_0\zeta}{H^{-1}}+
  \int_0^\tau\norm f{H^{-1}}\,\dd t\right].
\end{equation}
The constant is independent of the positive lower bound for $\rho$.
For $0\le t\le\tau$, put $w_{\vartheta}=\rho\vartheta$ and define $\phi\in H^1$ and $h\ge0$ by
$$
 (\rho/\tau-\Delta)\phi=w_{\vartheta},\qquad
 h^2=\langle w_{\vartheta},\phi\rangle
    =\tau^{-1}\norm{\sqrt\rho\,\phi}2^2+\norm{\nabla\phi}2^2 .
$$
Since $\tau\le1$, inequality \eqref{poincare} makes this form uniformly
coercive on $H^1$, so $\phi$ exists uniquely and $\norm{\phi}{H^1}\le C_K h$.
We write $w_{\vartheta}(0)=\rho_0 \zeta+(\rho_0\vartheta_0-\rho_0\zeta)$ and pair it with $\phi(0)$.
Since
$$
 \langle\rho_0\zeta,\phi(0)\rangle
 \le\norm{\sqrt{\rho_0}\zeta}2\norm{\sqrt{\rho_0}\phi(0)}2
 \le\sqrt\tau\,\norm{\sqrt{\rho_0}\zeta}2h(0)
$$
and $\norm{\phi(0)}{H^1}\le C_Kh(0)$, we obtain, after division when $h(0)>0$,
$$
 h(0)\le\sqrt\tau\,\norm{\sqrt{\rho_0}\zeta}2+
           C_K\norm{\rho_0\vartheta_0-\rho_0\zeta}{H^{-1}} .
$$
Conversely, $\zeta=\phi(0)/\tau$ gives $\rho_0\vartheta_0-\rho_0\zeta=-\Delta\phi(0)$.
With this choice, $\sqrt\tau\,\norm{\sqrt{\rho_0}\zeta}2\le h(0)$ and
$\norm{\Delta\phi(0)}{H^{-1}}\le\norm{\nabla\phi(0)}2\le h(0)$.
Thus for $\tau=r_j^2$ we have $h(0)\asymp\sqrt{r_j}p_j$.
This comparison at time zero holds also for the data of
Theorem~\ref{main}, since $w_{\vartheta}(0)\in H^{-1}$ and the tests only
require $\zeta\in L^2(\rho_0\,\dd x)$.

For the smooth approximations, $\rho_t\in C_tL^\infty$ and
$\partial_t w_{\vartheta}\in C_tL^2$ by \cite[Lemma 2.1, (2.3)]{HL}. Differentiating
the inverse of the $C^1$ family $\rho/\tau-\Delta:H^1\to H^{-1}$
gives $\phi\in C^1_tH^1$. Differentiating $h^2=\langle w_{\vartheta},(\rho/\tau-\Delta)^{-1}w_{\vartheta}\rangle$ and using the
symmetry of the inverse, we get
$(h^2)'=2\langle \partial_t w_{\vartheta},\phi\rangle-\tau^{-1}\int\rho_t\phi^2$. By the continuity
equation,
$$
 \langle \partial_t w_{\vartheta},\phi\rangle=\tfrac12(h^2)'+\tfrac1{2\tau}\int\rho_t\phi^2
 =\tfrac12(h^2)'+\tfrac1\tau\int\rho\phi\,u\cdot\nabla\phi .
$$
The last equality uses $\phi^2\in W^{1,1}$ and $\rho u\in L^\infty$. Testing $c_v(\partial_t w_{\vartheta}+\vd(w_{\vartheta}u))-\kappa\Delta\vartheta=f$
by $\phi$, we use
$$
 -\langle\Delta\vartheta,\phi\rangle=\langle\vartheta,-\Delta\phi\rangle
 =\langle\vartheta,w_{\vartheta}-\rho\phi/\tau\rangle
 =W_\vartheta^2-\frac1\tau\int w_{\vartheta}\phi,\quad
 \langle\vd(w_{\vartheta}u),\phi\rangle=-\int\rho\vartheta u\cdot\nabla\phi .
$$
This yields
$$
 \frac{c_v}2(h^2)'+\kappa W_\vartheta^2
 =\frac\kappa\tau\int w_{\vartheta}\phi+
 c_v\int\rho(\vartheta-\phi/\tau)u\cdot\nabla\phi+\langle f,\phi\rangle .
$$
By definition $\int w_{\vartheta}\phi=h^2$. Since $\norm{\sqrt\rho\,\phi}2\le\sqrt\tau\, h$ and
$\norm{\nabla\phi}2\le h$, the convection term is bounded by
$$
 C\norm u\infty(W_\vartheta+\tau^{-1/2}h)h
 \le\tfrac\kappa2W_\vartheta^2+C(\tau^{-1}+\norm u\infty^2)h^2 .
$$
Together with $|\langle f,\phi\rangle|\le C_K\norm f{H^{-1}}h$ this gives
$$
 (h^2)'+c W_\vartheta^2\le C(\tau^{-1}+\norm u\infty^2)h^2+
 C_K\norm f{H^{-1}}h .
$$
Here $\int_0^\tau(\tau^{-1}+\norm u\infty^2)\,\dd t\le2$. Gronwall's inequality gives
$$
 \sup_{[0,\tau]}h^2+\int_0^\tau W_\vartheta^2\,\dd t
 \le C_K\left(h(0)^2+\sup_{[0,\tau]}h\int_0^\tau\norm f{H^{-1}}\,\dd t\right).
$$
Absorbing half the supremum of $h^2$ proves estimate \eqref{back}.
We shall also use the estimate
\begin{equation}\label{fbound}
 \norm f{H^{-1}}\le C X\big(1+\norm{\nabla u}3+\norm{\rho \vartheta}3\big).
\end{equation}
Indeed, $L^{6/5}\hookrightarrow H^{-1}$ by duality and the Sobolev inequality, so
$$
 \norm Q{H^{-1}}\le C\norm{|\nabla u|^2}{6/5}\le CX\norm{\nabla u}3,\qquad
 \norm{\rho\vartheta\vd u}{H^{-1}}\le CX\norm{\rho\vartheta}3 .
$$
The remaining part $R\rho\vd u$ of $P\vd u$ is bounded in $L^2$ by $CX$.

\subsection{Summation over time intervals}
For the inhomogeneous incompressible system, Zhang \cite{Zh} reached the
critical index in $\dot B^{1/2}_{2,1}$ by solving a linear problem for each
frequency block of the initial velocity and summing time-weighted energy
estimates over the blocks. Here we apply the nonlinear estimates to the
solution itself and sum over dyadic time intervals. Time-weighted
estimates for the effective viscous flux and the vorticity were used by
Hoff \cite{Hof} for discontinuous initial densities.
Let $I_j=[r_j^2/4,r_j^2]$ and $I_j^*=I_j\cup I_{j+1}$.
We write $I_j(s)$ when $r_j$ is replaced by $r_j(s)$. Define
\begin{align*}
 e_j&=r_j^{1/2}\big(\sup_{I_j}L_0+\norm{Y+H_{\vartheta}}{2,I_j}\big),&
 w_j&=r_j^{1/2}\big(\sup_{I_j}W_\vartheta+\norm{H_{\vartheta}}{2,I_j}\big),\\
 d_j&=r_j^{3/2}\big(\sup_{I_j} A+\norm{Z+D+B_{\vartheta}}{2,I_j}\big),&
 n_j&=r_j^{5/2}\big(\sup_{I_j}(D+B_{\vartheta})+\norm N{2,I_j}\big).
\end{align*}
For a sequence $b=(b_j)_{j\ge0}$ put $\bar b_j=b_j+b_{j+1}$
and $\norm b{\ell^1}=\sum_{j\ge0}|b_j|$. Set
$\mathcal M=\norm{e}{\ell^1}+\norm{d}{\ell^1}+\norm{n}{\ell^1}$.
Under the bounds in \eqref{base}, we will prove that for $\norm{e}{\ell^1}$ small,
\begin{equation}\label{sum}
 \mathcal M\le C_K(S^{1/4}+\Pi_S).
\end{equation}
For a block of frequency $2^k$, its contribution to $c_j$ is bounded
by $C 2^{k/2}\norm{\Delta_k u_0}2$
times $\min((r_j2^k)^{1/2},(r_j2^k)^{-1/2})$.
The latter has bounded sum in $j$ and the sum tends to zero for
each fixed $k$ as $S$ decreases to zero. After summation, the low frequency block contributes at most $C
S^{1/4}\norm{u_0}2$.

In case \eqref{thermal}(i), we take $\zeta$ in formula \eqref{size} to be
the projection of $\vartheta_0$ onto $|\xi|\le1/r_j$ and apply the
multiplier bound on $H^{-1}$.
An annular block of $\vartheta_0$ contributes at most
$$
 C(1+\norm{\nabla\rho_0}3)\,2^{-k/2}\norm{\Delta_k \vartheta_0}2
 \min\{(r_j2^k)^{1/2},(r_j2^k)^{-1/2}\}.
$$
Indeed, the low projection uses the first factor in the minimum
below the cutoff, and the high projection gains $2^{-k}$ in
$H^{-1}$. Both estimates hold up to a fixed factor on an annulus
meeting the cutoff. The low frequency block contributes at most
$C\sqrt{r_j}\norm{\vartheta_0}{B^{-1/2}}$, where the constant is
increased if necessary to include the values of $r_j$ comparable to one.
Thus
\begin{equation}\label{profile}
 \Pi_S\le C\left(\norm{u_0}{B^{1/2}}
       +(1+\norm{\nabla\rho_0}3)\norm{\vartheta_0}{B^{-1/2}}\right),
 \qquad \lim_{S\downarrow0}\Pi_S=0 .
\end{equation}
The limit follows by dominated convergence of the block sums.
In case \eqref{thermal}(ii) the same limit follows from the bound for
$\sum p_j$ stated after Theorem~\ref{main}.
For comparable radii the respective terms in formula \eqref{size} are
comparable, since this holds for every competitor in the infimum.
If $0<s\le S$, take $J\ge0$ with
$2^{-J-1}\sqrt S<\sqrt s\le2^{-J}\sqrt S$. Pairing index $j$
at $s$ with $j+J$ at $S$, we obtain
$$
 \Pi_s\le\sqrt2\sum_{k\ge J}(c_k+p_k).
$$
Indeed, $k_f$ is nondecreasing and the two weights in $p_j$
increase by at most $\sqrt2$.

To estimate $w_j$, we note that
$$
 \norm u\infty^2\le C X A,\qquad
 \int_{I_j} (X A+W_\vartheta H_{\vartheta})\,\dd t\le C e_j^2,
$$
by estimate \eqref{ell} and interpolation. For the second bound we note that
$|I_j|\le r_j^2$, so that $\norm{L_0}{2,I_j}\le r_j\sup_{I_j}L_0\le
\sqrt{r_j}\,e_j$ and $\norm A{2,I_j}\le C r_j^{-1/2}e_j$. The Cauchy--Schwarz
inequality then gives
$\int_{I_j}L_0A\,\dd t\le Ce_j^2$.
Hence $\int_0^S\norm u\infty^2\,\dd t\le C\sum_j e_j^2$
and the hypothesis of \eqref{back} holds for small $\norm{e}{\ell^1}$.
Since $\norm{\nabla u}3+\norm{\rho \vartheta}3\le C\sqrt{L_0A}$,
\eqref{fbound} and the Cauchy--Schwarz inequality imply
$$
 \int_{I_j}\norm f{H^{-1}}\,\dd t
 \le C\int_{I_j}X\,\dd t+C\norm X{2,I_j}\left(\int_{I_j}L_0A\,\dd t\right)^{1/2}
 \le C\sqrt{r_j}e_j(r_j+e_j)\le C\sqrt{r_j}e_j^2 .
$$
In the last step we use $e_j\ge\sqrt{r_j}\ge r_j$, which holds since $L_0\ge1$.
Taking $\tau=r_j^2$ in estimate \eqref{back} and then the infimum
over $\zeta$, we obtain
\begin{equation}\label{average}
 r_j^{-1/2}\norm{W_\vartheta}{2,(0,r_j^2)}
 \le C q_j,\qquad q_j=p_j+\sum_{k\ge j}2^{(j-k)/2}e_k^2 .
\end{equation}
Here $r_j^{-1/2}\int_0^{r_j^2}\norm f{H^{-1}}\,\dd t\le
C\sum_{k\ge j}(r_k/r_j)^{1/2}e_k^2$ and $r_k/r_j=2^{j-k}$.
We have $\int_0^S X^4\,\dd t\le C\sum_j e_j^4\le C$ for $\norm{e}{\ell^1}\le1$.
We integrate inequality \eqref{basicb} from a point of $I_{j+1}$ at
which $W_\vartheta^2$ does not exceed its average over this interval. By
\eqref{average} this value
is at most $Cq_j^2/r_j$. On $I_j^*$ we have
$$
 r_j\int_{I_j^*} (1+X^3Y+X^6)\,\dd t
 \le C(r_j^3+\bar e_j^4+\bar e_j^6)\le Cq_j^2,
$$
since $q_j\ge e_j^2+2^{-1/2}e_{j+1}^2$ and $e_j\ge\sqrt{r_j}$. Here we use
$$
 \int_{I_j^*} X^3Y\,\dd t\le\sup_{I_j^*} X^3\,|I_j^*|^{1/2}
      \Big(\int_{I_j^*} Y^2\,\dd t\Big)^{1/2}\le Cr_j^{-1}\bar e_j^4,\qquad
 \int_{I_j^*} X^6\,\dd t\le Cr_j^2\sup_{I_j^*} X^6\le Cr_j^{-1}\bar e_j^6 ,
$$
and $r_j^3\le e_j^6\le q_j^2$ for $\norm{e}{\ell^1}\le1$.
Moreover $X^3\le1+X^6$, and the coefficient $1+X^4$ of $W_\vartheta^2$ in
\eqref{basicb} has bounded integral. By Gronwall's inequality,
$$
 r_j\sup_{I_j}W_\vartheta^2+r_j\int_{I_j}H_{\vartheta}^2\,\dd t\le Cq_j^2,
$$
that is,
\begin{equation}\label{wj}
 w_j\le Cq_j .
\end{equation}

Let $v_j$ be the projection of $u_0$ onto $|\xi|\le1/r_j$ and put
$E_j=\int\rho|u-v_j|^2$. By the definition \eqref{size} of $k_{u_0}$ and $c_j$,
$$
 E_j(0)+r_j^2\norm{\nabla v_j}2^2
 \le C\int_{|\xi|>1/r_j}|\widehat u_0|^2\,\dd\xi
    +r_j^2\int_{|\xi|\le1/r_j}|\xi|^2|\widehat u_0|^2\,\dd\xi
 \le Ck_{u_0}(r_j^2)^2= C r_j c_j^2 .
$$
Since $v_j$ does not depend on time, the mass equation gives
$$
 \tfrac12E_j'=\int\rho\dot u\cdot(u-v_j)-\int\rho(u\cdot\nabla v_j)\cdot(u-v_j).
$$
We insert $\rho\dot u=\La u-\nabla(P-R)$ and integrate by parts. The
viscous term is at most $-cX^2+C\norm{\nabla v_j}2^2$ and the pressure term at
most $C(1+W_\vartheta)(X+\norm{\nabla v_j}2)$. By Young's inequality, we have
$$
 E_j'+c X^2\le C(1+W_\vartheta^2+\norm{\nabla v_j}2^2)
                         +C\norm u\infty^2 E_j .
$$
Indeed, the transport error is bounded by
$C\norm u\infty\norm{\nabla v_j}2\sqrt{E_j}$.
Since $\int_0^S\norm u\infty^2\,\dd t\le1$, Gronwall's inequality on
$[0,r_j^2]$ gives
$$
 \int_0^{r_j^2}X^2\,\dd t\le C\left(E_j(0)+r_j^2+r_j^2\norm{\nabla v_j}2^2
       +\int_0^{r_j^2}W_\vartheta^2\,\dd t\right).
$$
By estimate \eqref{average} the last integral is at most $Cr_jq_j^2$, and we obtain
\begin{equation}\label{it}
 r_j^{-1}\int_0^{r_j^2} L_0^2\,\dd t\le C(c_j^2+r_j+q_j^2).
\end{equation}
To pass from this average to $e_j$, set
$\Phi_0=1+\mathcal F+C_2 W_\vartheta^2$ with $C_2$ large.
Then $\Phi_0\asymp L_0^2$, since
$X^2=\norm{\vd u}2^2+\norm\omega2^2$, $\nu\vd u=F+(P-R)$ and
$\norm{P-R}2\le C(1+W_\vartheta)$. We add $C_2$ times \eqref{basicb}
to \eqref{flux}. For $C_2$ large the term $CH_{\vartheta}^2$ in \eqref{flux} is absorbed,
and $C X^3Y\le\eta Y^2+C_\eta X^6$ by Young's inequality. Since
$X^6\le X^4\Phi_0$ up to a constant factor, this gives
\begin{equation}\label{xj}
 \Phi_0'+c(Y^2+H_{\vartheta}^2)\le C(1+X^4)\Phi_0 .
\end{equation}
The average of $\Phi_0$ on $I_{j+1}$ is at most
$Cr_j^{-1}(c_j^2+r_j+q_j^2)$ by \eqref{it}. Applying Gronwall's
inequality from an averaging point on that interval bounds
$$
 r_j\sup_{I_j}\Phi_0+r_j\int_{I_j}(Y^2+H_{\vartheta}^2)\,\dd t
 \le C(c_j^2+r_j+q_j^2),
$$
which yields
$$
 e_j\le C(\sqrt{r_j}+c_j+q_j).
$$
By \eqref{average} and interchange of the sums,
$$
 \norm{q}{\ell^1}\le\norm{p}{\ell^1}+\sum_{k\ge0}e_k^2\sum_{j\le k}2^{(j-k)/2}
 \le \norm{p}{\ell^1}+C\norm{e}{\ell^1}^2 .
$$
Moreover $\sum_j\sqrt{r_j}\le CS^{1/4}$. Summing in $j$ gives
$$
 \norm{e}{\ell^1}\le C_K(S^{1/4}+\Pi_S)+C_K\norm{e}{\ell^1}^2 .
$$
If $C_K\norm{e}{\ell^1}\le1/2$, this bounds $\norm{e}{\ell^1}$ independently of $d_j,n_j$.

To estimate $d_j$, we add inequality \eqref{yprime} to a large multiple
$C_5$ of \eqref{uprime}, with $C_5\eta$ chosen small, and obtain
$$
 (Y^2+C_5U_\vartheta)'+c(Z^2+D^2)\le CL_0A^3 .
$$
We integrate this inequality from an averaging point for $Y^2+H_{\vartheta}^2$ in
$I_{j+1}$, where $Y^2+H_{\vartheta}^2\le Cr_j^{-3}e_{j+1}^2$.
By \eqref{ellb} the quantity $Y^2+C_5U_\vartheta$ is bounded from below by
$c(Y^2+H_{\vartheta}^2)-CL_0^3A$ and from above by $C(Y^2+H_{\vartheta}^2+L_0^3A)$.
After multiplication by $r_j^3$,
$$
 d_j^2\le C(\bar e_j^2+\bar e_j^3\bar d_j).
$$
Here and in the next two estimates all time integrals and suprema
are over $I_j^*$ unless an interval is indicated. Both
$r_j^3\sup L_0^3 A$ and $r_j^3\int L_0 A^3\,\dd t$ are bounded by
$C\bar e_j^3\bar d_j$, since
$$
 \sup L_0^3A\le Cr_j^{-3/2}\bar e_j^3\,r_j^{-3/2}\bar d_j,\qquad
 \int L_0A^3\,\dd t\le\sup(L_0A)\int A^2\,\dd t
 \le Cr_j^{-1/2}\bar e_j\,r_j^{-3/2}\bar d_j\,r_j^{-1}\bar e_j^2 .
$$
The contribution of $L_0$ to $d_j$ is at most $r_je_j$.
By estimate \eqref{ellb}, $\int B_{\vartheta}^2\le C\int(D^2+L_0 A^3)$. The initial average multiplied
by $r_j^3$ is at most $C\bar e_j^2$.
Similarly, we integrate inequality \eqref{dprime} from an averaging
point for $D^2$ in $I_{j+1}$, where $D^2\le Cr_j^{-5}d_{j+1}^2$. Multiplying by $r_j^5$, we obtain
$$
 n_j^2\le C(\bar d_j^2+\bar e_j\bar d_j^3+\bar e_j^4\bar d_j^2).
$$
In this estimate $r_j^5\int L_0A(B_{\vartheta}^2+Z^2+D^2)$ is bounded by
$C\bar e_j\bar d_j^3$ using the supremum of $L_0 A$.
Indeed, $\sup L_0A\le Cr_j^{-2}\bar e_j\bar d_j$ and
$\int(B_{\vartheta}^2+Z^2+D^2)\,\dd t\le Cr_j^{-3}\bar d_j^2$.
The last term is estimated by
$$
 r_j^5\int L_0^2A^4\,\dd t\le r_j^5\sup(L_0^2 A^2)\int A^2\,\dd t
 \le Cr_j^5\,r_j^{-4}\bar e_j^2\bar d_j^2\,r_j^{-1}\bar e_j^2
 =C\bar e_j^4\bar d_j^2,
$$
and the supremum of $B_{\vartheta}$ by means of estimate \eqref{ellb} and
$r_j^5\sup_{I_j} L_0 A^3\le e_jd_j^3$.

Taking square roots and summing over $j$, we obtain
$$
\begin{aligned} \norm{d}{\ell^1}&\le C(\norm{e}{\ell^1}+\norm{e}{\ell^1}^{3/2}\norm{d}{\ell^1}^{1/2}),\\
 \norm{n}{\ell^1}&\le C(\norm{d}{\ell^1}+\norm{e}{\ell^1}^{1/2}\norm{d}{\ell^1}^{3/2}+\norm{e}{\ell^1}^2\norm{d}{\ell^1}).
 \end{aligned}
$$
For example, $\sum_j\bar e_j^{3/2}\bar d_j^{1/2}
\le(\sum_j\bar e_j^3)^{1/2}(\sum_j\bar d_j)^{1/2}$.
These sums are finite for each smooth solution by its $H^3$ bounds
and the equations. By Young's inequality, we have
$\norm{d}{\ell^1}\le C(\norm{e}{\ell^1}+\norm{e}{\ell^1}^3)$ and then $\norm{n}{\ell^1}\le C\norm{e}{\ell^1}$ for
$\norm{e}{\ell^1}\le1$. This proves estimate \eqref{sum}.

\subsection{Choice of the time interval and continuation}\label{cont}
Write $G_*=\sqrt{YZ}+\sqrt{H_{\vartheta}B_{\vartheta}}$. By estimate \eqref{ell} and interpolation,
\begin{equation}\label{Gin}
 \norm F\infty+\norm\omega\infty+\norm \vartheta\infty\le CG_*,
 \qquad \int_{I_j} G_*\,\dd t+r_j\norm{G_*}{2,I_j}\le C d_j .
\end{equation}
The first inequality is the interpolation inequality for $f\in L^6$ with $\nabla f\in L^2\cap L^6$,
$\norm f\infty\le C\norm{\nabla f}2^{1/2}\norm{\nabla f}6^{1/2}$, applied with
$\norm{\nabla(F,\omega)}2\le CY$ and
$\norm{\nabla(F,\omega)}6\le C\norm{\dot u}6\le CZ$.
For the second one we have, by H\"older's inequality in time,
$$
 \int_{I_j}\sqrt{YZ}\,\dd t\le(\sup_{I_j}Y)^{1/2}|I_j|^{3/4}\norm Z{2,I_j}^{1/2}
 \le C(r_j^{-3/2}d_j)^{1/2}r_j^{3/2}(r_j^{-3/2}d_j)^{1/2}=Cd_j,
$$
$$
 r_j\norm{\sqrt{YZ}}{2,I_j}\le r_j(\sup_{I_j}Y)^{1/2}|I_j|^{1/4}\norm Z{2,I_j}^{1/2}
 \le Cd_j,
$$
and the same bounds hold for $\sqrt{H_{\vartheta}B_{\vartheta}}$. The mass equation gives
$\nu\dt\log\rho=-\nu\vd u=R-P-F$. Since $P\ge0$, we have
$\nu\dt\log\rho\le R+\norm F\infty$ along trajectories, and hence
$$
 \norm{\rho(t)}\infty\le\bar\rho\exp\left(\nu^{-1}\Big(RS+\int_0^S\norm F\infty\,\dd t\Big)\right)
 \le\bar\rho\exp\big(C(S+\mathcal M)\big).
$$
Moreover, $\int_0^S W_\vartheta^2\,\dd t\le\sqrt S\sum w_j^2$.
Consequently \eqref{kin} and \eqref{Gin} improve the first two
bounds of \eqref{base} to $3\bar\rho/2$ and $3K/4$
if $S$ and $\mathcal M$ are small enough.

For a fixed smooth solution let $\norm{e(s)}{\ell^1}$ and $\mathcal M(s)$ denote
the sums $\norm{e}{\ell^1}$ and $\mathcal M$ formed with $s$ in place of $S$. The first is continuous and tends to zero as
$s\downarrow0$. Indeed, on each compact interval of smoothness the terms
are continuous in $s>0$ and bounded by $C_{\rm sol}s^{1/4}2^{-j/2}$
by the individual bounds on $X,Y,H_{\vartheta},W_\vartheta$, where $C_{\rm sol}$ depends
on the fixed solution. The constant in the final estimate is
independent of these individual bounds. We choose $\delta>0$ so small that the estimates above apply whenever
$\norm{e(s)}{\ell^1}\le\delta$. We then take $S$ and $\Pi_S$ so small that
$$
 C_K(S^{1/4}+\sqrt2\Pi_S)\le\delta/2
$$
with $C_K$ from estimate \eqref{sum}. By the comparison
$\Pi_s\le\sqrt2\Pi_S$ for $s\le S$, as long as conditions \eqref{base} and $\norm{e(s)}{\ell^1}\le\delta$ hold on
$[0,s]$, we have
$\mathcal M(s)\le\delta/2$ and the improved bounds on
$\rho,\mathcal K$. By continuity, these conditions therefore persist as long as the smooth
solution exists, up to time $S$.
For every $J\ge0$, the intervals associated with the upper time $4^{-J}S$ are precisely the
intervals $I_j$ for $j\ge J$. Thus, whenever the solution exists
through $S$,
$$
 \sum_{j\ge J}(e_j+d_j+n_j)=\mathcal M(4^{-J}S)
 \le C_K\left(2^{-J/2}S^{1/4}+\sum_{j\ge J}(c_j+p_j)\right).
$$
The tails tend uniformly to zero for families with a common
bound on $\Pi_s$ tending to zero as $s\downarrow0$.

For a fixed smooth approximation let $T_*$ be the maximal time
with positive density and the regularity of Huang and Li
\cite[Lemma 2.1, (2.3)]{HL}. Suppose $T_*\le S$.
For $T_*/2<s<T_*$ we have $[T_*/2,s]\subset I_0(s)=[s/4,s]$
with $\sqrt s$ bounded away from zero. Thus on
$[T_*/2,T_*)$ the quantities $X,W_\vartheta,Y,H_{\vartheta},D,B_{\vartheta}$ are bounded and $Z,N$ are square
integrable. Constants for this continuation
argument may depend on the approximation and $T_*$.

We have $\norm{\nabla\vartheta}6\le CB_{\vartheta}$ and $\norm\vartheta\infty\le C\sqrt{H_{\vartheta}B_{\vartheta}}$.
Moreover, $\norm{\vd u}\infty\le C(1+G_*)$ by \eqref{Gin}. Hence
the mass equation and estimate (2.5) of Huang and Li \cite{HL}
preserve the positive lower bounds. For the Lipschitz bound, apply \eqref{Gin} and
\eqref{sum} with upper time $s<T_*$. Uniformly in $s$ we have
$$
 \int_0^s(G_*+tG_*^2)\,\dd t\le C\sum_j(d_j+d_j^2)\le C .
$$
Together with the upper density bound and the initial density norm,
this gives \eqref{lipschitz} on $[0,s]$ by the first part of
Section~\ref{flow}. In particular, $\nabla u\in L^2(T_*/2,T_*;L^\infty)$.
Differentiating the mass equation and using
$\nu\nabla\vd u=\nabla F+R\theta\nabla\rho+R\rho\nabla\vartheta$
gives, for $p=2,6$,
$$
 \frac{\dd}{\dd t}\norm{\nabla\rho}p
 \le C(1+\norm{\nabla u}\infty)\norm{\nabla\rho}p+C(1+Z).
$$
Indeed, \eqref{ell} bounds $\norm{\nabla(F,\omega)}2$ by $CY$ and
$\norm{\nabla(F,\omega)}6$ by $CZ$. Gronwall's inequality and the
div--curl estimate give
$$
 \norm{\nabla\rho}{L^2\cap L^6}+\norm{\nabla^2u}2\le C,\qquad
 \norm{\nabla^2u}6\le C(1+Z).
$$
The thermal equation gives
\begin{equation}\label{bsix}
 \norm{\nabla^2 \vartheta}6\le C\big[N+A(1+\norm{\nabla u}\infty+\norm \vartheta\infty)\big] .
\end{equation}
Here $\norm{\rho\dot\theta}6\le CN$ and
$\norm{\nabla u}6\le CA$. In particular, the constant in
estimate \eqref{bsix} depends only on the physical parameters and
upper bounds for $\rho$ and $\mathcal K$ at the time considered.
For $w=(u,\vartheta)$, inequality \eqref{poincare} and Sobolev
embedding now give
$$
 \norm w{H^2}\le C,\qquad
 \mathcal W=1+\norm{\nabla w}\infty+\norm{\nabla^2 w}6\in L^2(T_*/2,T_*).
$$
Put $M_3=1+\norm{(\rho-1,w)}{H^3}$ and $J_4=\norm{\nabla^4w}2$.
Composition estimates give $\norm{\rho^{-1}-1}{H^3}+\norm{\log\rho}{H^3}
\le C M_3$. We also have $\norm{\nabla(\rho^{-1})}6\le C$ and $\norm{\nabla^3 w}3\le
C M_3^{1/2}J_4^{1/2}$. We divide the last two equations in \eqref{pde}
by $\rho$, differentiate them twice in space and test the results by
$-\La\partial_i\partial_j u$ and $-\Delta\partial_i\partial_j \vartheta$,
respectively, for each fixed pair $i,j\in\{1,2,3\}$. We sum over all ordered pairs. The leading terms control $J_4^2$
by ellipticity. For $(\mathcal P,v)=(\La,u)$ or $(\Delta,\vartheta)$,
$$
 \norm{[\partial_i\partial_j,\rho^{-1}]\mathcal P v}2
 \le C\big(\norm{\nabla(\rho^{-1})}6\norm{\nabla^3 w}3+
           \norm{\nabla^2(\rho^{-1})}3\norm{\nabla^2 w}6\big)
 \le\eta J_4+C_\eta \mathcal W M_3 .
$$
The $H^2$ norms of $u\cdot\nabla w$, $\theta\vd u$ and
$\nabla \vartheta+\theta\nabla\log\rho$ are at most $C M_3$ by the
algebra property of $H^2$. For the heating term, the product rule gives
\begin{align*}
 \norm{\nabla^2(\rho^{-1}Q)}2
 &\le C\big(\norm{\nabla u}\infty\norm{\nabla^3u}2
           +\norm{\nabla^2u}3\norm{\nabla^2u}6\\
 &\qquad+\norm{\nabla(\rho^{-1})}6\norm{\nabla u}6\norm{\nabla^2u}6+
 \norm{\nabla^2(\rho^{-1})}3\norm{\nabla u}\infty\norm{\nabla u}6\big)
 \le C\mathcal W M_3 .
\end{align*}
Differentiating the mass equation three times gives
$$
 \begin{aligned}
 \norm{\dt\nabla^3\rho}2
 &\le C\big(\norm{\nabla u}\infty\norm{\nabla^3\rho}2+
    \norm{\nabla^2\rho}3\norm{\nabla^2u}6+
    \norm{\nabla\rho}6\norm{\nabla^3u}3+J_4\big)\\
 &\le C(\mathcal W M_3+J_4).
 \end{aligned}
$$
The transport contribution $\frac12\int(\vd u)|\nabla^3\rho|^2$
has absolute value at most $C\mathcal W M_3^2$.
Adding the three tested equations and using Young's inequality gives
$$
 \mathcal H'+cJ_4^2\le C \mathcal W^2 M_3^2 ,
$$
where, with the ordered spatial derivatives fixed in Section~\ref{initial},
$$
 2\mathcal H=\norm{\nabla^3\rho}2^2+\mu\norm{\nabla^3u}2^2+
 (\mu+\lambda)\norm{\nabla^2\vd u}2^2+c_v\norm{\nabla^3\vartheta}2^2 .
$$
Since $M_3^2\le C(1+\mathcal H)$, Gronwall's inequality gives a bound
for $M_3$. These energy estimates can be justified by means of spatial
difference quotients.
We now have $w\in L^2(T_*/2,T_*;H^4)$ and the equations give
$w_t\in L^2(T_*/2,T_*;H^2)$. Hilbert space interpolation gives a strong
$H^3$ trace for $w$ at $T_*$. Each third derivative of $\rho$ solves
a transport equation with $L^1(T_*/2,T_*;L^2)$ source by the bounds above.
Integration along the Lipschitz flow gives its strong $L^2$ trace.
The lower orders of $\rho-1$ converge by the continuity equation.
The traces satisfy (2.1) of Huang and Li \cite{HL}, so their
Lemma 2.1 gives a solution starting at $T_*$. The equations identify
the two traces of $\rho_t$ in $H^2$ and of $w_t$ in $H^1$ there.
This extends the solution beyond $T_*$ in the stated class, a contradiction.

\subsection{From negative-order smallness to the Huang--Li energy}
Fix $K=4$ in the bounds \eqref{base} and take
$\mathcal D_0\le1$. We choose $S_0,\eta$ so that for $S\le S_0$
and $\Pi_S\le\eta$ all the preceding smallness conditions hold
and $\mathcal M$ is sufficiently small for the following absorption.
We apply estimate \eqref{back} with $\zeta=0$ and $\tau=S$. From estimate \eqref{fbound}
and the bounds preceding estimate \eqref{average},
$$
 \norm{W_\vartheta}{2,(0,S)}\le C\norm{\rho_0\vartheta_0}{H^{-1}}
  +C(\sqrt S+\mathcal M)\norm X{2,(0,S)} .
$$
Here $\int_0^S\norm f{H^{-1}}\,\dd t$ is bounded by means of
$\int_0^SX\,\dd t\le\sqrt S\norm X{2,(0,S)}$ and
$\int_0^SL_0A\,\dd t\le C\sum_je_j^2\le C\mathcal M^2$.
We square this bound and integrate \eqref{kin} over $[0,S]$ to get
$$
 \sup_{[0,S]}\mathcal K+c\int_0^SX^2\,\dd t
 \le2\mathcal K(0)+C\norm{\rho_0\vartheta_0}{H^{-1}}^2
   +C(S+\mathcal M^2)\int_0^SX^2\,\dd t .
$$
Absorbing the last term, we obtain
\begin{equation}\label{convert}
 \sup_{[0,S]}\mathcal K+\int_0^S(X^2+W_\vartheta^2)\,\dd t
   \le C\mathcal D_0 .
\end{equation}
This estimate is independent of $W_\vartheta(0)$.
Since the average of $W_\vartheta^2$ over $[S/2,3S/4]$ is at most
$4S^{-1}\int_0^SW_\vartheta^2\,\dd t$, we can
choose $\tau\in[S/2,3S/4]$ with $W_\vartheta(\tau)^2\le C_S\mathcal D_0$.
On this interval $H_{\vartheta}+B_{\vartheta}+X\le C_S$ by estimate \eqref{sum}. Since
$\norm{a(\tau)}2\le C\mathcal D_0^{1/2}$, it follows from
inequality \eqref{poincare} that
$$
 \norm{\vartheta(\tau)}2\le C_S\mathcal D_0^{1/3},\qquad
 \norm{\vartheta(\tau)}\infty\le C\norm{\vartheta(\tau)}2^{1/4}B_{\vartheta}(\tau)^{3/4}
 \le C_S\mathcal D_0^{1/12}.
$$
Consequently $1/2\le\theta(\tau)\le3/2$ for small $\mathcal D_0$.
By Taylor's formula and estimate \eqref{convert}, the initial
energy of Huang and Li \cite[formula (1.8)]{HL} at time $\tau$ satisfies
$$
 \E_{\rm HL}(\tau)=\E(\tau)+c_v\int\rho(\tau)
      (\theta(\tau)-1-\log\theta(\tau))\le C_S\mathcal D_0 .
$$
At $\tau$ the perturbations belong to $H^3$ and $X(\tau)\le C_S$.
The upper density bound is strict,
$\norm{\rho(\tau)}\infty\le3\bar\rho/2<2\bar\rho$.
The density and temperature have positive lower bounds for each
smooth approximation. Hence the data at time $\tau$ satisfy conditions (2.1), (3.5) and (3.8)
of Huang and Li \cite{HL} with density parameter $2\bar\rho$ and
gradient bound $1+C_S$ once $\mathcal D_0$ is sufficiently small.
By Proposition 5.1 of Huang and Li \cite{HL}, the smooth solution
starting at $\tau$ exists globally and satisfies their estimates (3.6).
By local uniqueness it coincides on $[\tau,S]$ with the solution
constructed above. Thus $\rho\le4\bar\rho$ and
\begin{equation}\label{long}
 \sup_{t\ge S}(\E+X+Y+H_{\vartheta}+D)
 +\int_S^\infty (X^2+H_{\vartheta}^2+Y^2+Z^2+D^2+N^2)\,\dd t\le C_S .
\end{equation}
Although $\tau$ may depend on the approximation, the weight
$\min(1,t-\tau)$ in \cite[estimates (3.2)--(3.4), (3.6) and (3.9)]{HL}
is at least $S/4$ for $t\ge S$.
On $[S,\infty)$, using their notation for $A_2,A_3,A_4$, $A_2$ controls $\sup W_\vartheta^2$ and
$\int(X^2+H_{\vartheta}^2)$, $A_3$ controls $\sup(X^2+Y^2+H_{\vartheta}^2)$ and
$\int(Y^2+Z^2+D^2)$, and $A_4$ controls $\sup D^2+\int N^2$.
Their estimate (3.9) bounds $\mathcal K$. These constants are
independent of density derivatives and positive lower bounds.
It follows from estimate \eqref{ellb} that $B_{\vartheta}$ is bounded there as well.

\section{Lipschitz and Besov estimates at the endpoint}\label{dens}
\subsection{Mean oscillations along the flow}\label{flow}
We prove the flow estimate used for continuation in Section~\ref{cont}.
For a smooth solution on $[0,T]$, the only bounds needed for this
estimate are those on the density from above, its initial norm
in \eqref{bdens} or \eqref{dini}, and $\int_0^T(G_*+tG_*^2)\,\dd t$.
With $C_T$ depending on these bounds, the physical parameters
and an upper bound for $T$, we claim
\begin{equation}\label{lipschitz}
 L_u=\norm{\nabla u}\infty\le C_T(1+G_*),\qquad
 \int_0^T (L_u+tL_u^2)\,\dd t\le C_T .
\end{equation}
For any bounded function $f$ define
$$
 O_r(f)=\sup_x \frac{1}{|B_r|^2}
    \int_{B_r(x)}\int_{B_r(x)} |f(y)-f(z)|\,\dd y\,\dd z,\qquad
 \Omega(f)=\sum_{k\in\mathbb Z}O_{2^k}(f).
$$
The product inequality
$\Omega(fh)\le\norm f\infty\Omega(h)+\norm h\infty\Omega(f)$
is immediate. For $f\in L^2\cap L^\infty$ one has, with
$\CZ_{ik}=\partial_i\partial_k\Delta^{-1}$,
\begin{equation}\label{Rbound}
 \norm{\CZ_{ik} f}\infty\le C(\norm f\infty+\Omega(f)).
\end{equation}
Indeed, $\CZ_{ik}f$ is the sum of a constant multiple of $f$ and a principal
value integral with kernel $k_{ik}(x-y)$, where $|k_{ik}(y)|\le C|y|^{-3}$ and $k_{ik}$ has
zero mean on each spherical annulus. With $\bar f$ the mean of $f$ over $B_r(x)$,
$$
 \begin{aligned}
 \left|\int_{r/2<|x-y|<r}k_{ik}(x-y)f(y)\,\dd y\right|
 &=\left|\int_{r/2<|x-y|<r}k_{ik}(x-y)(f(y)-\bar f)\,\dd y\right|\\
 &\le\frac C{|B_r|}\int_{B_r(x)}|f(y)-\bar f|\,\dd y\le CO_r(f).
 \end{aligned}
$$
Summing over $r=2^j$, $j\in\mathbb Z$, gives \eqref{Rbound}. The convergence at large radii also
follows from $f\in L^2$.

Write $X_{s,t}$ for the flow from time $s$ to time $t$, so that
$\partial_t X_{s,t}(y)=u(t,X_{s,t}(y))$ and $X_{s,s}=\mathrm{Id}$.
Put $Y_{s,t}=X_{s,t}^{-1}=X_{t,s}$. Let $Y_*$ be any flow map
between two times in $[0,t]$, $t\le T$.
Its Lipschitz constant is at most $\Lambda(t)=\exp(\int_0^t L_u)$ and
its Jacobian and inverse Jacobian determinants are bounded by $C_T$
independently of $\Lambda(t)$, since $\norm{\vd u}\infty\le C(1+G_*)$
by the flux identity and the first inequality in \eqref{Gin}.
For $f\in L^6$, $\nabla f\in L^p$, $p>3$, Morrey's inequality gives
$$
 |f(Y_*(y))-f(Y_*(z))|\le C|Y_*(y)-Y_*(z)|^{1-3/p}\norm{\nabla f}p
 \le C(\Lambda(t)r)^{1-3/p}\norm{\nabla f}p,\qquad y,z\in B_r(x),
$$
and by H\"older's inequality and a change of variables the mean of
$|f\circ Y_*|$ over $B_r(x)$ is at most
$|B_r|^{-1/6}\norm{f\circ Y_*}6\le C_Tr^{-1/2}\norm f6$. Hence
$$
 O_r(f\circ Y_*)\le C_T\min\big\{
 (\Lambda(t)r)^{1-3/p}\norm{\nabla f}p,\ \norm f\infty,\
 r^{-1/2}\norm f6\big\}.
$$
For $p=6$ we split the range of radii at $r_*/\Lambda(t)$ and $r_*$,
where
$r_*=\norm f6/\norm{\nabla f}6$ if $f\ne0$. The sums over dyadic radii in the two outer ranges satisfy
$$
 \sum_{r\le r_*/\Lambda(t)}(\Lambda(t)r)^{1/2}\norm{\nabla f}6
 \le Cr_*^{1/2}\norm{\nabla f}6,\qquad
 \sum_{r\ge r_*}r^{-1/2}\norm f6\le Cr_*^{-1/2}\norm f6,
$$
and both right-hand sides equal
$C\sqrt{\norm f6\norm{\nabla f}6}$. The intermediate range contains at most
$C(1+\log\Lambda(t))$ dyadic radii, and there we use
$\norm f\infty\le C\sqrt{\norm f6\norm{\nabla f}6}$. We obtain
\begin{equation}\label{osc}
 \Omega(f\circ Y_*)\le
 C_T(1+\log \Lambda(t))\sqrt{\norm f6\norm{\nabla f}6}.
\end{equation}
The logarithmic dependence on $\Lambda(t)$ is the counterpart, for the
seminorm $\Omega$, of the estimate of Vishik \cite{Vi} for the composition of
functions in Besov spaces with measure preserving maps.
Assume first that \eqref{bdens} holds.
We apply estimate \eqref{osc} separately to each dyadic block of the initial density. By Bernstein's inequality,
$$
 \sqrt{\norm{\Delta_k a_0}6\norm{\nabla\Delta_k a_0}6}
     \le C 2^{3k/2}\norm{\Delta_k a_0}2 .
$$
For the low frequency block the corresponding square root is at most
$C\norm{a_0}2$. By subadditivity of $\Omega$ and uniform convergence
of the series, we obtain
\begin{equation}\label{aosc}
 \Omega(a_0\circ Y_*)\le C_T(1+\log \Lambda(t))\norm{a_0}{B^{3/2}} .
\end{equation}
Under condition \eqref{dini}, for $r\le 1/(2\Lambda(t))$ we replace
Morrey's bound by the modulus of continuity of $\rho_0$ at
$2\Lambda(t)r$. The corresponding sum is finite by condition
\eqref{dini}. Since $\rho_0$ is bounded, the remaining radii up to one
contribute at most $C(1+\log \Lambda(t))$. For $r>1$ we use
$O_r(\rho_0\circ Y_*)=O_r(a_0\circ Y_*)\le C_T r^{-1/2}\norm{a_0}6$,
since adding a constant leaves the mean oscillation unchanged.

On each backward trajectory ending at time $t$, the density satisfies
$$
 \nu\dt\rho=(R-F)\rho-R(1+\vartheta)\rho^2 .
$$
Indeed, $\nu\dt\rho=-\nu\rho\vd u=-\rho(F+P-R)$ and $P=R\rho(1+\vartheta)$.
Along the trajectories of two terminal points denote the values of the density
by $\rho_1,\rho_2$, and use the same indices for $F,\vartheta$. Then
\begin{align*}
 \nu\frac{\dd}{\dd s}(\rho_1-\rho_2)
 ={}&\big[R-F_1-R(1+\vartheta_1)(\rho_1+\rho_2)\big](\rho_1-\rho_2)\\
 &-\rho_2(F_1-F_2)-R\rho_2^2(\vartheta_1-\vartheta_2).
\end{align*}
By \eqref{Gin} the coefficient of $\rho_1-\rho_2$ is bounded by $C(1+G_*)$,
which is integrable in time. Applying Gronwall's inequality and averaging over both terminal points, we obtain
\begin{align*}
 \Omega(\rho(t))&\le C_T\Big(\Omega(a_0\circ Y_{0,t})
  +\int_0^t\sum_{f=F,\vartheta}\Omega(f(s)\circ Y_{s,t})\,\dd s\Big)\\
 &\le C_T(1+\log \Lambda(t)) .
\end{align*}
Here $\norm F6+\norm\omega6\le CY$,
$\norm{\nabla F}6+\norm{\nabla\omega}6\le CZ$ by estimate \eqref{ell}.
The corresponding bounds for $\vartheta$ are $CH_{\vartheta},CB_{\vartheta}$.
The initial term is controlled by estimate \eqref{aosc} or by the
preceding bound under condition \eqref{dini}.
By estimate \eqref{osc} the integral is at most
$C_T(1+\log \Lambda(t))\int_0^t G_*$.
Applying estimate \eqref{osc} to the identity map, we also have
$\Omega(F)+\Omega(\omega)+\Omega(\vartheta)\le C G_*$.
The gradient of $u$ is a linear combination of the functions $\CZ_{ik}\vd u$ and
$\CZ_{ik}\omega_l$, where $\nu\vd u=F+(P-R)$. By \eqref{Rbound},
$$
 L_u\le C\big(\norm{(F,\omega,P-R)}\infty+\Omega(F)+\Omega(\omega)+\Omega(P-R)\big).
$$
Since $P-R=R(a+\rho \vartheta)$, the product inequality gives
$$
 \Omega(P-R)\le C\big((1+\norm\vartheta\infty)\Omega(\rho)+\Omega(\vartheta)\big)
 \le C_T(1+G_*)(1+\log\Lambda(t)).
$$
As $\log\Lambda(t)=\int_0^tL_u$, this
yields
$$
 L_u(t)\le C_T(1+G_*(t))\left(1+\int_0^t L_u(s)\,\dd s\right).
$$
For $y(t)=1+\int_0^tL_u$ this reads $y'\le C_T(1+G_*)y$. Since $G_*\in L^1(0,T)$,
Gronwall's inequality bounds $\int_0^T L_u\,\dd t$. Substitution
gives the pointwise bound in \eqref{lipschitz}. Since
$tL_u^2\le C_T(t+tG_*^2)$, integration gives the weighted estimate.

A superscript $\delta$ denotes a quantity formed from the regularized
data in \eqref{approx} or the corresponding smooth solution. Suprema
over $\delta$ are taken over sufficiently small $\delta>0$ on the
common existence interval. We apply \eqref{lipschitz} with
$T=S$ for local existence or any finite $T\ge S$ after the restart.
The required integral of $G_*+tG_*^2$ is bounded by \eqref{Gin} and
\eqref{sum} up to $S$, and by \eqref{long} thereafter.
Hereafter $C_T$ may also depend on the bounds in \eqref{base},
\eqref{sum} and, after the restart, \eqref{long}.

We next derive a modulus of continuity in space that is common to all
approximations of a fixed initial density. For $h\ge0$ set $\operatorname{osc}_f(h)=\sup_{|x-y|\le h}|f(x)-f(y)|$.
By formula \eqref{approx}, $\operatorname{osc}_{\rho_0^\delta}\le\operatorname{osc}_{\rho_0}$.
We split the integral along trajectories at time $4^{-J}S$.
Up to this time we use \eqref{Gin}. On $[4^{-J}S,T]$, we apply
Morrey's inequality. Indeed, $\norm{\nabla F}6+\norm{\nabla\vartheta}6
\le C(Z+B_{\vartheta})$ and
$\int_{I_j}(Z+B_{\vartheta})\,\dd t\le C r_j^{-1/2}d_j$.
By \eqref{sum}, \eqref{long} and \eqref{ellb}, the integral of $Z+B_{\vartheta}$
over $[4^{-J}S,T]$ is bounded by $C_{T,J}$ independently of $\delta$.
Since the Lipschitz constants of the flows are uniformly bounded,
$$
 \sup_{\delta,\,0\le t\le T}\operatorname{osc}_{\rho^\delta(t)}(h)
 \le C_T\left(\operatorname{osc}_{\rho_0}(C_T h)
       +\sup_\delta\sum_{j\ge J} d_j^\delta\right)+C_{T,J}h^{1/2}.
$$
By the tail bound in Section~\ref{est} and the contraction of the
initial profiles proved in Section~\ref{sec:limit}, the sum is
uniformly small for large $J$. We fix such a $J$ and then let $h$ tend to zero.

To estimate the derivatives of the density, we note that
$$
 \norm{(\nabla F,\nabla\omega,\nabla \vartheta)}3\le C G_*,\qquad
 \norm{(\nabla F,\nabla\omega,\nabla \vartheta)}2\le C(Y+H_{\vartheta}).
$$
Both bounds are integrable in time by estimates \eqref{sum} and \eqref{long}.
We consider the differentiated continuity equation
\begin{equation}\label{trans}
 \dt\nabla\rho=-(\nabla u)^\top\nabla\rho
         -\nabla\rho\,\vd u-\rho\nabla\vd u
\end{equation}
and the identity $\nu\nabla\vd u=\nabla F+R\theta\nabla\rho+R\rho\nabla \vartheta$. Since $\norm\theta\infty\le C(1+G_*)$, along the flow we have for $p=2,3$
$$
 \norm{\nabla\rho(t)}p\le C_T\norm{\nabla\rho_0}p
 +C_T\int_0^t\big[(1+L_u+G_*)\norm{\nabla\rho}p
     +\norm{\nabla F}p+\norm{\nabla\vartheta}p\big]\dd s .
$$
Gronwall's inequality and the div--curl estimate
$\norm{\nabla^2u}p\le C(\norm{\nabla\vd u}p+\norm{\nabla\omega}p)$ give
\begin{equation}\label{grad}
 \sup_{[0,T]}\norm{\nabla\rho}{L^2\cap L^3}
 +\int_0^T\norm{\nabla^2u}{L^2\cap L^3}\,\dd t\le C_T,\qquad
 \norm{\nabla^2u}2\le C_T A .
\end{equation}
The last inequality follows from $\norm{\vartheta\nabla\rho}2\le
CH_{\vartheta}\norm{\nabla\rho}3$.
From $\rho_t=-u\cdot\nabla\rho-\rho\vd u$ we get
$\norm{\rho_t}2\le\norm u6\norm{\nabla\rho}3+CX\le C_T X$, and we have
$\norm u\infty\le C\norm{\nabla u}2^{1/2}\norm{\nabla u}6^{1/2}\le C\sqrt{XA}$. In particular $u\in L^1_t W^{1,\infty}$.

For the temperature gradient put
$\ell_j=r_j\norm{1+L_u+\norm \vartheta\infty}{2,I_j}$. Then
$\ell_j\le C_T(r_j^2+d_j)$. By estimate \eqref{bsix} and the definition of $d_j$,
$$
 r_j^{5/2}\norm{\norm{\nabla^2\vartheta}6}{2,I_j}
 \le C_T(n_j+d_j \ell_j).
$$
Hence, by interpolation and H\"older's inequality,
$$
 \int_{I_j}\sqrt t\,\norm{\nabla \vartheta}\infty\,\dd t
 \le Cr_j\int_{I_j}\sqrt{B_{\vartheta}\norm{\nabla^2\vartheta}6}\,\dd t
 \le C\sqrt{d_j(n_j+d_j \ell_j)} .
$$
This is summable. Also
\begin{align*}
 \int_{I_j}\left(t^{-1/2}(X^2+W_\vartheta^2)+\sqrt t\,A^2\right)\dd t
 &\le C e_j^2,\\
 \int_{I_j}(\norm{\nabla u}3^2+\norm{\rho \vartheta}3^2)\dd t
 &\le C\int_{I_j} L_0 A\,\dd t\le C e_j^2 .
\end{align*}
These estimates, \eqref{poincare} and \eqref{long} give all the
time integrals in \eqref{reg}. On compact subintervals of $(0,T]$
we also have $u,\vartheta$ bounded in $L^\infty H^2$ and $u_t,\vartheta_t$ in
$L^2H^1$. The latter follows from inequality \eqref{poincare}, applied to the
material derivatives, and from the estimate, for $f=u,\vartheta$,
$$
 \norm{\nabla(u\cdot\nabla f)}2
 \le C(\norm{\nabla u}3\norm{\nabla f}6+
             \norm u\infty\norm{\nabla^2 f}2).
$$

\subsection{Besov estimates}\label{propagate}
We use the algebra property of $B^{3/2}$ and the boundedness
of multiplication by its elements on $B^{1/2}$. To estimate the gradient of the density we need the more precise bound
\begin{equation}\label{tame}
 \norm{fg}{B^{1/2}}\le C\big(
 \norm f\infty\norm g{B^{1/2}}+\norm g3\norm f{B^{3/2}}\big).
\end{equation}
To prove this, put $\delta_yf(x)=f(x+y)-f(x)$ and use the equivalent norm
$$
 \norm f{B^{1/2}_{p,1}}\simeq\norm fp
 +\int_{|y|\le1}|y|^{-1/2}\norm{\delta_yf}p\,\frac{\dd y}{|y|^3},
 \qquad p=2,6 .
$$
Since $\delta_y(fg)=f(\cdot+y)\,\delta_yg+g\,\delta_yf$, H\"older's inequality gives
$$
 \norm{\delta_y(fg)}2\le\norm f\infty\norm{\delta_yg}2+\norm g3\norm{\delta_yf}6 .
$$
We integrate in $y$ and use
$\norm{fg}2\le\norm f\infty\norm g2$ together with the
embedding $B^{3/2}\hookrightarrow B^{1/2}_{6,1}$, which follows from
Bernstein's inequality.
We also use
\begin{equation}\label{prod}
 \norm{fg}{B^{-1/2}}\le C\norm f{B^{1/2}}\norm g{B^{1/2}}.
\end{equation}
For the algebra property, the multiplier estimate and inequality
\eqref{prod}, we apply the product law of Chikami and Danchin
\cite[Proposition 4.1]{CD} with $n=3$, $p=2$ and their
$(\nu,\sigma)$ equal to $(0,3/2)$, $(0,1/2)$ and $(1,-1/2)$,
respectively. Indeed, $B^s\hookrightarrow\dot B^s_{2,1}$ for
$s>0$ by geometric summation at low frequencies. The inhomogeneous
low block of $fg$ is bounded in $L^2$ by $C\norm f2\norm g2$.

On $[0,T]$ put
$$
 R_1(t)=\norm{a(t)}{B^{3/2}},\qquad U_1(t)=\norm{\nabla u(t)}{B^{3/2}},
 \qquad h(t)=1+\norm{(F,\omega,\vartheta)(t)}{B^{3/2}} .
$$
We have $\int_0^T h\,\dd t\le C_T$. Indeed, for $k\ge0$
$$
 2^{3k/2}\norm{\Delta_kf}2\le C\min\big(2^{k/2}\norm{\nabla f}2,\
     2^{-k/2}\norm{\nabla^2f}2\big).
$$
Splitting the sum over $k$ at $2^k\simeq\norm{\nabla^2f}2/\norm{\nabla f}2$ gives
$$
 \norm f{B^{3/2}}\le C\left(\norm f2+
     \sqrt{\norm{\nabla f}2\norm{\nabla^2 f}2}\right).
$$
For $F,\omega$ the two derivative bounds are $CY,C_T Z$ by
estimate \eqref{ell} and
$\norm{\nabla(\rho\dot u)}2\le C(1+\norm{\nabla\rho}3)Z$.
For $\vartheta$ the corresponding bounds are $H_{\vartheta},B_{\vartheta}$.
The terms with square roots are integrable in time by estimates
\eqref{Gin} and \eqref{long}, and the low frequencies are controlled by
$\norm{(F,\omega,\vartheta)}2\le C_T(L_0+H_{\vartheta})$.

In particular $\vartheta\in L^1_tB^{3/2}$ under either density assumption.
For the following estimate on the density we assume \eqref{bdens}.
Since the Riesz transforms are bounded on the $L^2$ blocks,
$$
 U_1\le C\norm{(\vd u,\omega)}{B^{3/2}}
 \le C\big(\norm{(F,\omega)}{B^{3/2}}+\norm{P-R}{B^{3/2}}\big).
$$
The algebra property applied to $P-R=R(a+\vartheta+a\vartheta)$ bounds the last
norm by $C(R_1+h+R_1h)$, and we obtain
\begin{equation}\label{U1}
 U_1\le C_T h(1+R_1).
\end{equation}

The right side of \eqref{trans} has $B^{1/2}$ norm at most
$$
 C_T(L_u R_1+U_1).
$$
Indeed, by \eqref{tame} and the $L^3$ bound on $\nabla\rho$ in \eqref{grad},
$$
 \norm{(\nabla u)^\top\nabla\rho}{B^{1/2}}+\norm{\nabla\rho\,\vd u}{B^{1/2}}
 \le C\big(L_u\norm{\nabla\rho}{B^{1/2}}+\norm{\nabla\rho}3\norm{\nabla u}{B^{3/2}}\big)
 \le C_T(L_uR_1+U_1).
$$
For the last term we use that multiplication by $\rho$ is bounded on
$B^{1/2}$ with norm at most $C(1+\norm{\nabla\rho}3)$. The composition operators associated
with the flow and its inverse are uniformly bounded on $L^2$ and
$H^1$ by estimate \eqref{lipschitz}. Interpolation gives the same bound on
$B^{1/2}$. Integrating equation \eqref{trans} along trajectories, and using
$\norm a{B^{3/2}}\le C(\norm a2+\norm{\nabla a}{B^{1/2}})$, gives
$$
 R_1(t)\le C_T\left(1+R_1(0)+\int_0^t (L_u R_1+U_1)\,\dd s\right).
$$
By \eqref{U1} the integrand is at most $C_T(L_u+h)(1+R_1)$, and $L_u+h$ is integrable
by \eqref{lipschitz} and the bound on $\int_0^Th$. Gronwall's inequality bounds
$R_1$, and then \eqref{U1} bounds $\int_0^TU_1$. We obtain
\begin{equation}\label{Bbound}
 \sup_{[0,T]}\norm a{B^{3/2}}+
 \int_0^T(\norm u{B^{5/2}}+\norm \vartheta{B^{3/2}})\,\dd t\le C_T .
\end{equation}
Here the low frequency block of $u$ is controlled by inequality
\eqref{poincare}. The remaining estimates in this section hold under
either density assumption. By interpolation and \eqref{grad},
$$
 \norm u{B^{3/2}}^2\le C_T(\norm u2^2+X A),\qquad
 \norm{\rho \vartheta}{B^{1/2}}^2\le C_T W_\vartheta(W_\vartheta+H_{\vartheta}).
$$
The second inequality follows from $\norm{\nabla(\rho \vartheta)}2\le
C_T H_{\vartheta}$ and interpolation between $L^2$ and $H^1$ by dyadic summation. Hence
\begin{equation}\label{Bsquare}
 u\in L^2_t B^{3/2},\qquad \nabla u,\ \rho \vartheta\in L^2_t B^{1/2}
\end{equation}
with uniform bounds by the estimates on $I_j$ and \eqref{long}.

\section{Passage to the limit, uniqueness and initial traces}\label{sec:limit}
\subsection{Approximation of the data}\label{approxsect}
Let $j_\delta$ be a nonnegative standard mollifier. We approximate
the conservative thermal datum by setting
\begin{equation}\label{approx}
 \rho_0^\delta=\frac{j_\delta*\rho_0+\delta}{1+\delta},\qquad
 u_0^\delta=j_\delta*u_0,\qquad
 \theta_0^\delta=\frac{j_\delta*(\rho_0\theta_0)+\delta}
                        {j_\delta*\rho_0+\delta}.
\end{equation}

Both scalar fields have positive lower bounds for fixed $\delta$ and
$\rho_0^\delta\le\bar\rho$. Since $\rho_0 \vartheta_0\in B^{-1/2}$, its
mollification belongs to $H^3$ and division by $j_\delta*\rho_0+\delta$
preserves $H^3$. Hence all three perturbations have the required
regularity. We have $u_0^\delta\to u_0$ in $B^{1/2}$,
$\rho_0^\delta \vartheta_0^\delta\to\rho_0 \vartheta_0$ in $B^{-1/2}$ and
$a_0^\delta\to a_0$ uniformly and in $H^1\cap W^{1,3}$.
Under condition \eqref{bdens}, convergence holds also in $B^{3/2}$.
Under condition \eqref{dini}, the Dini sum does not increase. Since
$G(r)\le C(r-1)^2$ on the density range, strong $L^2$ convergence
of $a_0^\delta,u_0^\delta$ and uniform integrability give
$\mathcal K^\delta(0)\to\mathcal K(0)$. Thus
$\mathcal D_0^\delta\to\mathcal D_0$.

We claim that $\Pi_s^\delta\le\Pi_s$ for every $s$. The velocity
part follows from Fourier contraction. For each admissible $\zeta$ in formula \eqref{size} we set $\zeta^\delta=(j_\delta*(\rho_0\zeta))/(j_\delta*\rho_0+\delta)$.
Then
$$
 \rho_0^\delta |\zeta^\delta|^2\le
 \frac{j_\delta*(\rho_0 |\zeta|^2)}{1+\delta},\qquad
 \rho_0^\delta(\vartheta_0^\delta-\zeta^\delta)=
 \frac{j_\delta*(\rho_0 \vartheta_0-\rho_0 \zeta)}{1+\delta}.
$$
The first bound follows from the Cauchy--Schwarz inequality
$|j_\delta*(\rho_0\zeta)|^2\le(j_\delta*\rho_0)\,j_\delta*(\rho_0|\zeta|^2)$ and the
definition of $\rho_0^\delta$ in \eqref{approx}. For the identity we note that
$$
 \rho_0^\delta\vartheta_0^\delta
 =\frac{j_\delta*(\rho_0\theta_0)+\delta-(j_\delta*\rho_0+\delta)}{1+\delta}
 =\frac{j_\delta*(\rho_0\vartheta_0)}{1+\delta},\qquad
 \rho_0^\delta \zeta^\delta=\frac{j_\delta*(\rho_0\zeta)}{1+\delta},
$$
and that convolution with $j_\delta$ is a contraction on $H^{-1}$. Taking the infimum over $\zeta$, we find that $p_j^\delta\le p_j$
at each radius. Together with $c_j^\delta\le c_j$, this bounds all
the tails by those of the original data. In case \eqref{thermal}(ii)
we take $\zeta=\vartheta_0$, so that $\zeta^\delta=\vartheta_0^\delta$.
Integrating the preceding bound on $\rho_0^\delta|\zeta^\delta|^2$, we obtain
\begin{equation}\label{jensen}
 \norm{\sqrt{\rho_0^\delta}\,\vartheta_0^\delta}2^2
 \le (1+\delta)^{-1}\norm{\sqrt{\rho_0}\,\vartheta_0}2^2 .
\end{equation}

For local existence choose $K>2(1+\mathcal K(0))$ and then $S$ as
in Section~\ref{est}. For the global assertion we take for $\eps(S)$ one half of the threshold
for $\mathcal D_0$ obtained for smooth data. All estimates apply uniformly for small
$\delta$, including the smallness of the dyadic tails. In particular
\begin{equation}\label{tails}
 t^{1/4}(X(t)+W_\vartheta(t))=o(1),\qquad
 \int_0^t(X^2+W_\vartheta^2)\,\dd s=o(\sqrt t)
\end{equation}
uniformly as $t\downarrow0$. Indeed, for $t\in I_j$ we have
$t^{1/4}(X+W_\vartheta)\le r_j^{1/2}\sup_{I_j}L_0\le e_j$, and
$\int_{I_j}(X^2+W_\vartheta^2)\,\dd t\le C r_j e_j^2$. Summing the latter over
$k\ge j$ gives at most $Cr_j\sup_{k\ge j}e_k^2$, and the tails of $(e_j)$ are
uniformly small.

By the spatial modulus and the $L^2$ bound on $\rho_t$ in space-time,
the densities are locally uniformly precompact up to zero.
Indeed, let $0\le s<t\le T$. We compare $\rho^\delta(t,x)$ and $\rho^\delta(s,x)$
with their averages over $B_h(x)$. The difference of the averages is at most
$$
 |B_h|^{-1/2}\norm{\rho^\delta(t)-\rho^\delta(s)}2
 \le Ch^{-3/2}|t-s|^{1/2}\norm{\rho^\delta_t}{L^2(0,T;L^2)}
$$
by the Cauchy--Schwarz inequality, and we obtain
$$
 \norm{\rho^\delta(t)-\rho^\delta(s)}\infty
 \le 2\sup_{\delta',\,0\le v\le T}\operatorname{osc}_{\rho^{\delta'}(v)}(h)
      +C_T h^{-3/2}|t-s|^{1/2}.
$$
Equicontinuity in time follows on choosing $h$ first, by
Section~\ref{flow}, and then letting $t-s$ tend to zero.
On compact positive time intervals, compact embedding on balls and
the time derivative estimates give convergence of $u,\vartheta$ in
$C_t H^1_{\rm loc}$ along a subsequence, which by a diagonal argument
may be chosen independently of the time interval. Thus the products, including $Q$, converge in distributions away
from zero, and the equations and nonnegativity pass to the limit.
We next show that the time-weighted estimates pass to the limit. Let
$\tau>0$ and consider the interval $[\tau,T]$. The material derivatives converge weakly in $L^2 H^1$. Indeed, the
bounds there follow from Section~\ref{dens}, and the local strong
convergence identifies the convection terms. Local uniform convergence
of $\sqrt{\rho^\delta}$ then identifies the weak star limits of
$\sqrt{\rho^\delta}\,\dot u^\delta$ and
$\sqrt{\rho^\delta}\,\dot\theta^\delta$ in $L^\infty L^2$ by
testing first with compactly supported functions. This gives the
bounds for $Y,D$, with essential suprema in time. We use the same
convention for other quantities defined only a.e.
In particular, on $[\tau,T]$ with $\tau>0$ the div--curl estimate,
\eqref{grad} and the formula for $\nabla\vd u$ give
$\norm{\nabla^2u}3\le C_T(1+G_*)$, uniformly in $L^2(\tau,T)$.
Passing to the weak limit and then letting $\tau\downarrow0$, we obtain
the $L^1_tL^3$ bound in estimate \eqref{grad}. The time integrals of
spatial supremum norms can also be treated by a.e.\ convergence and
Fatou's lemma. On any finite union of
$I_j$, weak lower semicontinuity applies to the sums of norms
in $e_j,d_j,n_j$ (for the mixed norms take the sum of the spatial
norms before the time norm). Increasing the union gives \eqref{sum}
and its tail bounds. In the global case one also obtains
\eqref{long} by letting $T$ tend to infinity.

For the Besov estimates \eqref{Bsquare} and $\vartheta\in L^1_t B^{3/2}$,
as well as \eqref{Bbound} under condition \eqref{bdens}, we use lower semicontinuity on each frequency block at each positive
time, sum over finitely many blocks and apply Fatou's lemma. The block convergence in distributions follows from
local convergence and the uniform $L^2$ bounds at each such time.
The positive-time $C_t H^1$ representatives of $u,\vartheta$ can be used
in estimate \eqref{tails}. Since these Besov spaces are separable, strong
measurability follows by frequency truncation.
It remains to verify the measurability required in \eqref{reg}. The
bound for
$\Omega(\rho(t))$ passes by local uniform convergence and Fatou's
lemma. For a.e.\ $t>0$, $a,\vartheta,F,\omega$ are continuous and vanish at
infinity by uniform continuity and $L^2$ integrability. They have
finite $\Omega$ by the density bound and \eqref{osc}. The same holds for $P-R$ by the product inequality. The pointwise
estimates whose right-hand sides depend on the solution are derived
directly from the limit equations. By estimates \eqref{ell}, \eqref{osc} and \eqref{Rbound} with
$\Omega(\rho)\le C_T$, the div--curl representation gives
$L_u\le C_T(1+G_*)$ a.e. We also have $\norm{\nabla P}2\le C_T(1+H_{\vartheta})$, since
$\norm{\vartheta\nabla\rho}2\le CH_{\vartheta}\norm{\nabla\rho}3$.
It follows from the momentum equation that $\norm{\nabla^2u}2\le C_T A$.
For almost every positive time, the annular series in the proof of
\eqref{Rbound} converges uniformly. Each convolution preserves $C_0(\R^3)$,
so $\nabla u$ also belongs to $C_0(\R^3)$. On $[\tau,T]$ the spatial
mollifications of $u$ are continuous into $W^{1,\infty}$ by
$u\in C_tH^1$. Since $u,\nabla u\in C_0(\R^3)$ a.e.\ in time, they converge
in $W^{1,\infty}$ at those times. This proves strong measurability
in \eqref{reg}.

The density and conservative momentum and thermal variables have
their stated distributional initial traces. To see this, we test the conservative equations with compactly supported
smooth functions.
We have $\norm{\rho u\otimes u}1\le C$,
$\norm{\rho \vartheta u}1\le CW_\vartheta$, $\norm Q1\le CX^2$ and
$\norm{P-R}2\le C(1+W_\vartheta)$. The bounds for $X^2,W_\vartheta^2,XW_\vartheta$
and $H_{\vartheta}$ are uniformly integrable near $t=0$ by estimate \eqref{tails} and
$\int_0^t\sqrt{s}\,H_{\vartheta}^2\,\dd s\le C$. The part of $P\vd u$ corresponding to the constant pressure $R$ is
bounded locally by $CX$. The following argument for transport equations
will be used repeatedly. On a closed
interval with $u\in L^1_tW^{1,\infty}$, write $X_{s,t}$ for its flow
from $s$ to $t$. Suppose $\dt h=b$ in distributions with
$h\in L^\infty_tL^p$ and $b\in L^1_tL^p$, $1<p<\infty$.
For a spatial mollifier $j_\delta$ we have
$$
 \norm{[u\cdot\nabla,j_\delta*]h}p\le C\norm{\nabla u}\infty\norm hp .
$$
Integration by parts in the convolution gives the bound using
$|u(x)-u(y)|\le L_u|x-y|$. The commutator tends to zero for a.e.\
time by density in $L^p$, hence in $L^1_tL^p$ by dominated convergence.
Integrating the mollified equation along the flow and using the
bounded Jacobians of the flow and its inverse, we obtain
$$
 h(t,X_{s,t})=h(s)+\int_s^t b(r,X_{s,r})\,\dd r
 \quad\text{in }L^p,\qquad X_{s,s}=\mathrm{Id}.
$$
Indeed, the right side is continuous in $L^p$ starting at any
Lebesgue time $s$. Composition with the inverse flow is strongly
continuous on each fixed $L^p$ function by approximation. This
gives a continuous representative up to both endpoints, identified
there by distributional traces.

For $h=\nabla\rho$ the source in \eqref{trans} belongs to
$L^1_t(L^2\cap L^3)$ by estimates \eqref{grad} and \eqref{lipschitz}.
Thus $\nabla\rho\in C_t(L^2\cap L^3)$ with trace $\nabla\rho_0$. The modulus
argument above gives continuity into $L^\infty$, and
$\rho_t\in L^2_t L^2$ gives continuity of $a$ into $L^2$, hence
also into $L^3$ by interpolation.

Testing the smooth momentum equation by $u$ gives
$$
 \tfrac12\norm{\sqrt\rho\,u(t)}2^2+c\int_0^tX^2\,\dd s
 \le\tfrac12\norm{\sqrt{\rho_0}u_0}2^2+C\int_0^t\norm{P-R}2^2\,\dd s,
$$
so the increase of the kinetic energy is at most
$C\int_0^t(1+W_\vartheta^2)\,\dd s=o(1)$ uniformly.
Lower semicontinuity at each positive time and convergence of the
initial kinetic energies give
$\limsup_{t\downarrow0}\norm{\sqrt\rho\,u}2\le\norm{\sqrt{\rho_0}u_0}2$.
We formulate the next step for a general function $b$, since it will
also be applied to truncated temperatures. Suppose $\rho b\to\rho_0b_0$
in distributions and
$\limsup_{t\downarrow0}\norm{\sqrt\rho\,b}2\le\norm{\sqrt{\rho_0}b_0}2<\infty$.
For any weak $L^2$ cluster point $z$ of $\sqrt\rho\,b$, uniform
convergence of $\sqrt\rho$ gives $\sqrt{\rho_0}z=\rho_0b_0$. Hence
$$
 \norm z2^2=\norm{\sqrt{\rho_0}b_0}2^2+\int_{\{\rho_0=0\}}|z|^2
 \le\norm{\sqrt{\rho_0}b_0}2^2 .
$$
The last inequality uses weak lower semicontinuity of the norm. Hence $z=0$ a.e.\
on $\{\rho_0=0\}$ and $z=\sqrt{\rho_0}b_0$. Thus the cluster point is unique, and
$\sqrt\rho\,b\to\sqrt{\rho_0}b_0$ weakly in $L^2$ with convergence of the norms,
so the convergence is strong. Taking
$b=u$ gives the strong weighted velocity trace.

\subsection{Strong initial traces}\label{tracesect}
For $m=\rho u$ we have
$$
 \norm{\nabla m}2\le C_T X,\qquad
 \norm{m_t}2\le C_T(Y+\norm u\infty X)
$$
by $m_t=\rho\dot u-\vd(m\otimes u)$ and
$\norm{u\nabla\rho}2\le\norm u6\norm{\nabla\rho}3\le C_T X$.
We have $\int_{I_j}Y\,\dd t\le|I_j|^{1/2}\norm Y{2,I_j}\le\sqrt{r_j}e_j$.
Summation over the tail gives $\int_0^t Y=o(t^{1/4})$. Furthermore,
$$
 \int_0^t\norm u\infty X\,\dd s\le\norm u{L^2(0,t;L^\infty)}
   \left(\int_0^tX^2\,\dd s\right)^{1/2}=o(t^{1/4})
$$
by \eqref{tails} and $u\in L^2_tL^\infty$. With the distributional trace
$m_0=\rho_0u_0$ these bounds give $\norm{m(t)-m_0}2=o(t^{1/4})$.

Let $E=B^{1/2}$ if $\sigma_m=1/2$ and $E=H^{\sigma_m}$ if $1/2<\sigma_m<1$.
For $N_t=t^{-1/2}\ge1$ let $\mathsf P_{\le N_t}$ and $\mathsf P_{>N_t}$ be the Fourier projections
onto $|\xi|\le N_t$ and $|\xi|>N_t$, respectively. Writing
$$
 m(t)-m_0=\mathsf P_{\le N_t}(m(t)-m_0)+\mathsf P_{>N_t}m(t)-\mathsf P_{>N_t}m_0,
$$
we obtain
$$
 \norm{m(t)-m_0}E\le C\big(N_t^{\sigma_m}\norm{m(t)-m_0}2+
 N_t^{\sigma_m-1}\norm{\nabla m(t)}2+\norm{\mathsf P_{>N_t}m_0}E\big).
$$
For $H^{\sigma_m}$ this follows from Plancherel's theorem. For $B^{1/2}$
both projections are contractions on each $L^2$ block, including those
meeting $|\xi|=N_t$. For the first term we sum $2^{k/2}$ over $2^k\le CN_t$,
and for the second we sum $2^{-k/2}$ over $2^k\ge cN_t$ after taking one derivative.
When $\sigma_m=1/2$ all three terms tend to zero by the preceding
bounds, \eqref{tails} and $m_0\in B^{1/2}$. Positive-time continuity
follows from $u\in C_t H^1$ there and continuity of $\rho$ in
the multiplier norm.

The conservative equations on $(0,T)$ read
\begin{align*}
 m_t&=\La u-\nabla(P-R)-\vd(m\otimes u),\\
 c_v(\rho \vartheta)_t&=\kappa\Delta \vartheta+Q-P\vd u-c_v\vd(\rho \vartheta u).
\end{align*}
Here $\Delta \vartheta\in L^1_t B^{-1/2}$ and \eqref{prod} puts $Q$ and
$\rho \vartheta\,\vd u$ in the same space. The term $\rho\vd u$ belongs
to $L^2_t B^{1/2}$ by the multiplier bound, and
$\rho \vartheta u\in L^1_t B^{1/2}$ by estimate \eqref{Bsquare} since $B^{3/2}$
acts by multiplication on $B^{1/2}$. This proves the assertion
about $\rho \vartheta$ in \eqref{bestr}. The same follows for $P-R$ from
$a_t=-\vd m$. The traces agree with the distributional ones.

Suppose now that \eqref{bdens} holds.
The estimate on the right side of \eqref{trans} in
Section~\ref{propagate} applies to the limit, so this right side is
in $L^1_t B^{1/2}$. The trajectory formula already obtained in
$L^2$ thus holds in $B^{1/2}$. Composition by the flow and its
inverse depends strongly continuously on time on this space.
Indeed, the maps are uniformly bounded on $L^2$ and $H^1$ and
composition of a fixed $L^2$ function is strongly continuous by
density. For a smooth compactly supported function interpolate this
continuity with the uniform $H^1$ bound, and pass to $B^{1/2}$ by
density and the uniform operator bound. We obtain
$\nabla a\in C_t B^{1/2}$ and therefore $a\in C_t B^{3/2}$.

By estimates \eqref{Bbound} and \eqref{Bsquare} and the algebra property of
$B^{3/2}$, both $P-R$ and $m\otimes u$ are in $L^1_t B^{3/2}$.
Thus $m_t\in L^1_t B^{1/2}$ as claimed in \eqref{enhanced}.
Under either density assumption, if $\inf\rho_0>0$ then $1/\rho$
is bounded on every compact time interval by the flow. Continuity
of $\rho$ in $L^\infty$ and of $\nabla\rho$ in $L^3$ gives
operator norm continuity of multiplication by $1/\rho$ on
$B^{\pm1/2}$. Division gives both unweighted traces.

We prove the sum space assertion in case \eqref{thermal}(ii).
For $k\ge1$ set $T_k(y)=\max(-k,\min(k,y))$ and
$$
 \Psi_k(y)=2\int_0^y T_k(v)\,\dd v
          =|T_k(y)|^2+2k|y-T_k(y)|\le y^2 .
$$
On each smooth approximation, we test the thermal equation by
$2T_k(\vartheta)\in H^1$ and use the mass equation. The Lipschitz chain rule gives
$$
 c_v\frac{\dd}{\dd t}\int\rho\Psi_k(\vartheta)
 +2\kappa\int_{\{|\vartheta|<k\}}|\nabla\vartheta|^2
 =2\int(Q-P\vd u)T_k(\vartheta).
$$
We use $|T_k(\vartheta)|\le|\vartheta|$ for the term with $R\rho\vd u$
and $|T_k|\le k$ for the other two terms. Since $\int Q\le CX^2$, we obtain
\begin{equation}\label{clip}
 \int \rho(t)\Psi_k(\vartheta(t))\le W_\vartheta(0)^2+CkJ_\vartheta(t),
 \qquad J_\vartheta(t)=\int_0^t(X^2+XW_\vartheta)\,\dd s .
\end{equation}
For fixed $t>0$ and $k\ge1$, we pass to the limit in \eqref{clip} by
Fatou's lemma on balls and the initial bound \eqref{jensen}. Writing
$h=T_k(\vartheta(t))$ and $f=\rho(t)(\vartheta(t)-h)$, we obtain
\begin{equation}\label{tail}
 \norm{\sqrt{\rho(t)}\,h}2^2+2k\norm f1
 \le \norm{\sqrt{\rho_0}\,\vartheta_0}2^2+Ck\sup_\delta J_\vartheta^\delta(t).
\end{equation}

Let $1/2\le\beta<3/4$, $\alpha=3/2-2\beta$, and suppose that
\begin{equation}\label{cliphyp}
 \sup_\delta J_\vartheta^\delta(t)=o(t^\beta),\qquad
 W_\vartheta(t)=o(t^{-\alpha/2})\qquad(t\downarrow0).
\end{equation}
By \eqref{tails} and $2XW_\vartheta\le X^2+W_\vartheta^2$,
both estimates hold for $\beta=1/2$.
Taking $k=t^{-\beta}$ in \eqref{tail} for $0<t\le\min(1,T)$, we obtain
$$
 \limsup_{t\downarrow0}\norm{\sqrt\rho\,h}2^2
 \le\norm{\sqrt{\rho_0}\,\vartheta_0}2^2,\qquad \norm f1=O(t^\beta).
$$
Thus $\rho h=\rho\vartheta-f\to\rho_0\vartheta_0$ in distributions.
By the weak cluster point argument of Section~\ref{approxsect}
with $b=h$ and $b_0=\vartheta_0$, we have
$\sqrt\rho\,h\to\sqrt{\rho_0}\,\vartheta_0$ in $L^2$. By \eqref{tail},
$$
 0\le 2t^{-\beta}\norm f1
 \le \norm{\sqrt{\rho_0}\,\vartheta_0}2^2-\norm{\sqrt\rho\,h}2^2+o(1)=o(1).
$$
Since $\norm f2\le CW_\vartheta(t)$ and $p_\beta=6/(3-2\beta)$,
interpolation gives
$$
 \norm f{p_\beta/2}\le
 (t^{-\beta}\norm f1)^{2\alpha/3}
 (t^{\alpha/2}\norm f2)^{1-2\alpha/3}=o(1),
$$
where $\tfrac{2\alpha}3\beta=\tfrac\alpha2(1-\tfrac{2\alpha}3)$.
Uniform convergence of $\sqrt\rho$ gives $\rho h\to\rho_0\vartheta_0$
in $L^2$. Thus $\rho\vartheta=\rho h+f$ and $P-R=R(a+\rho\vartheta)$
have strong traces in $L^2+L^{p_\beta/2}$, with $p_{1/2}/2=3/2$.

\subsection{Uniqueness}
For the barotropic equations with density bounded away from zero,
Danchin \cite[Section 3.3]{DLag} compared two solutions in their
respective Lagrangian coordinates. We use this comparison for
the full system with vacuum as in Li and Zheng \cite{LZ}.
For uniqueness results for related systems see also Hoff \cite{Hof06} for weak
solutions of the barotropic equations, and Danchin and
Mucha \cite{DM} and Danchin and Wang \cite{DW} for inhomogeneous
incompressible fluids with vacuum.
The thermal trace in Definition~\ref{class} leads us to estimate
the difference of the weighted temperatures in $H^{-1}$.

For a solution in Definition~\ref{class}, write $X_u(t,\cdot)=X_{0,t}$ for the flow of $u$ starting at time zero. Set
$$
 x=X_u(t,y),\quad K_u=\nabla_y X_u,\quad A_u=K_u^{-1},\quad J=\det K_u,
 \quad v=u\circ X_u,\quad \Theta=\theta\circ X_u .
$$
Here $(\nabla_y v)_{ij}=\partial_{y_j}v_i$ and $J$ is the
Jacobian determinant of the flow. The flow matrices, their inverses and
$J^{\pm1}$ are bounded on compact time intervals by the regularity in \eqref{reg}.
The mass equation gives $J(\rho\circ X_u)=\rho_0$. Indeed
$\rho_t=-u\cdot\nabla\rho-\rho\vd u\in L^1_t L^2$ by the bounds
in Definition~\ref{class}. Applying the flow formula of Section~\ref{sec:limit}
to $a$ and using
$J_t=J(\vd u)\circ X_u$ proves the identity for every solution
in that class.
The pullback $v$ has a strong $\sqrt{\rho_0}$-weighted trace, since
$\sqrt{\rho_0}v=\sqrt J\,(\sqrt\rho\,u)\circ X_u$. Composition tends strongly to the
identity on fixed $L^2$ functions by density, as $X_u-\mathrm{Id}\to0$
and $J\to1$ uniformly.

Define $\nabla_{A_u} v=(\nabla_y v) A_u$,
$\vd_{A_u} v=\tr(\nabla_{A_u} v)$ and
$$
 a_{K_u}(v,\phi)=\int J\big(\mu \nabla_{A_u}v:\nabla_{A_u}\phi+
                  (\mu+\lambda)\vd_{A_u} v\,\vd_{A_u}\phi\big),\qquad
 L_{K_u}=J A_u A_u^\top .
$$
Changing variables in the weak spatial equations, we obtain
\begin{align}
 \int\rho_0 v_t\cdot\phi+a_{K_u}(v,\phi)
 &=R\int(\rho_0\Theta-J)\vd_{A_u}\phi,\label{lmom}\\
 c_v\int\rho_0\Theta_t\psi+\kappa\int L_{K_u}\nabla\Theta\cdot\nabla\psi
 &=\int\big[J Q(\nabla_{A_u}v)-R\rho_0\Theta\,\vd_{A_u}v\big]\psi .\label{lheat}
\end{align}
The subtraction of $J$ uses $\int J \vd_{A_u}\phi=0$ for compactly supported
tests. The displayed forms extend to $H^1$ tests because
$J-1\in L^2$ by $\partial_t K_u=\nabla v$ and the bounds on $K_u$.
On each compact positive interval, $v_t=\dot u\circ X_u$ and
$\Theta_t=\dot\theta\circ X_u$ belong to $L^2_t L^2$.
These identities follow by smooth approximation and the chain rule,
using the bounded Jacobians and $u\in L^\infty_t H^2$ on this interval.
Spatial approximation of the pulled-back tests gives
\eqref{lmom} and \eqref{lheat}. Both spatial forms
on the left are coercive on gradients. Their coefficients are Lipschitz
functions of $K_u$ on the range under consideration.

Consider two solutions with the same initial data. For $i=1,2$ write
$K_i=K_{u_i}$, $A_i=A_{u_i}$ and $J_i=\det K_i$, and denote the
corresponding pullbacks by $v_i,\Theta_i$. Set $V=v_1-v_2$ and
$\delta\Theta=\Theta_1-\Theta_2$, and put
$$
 E_v=\norm{\sqrt{\rho_0}V}2^2,\quad E_\Theta=\norm{\sqrt{\rho_0}\delta\Theta}2^2,\quad
 d_V=\norm{\nabla V}2,\quad
 \ell_K=\norm{K_1-K_2}2 .
$$
Put $P_v(t)=\int_0^t d_V(s)^2\,\dd s$. Since $\partial_t(K_1-K_2)=\nabla V$ and $K_1(0)=K_2(0)=I$,
$\ell_K^2\le tP_v$. Let
$$
 g_{12}=1+\sum_{i=1}^2(\norm{\nabla v_i}\infty+\norm{\Theta_i}\infty),
 \qquad z_\Theta=\sum_{i=1}^2\norm{\nabla\Theta_i}\infty .
$$

By the regularity in \eqref{reg}, $g_{12}+tg_{12}^2+\sqrt t\,z_\Theta\in L^1$.
We subtract the equations \eqref{lmom} for the two solutions and test
the difference by $V$.
Since $\vd_{A_u}\phi=\tr((\nabla\phi)A_u)=A_u^\top:\nabla\phi$,
the pressure tensor paired with $\nabla\phi$ is
$R(\rho_0\Theta-J)A_u^\top$. The difference of these tensors is
$$
 R\rho_0\delta\Theta\,A_1^\top+R\rho_0\Theta_2(A_1-A_2)^\top
 -R(J_1A_1^\top-J_2A_2^\top).
$$
Since $A_i$ and $J_i$ are smooth functions of $K_i$ on the range considered, its
$L^2$ norm is at most $C(\sqrt{E_\Theta}+g_{12}\ell_K)$. For the viscous terms we write
$$
 a_{K_1}(v_1,V)-a_{K_2}(v_2,V)=a_{K_1}(V,V)+\big(a_{K_1}-a_{K_2}\big)(v_2,V).
$$
The first term is at least $2c_*d_V^2$ for some constant $c_*>0$, and the second is bounded by
$C\norm{\nabla v_2}\infty \ell_K d_V\le Cg_{12}\ell_K d_V$. Thus
$$
 \tfrac12E_v'+2c_*d_V^2\le C(\sqrt{E_\Theta}+g_{12}\ell_K)d_V .
$$
Using $\ell_K^2\le tP_v$ and Young's inequality, we obtain
\begin{equation}\label{pv}
 E_v'+2c_*d_V^2\le C_*(E_\Theta+t g_{12}^2P_v)
\end{equation}
for some $C_*>0$.

We next test the temperature equation with the image of the weighted
temperature difference under a time-dependent inverse operator. Let $w=c_v\rho_0 \delta\Theta$ and define on $H^1$ the symmetric
form
$$
 \langle\mathcal A(t)\phi,\psi\rangle=
 c_v\int\rho_0\phi\psi+\kappa\int L_{K_1}\nabla\phi\cdot\nabla\psi.
$$
By inequality \eqref{poincare} at time zero it is uniformly coercive on $H^1$.
Since $\partial_t K_1=\nabla v_1$, it follows from the resolvent identity that
$$
 \|\mathcal A(t)-\mathcal A(s)\|_{H^1\to H^{-1}}
 +\|\mathcal A(t)^{-1}-\mathcal A(s)^{-1}\|_{H^{-1}\to H^1}
 \le C\int_s^t g_{12}(r)\,\dd r,\qquad s<t .
$$
For each flow define $\mathcal T_{u,t}$ by
$\langle \mathcal T_{u,t} b,\phi\rangle=\langle b,\phi\circ X_u^{-1}\rangle$.
The uniform composition bound on $H^1$ gives a uniform bound for
$\mathcal T_{u,t}$ on $H^{-1}$. For $b\in L^2$, $\mathcal T_{u,t} b=J(b\circ X_u)\to b$
in $L^2$ by the flow convergence above. By density the convergence
holds in $H^{-1}$ for every $b\in H^{-1}$. Thus the thermal trace
in \eqref{reg} gives
$$
 \rho_0(\Theta-1)=\mathcal T_{u,t}(\rho\vartheta)\longrightarrow
 \rho_0\vartheta_0 \quad\text{in } H^{-1}.
$$
Taking differences, we obtain $w(t)\to0$ in $H^{-1}$.

Write the difference of \eqref{lheat} as
$w'+\mathcal A \delta\Theta=f$, where $f$ includes the zeroth-order term $w$ added to both sides.
Set
\begin{align*}
 b_1&=1+\sum_i(\norm{\nabla v_i}3+\norm{\rho_0(\Theta_i-1)}3),\\
 b_2&=b_1+z_\Theta+\sum_i(\norm{\nabla v_i}6^2+\norm{\Theta_i-1}6^2).
\end{align*}
Then $b_1\in L^2$ and $\sqrt t\,b_2\in L^1$ by the regularity in \eqref{reg}.
We claim
\begin{equation}\label{force}
 \norm f{H^{-1}}\le C\big[b_1(\sqrt{E_\Theta}+d_V)+b_2 \ell_K\big] .
\end{equation}
We pair each term with a test function in $H^1$ of norm at most one. The
only error in the diffusion term is $(L_{K_1}-L_{K_2})\nabla\Theta_2$,
and it is bounded by $Cz_\Theta \ell_K$. The difference of the heating terms is
estimated with the $L^6$ norm of the test function and is bounded by
$C\sum_i(\norm{\nabla v_i}3d_V+\norm{\nabla v_i}6^2 \ell_K)$. In the pressure
work, the term $\rho_0 \delta\Theta\nabla v_1$ is bounded by
$C\sqrt{E_\Theta}\norm{\nabla v_1}3$. In the term containing $\nabla V$
we use the $L^2$ norm of the test function for the constant part of
$\Theta_2$ and its $L^6$ norm for the perturbation. The term arising
from the difference of the matrices is estimated by means of
$\norm{\rho_0\Theta_2\nabla v_2}3\le C b_2$.
This proves estimate \eqref{force}.

Define $D_*\ge0$ by $D_*^2=\langle w,\mathcal A^{-1}w\rangle$, comparable to
$\norm w{H^{-1}}^2$. Testing on positive time intervals by
$\mathcal A^{-1}w$ gives
$$
 \tfrac12(D_*^2)'+c_v E_\Theta
 \le Cg_{12} D_*^2+C\norm f{H^{-1}}D_* .
$$
The principal spatial term equals $\langle w,\delta\Theta\rangle$.
Here $w$ is locally absolutely continuous into $H^{-1}$ at
positive times. The preceding operator bound gives absolute
continuity of the scalar $D_*^2$ there. Taking difference quotients at those Lebesgue points of $g_{12}$ at which $w$
is differentiable, we obtain
$|(D_*^2)'-2\langle w',\mathcal A^{-1}w\rangle|\le Cg_{12}D_*^2$.

Since $\ell_K\le\sqrt{tP_v}$, the last term of \eqref{force} contributes
$$
 b_2\ell_K D_*\le\sqrt t\,b_2\sqrt{P_v}\,D_*\le\tfrac12\sqrt t\,b_2(P_v+D_*^2).
$$
Choose $\eta>0$ with $\eta C_*\le c_v/2$ and put
$\mathcal Y=D_*^2+\eta(E_v+c_*P_v)$. By estimate \eqref{force}
and $\ell_K^2\le tP_v$, the error in twice the thermal inequality satisfies
$$
 C\norm f{H^{-1}}D_*
 \le \tfrac{c_v}2 E_\Theta+\tfrac{\eta c_*}2d_V^2+
 C_\eta b_1^2D_*^2+C\sqrt t\,b_2(P_v+D_*^2).
$$
Adding $\eta$ times inequality \eqref{pv} and using $P_v'=d_V^2$ gives
$$
 \mathcal Y'+c_v E_\Theta+\tfrac{\eta c_*}2d_V^2
 \le C_\eta(g_{12}+tg_{12}^2+b_1^2+\sqrt t\,b_2)\mathcal Y .
$$
The coefficient is integrable on $[0,T]$. Moreover, $\mathcal Y(s)\to0$
as $s\downarrow0$ by the two traces and $d_V\in L^2(0,T)$.
Gronwall's inequality on $[s,T]$ followed by $s\downarrow0$ gives
$\mathcal Y=0$ and $E_\Theta=0$ a.e. Thus $\nabla V=0$ and $K_1=K_2$.
Since $V\in H^1(\R^3)$ a.e.\ in time, $V=0$. The two flows agree
because their time derivatives and initial maps agree. They determine
the same density. Now $w=0$, and estimate \eqref{force} gives $f=0$.
Hence $\mathcal A\delta\Theta=0$, so coercivity gives $\delta\Theta=0$
also on the vacuum set.

We justify the assertions on an arbitrary interval $[0,T]$ of
existence in Definition~\ref{class}. Choose $\tau>0$ inside the
interval of the local construction. On $[\tau,T]$, the continuous
$H^1$ representatives of $u,\vartheta$ are bounded in $H^2$ at every time
by weak compactness. The multiplier estimates and the conservative
equations now give \eqref{bestr} there. For instance
$\rho \vartheta u\in L^\infty(\tau,T;H^1)$ and
$\Delta \vartheta,Q,P\vd u\in L^\infty(\tau,T;L^2)$.

Under condition \eqref{bdens} we can restart at any time $t_0\in[\tau,T)$
already reached with $a(t_0)\in B^{3/2}$. We enlarge the upper bounds on density and energy in \eqref{base} so that
these bounds hold on the whole compact interval. Write $\Pi_s(t_0)$ for \eqref{size}
with $S=s$ and the data taken at $t_0$. Taking
$\zeta=\vartheta(t_0)$ in formula \eqref{size} and using $k_{u(t_0)}(r^2)\le r X(t_0)$,
we obtain for the data at $t_0$
$$
 \Pi_s(t_0)\le C s^{1/4}\big(X(t_0)+W_\vartheta(t_0)\big)
              \le C_{\tau,T}s^{1/4}.
$$
Thus the local construction works for a common positive length of
time, independent of $\norm{a(t_0)}{B^{3/2}}$. The restriction of the
given solution satisfies Definition~\ref{class} with the new time
origin. In particular the singular velocity weight is integrable
there by the $H^2$ bound. Uniqueness identifies the two solutions
on their overlap. Starting at $\tau$ and repeating finitely many
times proves conclusion \eqref{enhanced} on $[0,T]$.
This completes the proof of Theorem~\ref{main}.

\section{Sobolev data and the half derivative}\label{sobproof}
\subsection{Time weights from the Besov estimates}
We prove the remaining assertions of Corollary~\ref{sob}, starting with the time weights in \eqref{sobtr}.
We first show that it suffices to consider times near zero. On
$[\tau,T]$ as at the end of Section~\ref{sec:limit} we have
$\dot u,\dot \vartheta\in L^2 H^1$ by the product rule, and hence
$\nabla(F,\omega,\vartheta)\in L^2L^6$ by estimate \eqref{ell} and the $H^2$
bound for $\vartheta$. If $\nabla\rho(\tau)\in L^{q_*}$, substitution
of the formula for $\nu\nabla\vd u$ into \eqref{trans} gives a
linear transport system with coefficients in $L^1L^\infty$ and
source $-\rho(\nabla F+R\rho\nabla \vartheta)/\nu$ in $L^1(L^2\cap L^{q_*})$.
The flow formula gives $\nabla\rho\in C([\tau,T];L^{q_*})$.
Div--curl estimates then give $\nabla^2u\in L^2L^{q_*}$.
In particular $\nabla u\in L^2L^\infty$, and the heat equation gives
$\nabla^2\vartheta\in L^2L^6$ since $\nabla u\in L^\infty L^6$.
All the other positive-time estimates follow from Definition~\ref{class}
and the multiplier bounds.
Put $\sigma=\beta-1/2$ and $h=1-\beta$. Constants in this section
may depend on the data norms in \eqref{sobdat}. First assume $\beta<1$.
We claim that
\begin{equation}\label{weightedseq}
 \big(r_j^{-\sigma}(e_j+d_j)\big)_{j\ge0}\in\ell^2
\end{equation}
with uniformly small tails for the approximations. Indeed,
$$
\sum_j r_j^{-2\sigma}c_j^2
 =\int |\widehat u_0|^2\sum_j r_j^{-2\beta}
       \min(1,r_j^2|\xi|^2)\,\dd\xi
 \le C_\beta\norm{u_0}{\dot H^\beta}^2 .
$$
Indeed, $c_j^2=r_j^{-1}k_{u_0}(r_j^2)^2$ and $2\sigma+1=2\beta$. For the last
inequality we split the sum at $r_j|\xi|=1$. Since $0<\beta<1$,
$$
 \sum_{r_j|\xi|\le1}r_j^{2-2\beta}|\xi|^2+\sum_{r_j|\xi|>1}r_j^{-2\beta}
 \le C_\beta|\xi|^{2\beta}.
$$ Since
the mollifier is contractive at every frequency, the tails for the
approximations are bounded by those for the fixed initial velocity. Furthermore $p_j\le\sqrt{r_j}\norm{\sqrt{\rho_0}\vartheta_0}2$
and $\sigma<1/2$.

We apply the tail estimate of Section~\ref{cont} at time $4^{-j}S$. By
the contraction property of the initial profiles proved in
Section~\ref{sec:limit}, every approximation satisfies
$$
 \begin{aligned}
 r_j^{-\sigma}(e_j+d_j)
 &\le C r_j^{-\sigma}\left(\sqrt{r_j}+\sum_{k\ge j}(c_k+p_k)\right)\\
 &\le C r_j^{1-\beta}
     +C\sum_{k\ge j}2^{-\sigma(k-j)}r_k^{-\sigma}c_k ,
 \end{aligned}
$$
where $c_k,p_k$ on the right are those of the original data.
Since $\sigma>0$, the geometric kernel is summable. On every
tail $j\ge J$, Young's inequality for sequences bounds the
$\ell^2$ norm of the sum by
$(1-2^{-\sigma})^{-1}\|(r_k^{-\sigma}c_k)_{k\ge J}\|_{\ell^2}$.
Since $1-\beta>0$, the first term is also square summable.
This proves \eqref{weightedseq} with the asserted uniformity.

In particular, for $t$ near zero,
\begin{equation}\label{sobweights}
 \begin{aligned}
 &t^{h/2} L_0+t^{(1+h)/2}A=o(1),\\
 &\int_0^S\left(t^{-\beta}L_0^2+
 t^h A^2+t^{1+h}(Z^2+B_{\vartheta}^2+D^2)\right)\dd t<\infty .
 \end{aligned}
\end{equation}
Indeed, for $t\in I_j$ we have $t\asymp r_j^2$ and
$$
 t^{h/2}L_0\le Cr_j^{h-1/2}e_j=Cr_j^{-\sigma}e_j,\qquad
 t^{(1+h)/2}A\le Cr_j^{h-1/2}d_j=Cr_j^{-\sigma}d_j,
$$
while the three integrals over $I_j$ are bounded by
\begin{align*}
 \int_{I_j}t^{-\beta}L_0^2\,\dd t&\le Cr_j^{-2\beta}r_j^2\,r_j^{-1}e_j^2,\qquad
 \int_{I_j}t^hA^2\,\dd t\le Cr_j^{2h}r_j^{-1}e_j^2,\\
 \int_{I_j}t^{1+h}(Z^2+B_{\vartheta}^2+D^2)\,\dd t&\le Cr_j^{2+2h}r_j^{-3}d_j^2 .
\end{align*}
Each right-hand side is at most $C(r_j^{-\sigma}(e_j+d_j))^2$, because
$1-2\beta=-2\sigma$ and $2h-1=-2\sigma$. We sum over $j$ and use
\eqref{weightedseq}.
The contributions of $(0,t)$ to these integrals tend to zero uniformly
as $t\downarrow0$. In particular, by the Cauchy--Schwarz inequality and
$\int_0^ts^{-h}\,\dd s=\beta^{-1}t^\beta$,
$$
 t^{-\beta/2}\int_0^t (Y+\norm u\infty X)\,\dd s
 \le \beta^{-1/2}\norm{s^{h/2}Y}{L^2(0,t)}
 +\norm{u}{L^2(0,t;L^\infty)}\norm{s^{-\beta/2}X}{L^2(0,t)} .
$$
Hence
$$
 \norm{m(t)-m_0}2\le C_T\int_0^t(Y+\norm u\infty X)
   \,\dd s=o(t^{\beta/2}),\qquad
 \norm{\nabla m(t)}2=o(t^{-h/2}).
$$
The frequency splitting of Section~\ref{tracesect} with
$\sigma_m=\beta$ gives $m\in C_tH^\beta$. This estimate is uniform
for the approximations, since
$\rho_0^\delta u_0^\delta\to m_0$ in $H^\beta$ by multiplier
convergence, so the initial Fourier tails are uniformly small.

Let $\beta<3/4$. Combining the bound $w_j\le Cq_j$ from \eqref{wj} with
$p_j\le C\sqrt{r_j}$ in \eqref{average}, we obtain
$$
 r_j^{-2\sigma} w_j\le C r_j^{1/2-2\sigma}
 +C\sum_{k\ge j}2^{-(1/2+2\sigma)(k-j)}(r_k^{-\sigma}e_k)^2 .
$$
Since $\alpha=1/2-2\sigma>0$, estimate \eqref{weightedseq}
gives uniformly small $\ell^1$ tails, hence also $\ell^2$ tails.
On $I_j$ we have
$$
 \int_{I_j}\big(t^{\alpha-1}W_\vartheta^2+t^\alpha H_{\vartheta}^2\big)\,\dd t
 \le Cr_j^{2\alpha}r_j^{-1}w_j^2=C(r_j^{-2\sigma}w_j)^2,
$$
since $2\alpha-1=-4\sigma$. Summation yields the weighted bounds in \eqref{lowheat},
and $t^{\alpha/2}W_\vartheta(t)\le Cr_j^{\alpha-1/2}w_j=Cr_j^{-2\sigma}w_j=o(1)$ there.
By the uniform tail bound in estimate \eqref{sobweights},
$$
 \sup_\delta J_\vartheta^\delta(t)
 \le Ct^\beta\sup_\delta\int_0^t s^{-\beta}(L_0^\delta)^2\,\dd s=o(t^\beta).
$$
Hence condition \eqref{cliphyp} holds. The argument in Section~\ref{tracesect}
proves the sum space assertion, and
$L^{p_\beta/2}\hookrightarrow H^{-\alpha}$ by dual Sobolev embedding.

For $3/4\le\beta<1$, we integrate inequality \eqref{basicb} for the
approximations.
The contributions of $X^3Y$ and $X^6$ on $I_j$ are at most
$C r_j^{-1}(e_j^4+e_j^6)$, summable with uniformly small tails by
estimate \eqref{weightedseq} since $4\sigma\ge1$. When $4\sigma=1$, we have $r_j^{-1}e_j^4=(r_j^{-\sigma}e_j)^4$, and the $\ell^2$ tail
bound controls the $\ell^4$ tail. Moreover, $\int_{I_j}X^4\le Ce_j^4$.
Gronwall's inequality therefore shows that $W_\vartheta$ is bounded,
that $H_{\vartheta}\in L^2(0,S)$ and that $W_\vartheta(t)^2\le
W_\vartheta(0)^2+o(1)$ uniformly as $t\downarrow0$. Passing to the limit
by inequality \eqref{jensen} and using the weak cluster point argument yields
$\sqrt\rho\,\vartheta\in C_tL^2$ and $P-R\in C_tL^2$.

\subsection{The case of one derivative}
When $\beta=1$, the initial value $\Phi_0(0)$ is bounded uniformly
on the approximations. Since $\int_0^S X^4\,\dd t\le C\sum e_j^4$,
Gronwall's inequality in \eqref{xj} gives
$$
 \sup_{[0,S]}L_0+\int_0^S A^2\,\dd t\le C.
$$
The thermal trace for these data already follows from the case
$\beta=3/4$. For every $\beta\ge3/4$, the bounds on $W_\vartheta$
and $\int_0^S H_{\vartheta}^2$ give $\vartheta\in L^2_t H^1$ by \eqref{poincare}.
We return to the case $\beta=1$. We choose large constants $C_3,C_4$ and
set
$\Phi_1=C_3+Y^2+C_4 U_\vartheta\asymp A^2$. This comparability follows
from estimate \eqref{ellb}, choosing $C_3$ after $C_4$. Equations
\eqref{yprime} and \eqref{uprime} yield
$$
 \Phi_1'+c(Z^2+D^2)\le C A\Phi_1 .
$$
Here we used $L_0\le C$, so that the right sides of \eqref{yprime} and
\eqref{uprime} are at most $CA^3$ apart from the terms $D^2$ and $\eta Z^2$, which
are absorbed. Multiplying by $t$ we get
$$
 (t\Phi_1)'+ct(Z^2+D^2)\le\Phi_1+CA\,(t\Phi_1).
$$
Since $\int_0^S\Phi_1\,\dd t\le C$ and $\int_0^SA\,\dd t\le C$, Gronwall's inequality
bounds $t\Phi_1$ and the integral of $t(Z^2+D^2)$. The approximations are regular at
$t=0$, so $t\Phi_1$ vanishes there. Finally $tB_{\vartheta}^2\le Ct(D^2+A^3)$ by \eqref{ellb},
and $\int_0^StA^3\,\dd t\le C\sup(tA^2)^{1/2}\int_0^SA^2\,\dd t$. These bounds imply
\begin{equation}\label{Hone}
 \sup_{0<t\le S}t A^2+\int_0^S t(Z^2+D^2+B_{\vartheta}^2)\,\dd t\le C .
\end{equation}
These bounds pass to the limit by lower semicontinuity on
compact positive intervals and then exhaustion.

To identify the velocity trace on the vacuum set, we use the notation
$X_u,v,\Theta,K_u,A_u,J$ of Section~\ref{sec:limit} and write $a_I$ for $a_{K_u}$ at $K_u=I$.
Let $\mathcal V=\{\phi\in H^1:\rho_0\phi=0\}$. By inequality \eqref{poincare},
$a_I$ is coercive in $H^1$ on $\mathcal V$. Thus problem \eqref{projection}
has a unique minimizer, characterized by $u_*\in u_0+\mathcal V$ and
$a_I(u_*,\phi)=0$ for $\phi\in\mathcal V$.
For such $\phi$, $\nabla\phi=0$ a.e. on the open set $\{\rho_0>0\}$.
Moreover, $\phi$ vanishes a.e. outside a bounded set, since $\rho_0\to1$ at
infinity. Consequently equation \eqref{lmom} gives $a_{K_u}(v,\phi)=0$ by
$\int J\vd_{A_u}\phi=0$. The bounded family $v(t)$ in $H^1$ has every weak
cluster point in $u_0+\mathcal V$ by the weighted trace. Passing to
the limit in the orthogonality relation, using $K_u\to I$ uniformly,
identifies every such point as $u_*$. We take limits first through
times at which the spatial equations hold for every test, using
separability of $H^1$.

We now test equation \eqref{lmom} with $v(t)-u_*$. By estimate \eqref{Hone}, the bound on $\int_0^S Y^2$ and the weighted trace,
$$
 \norm{\sqrt{\rho_0}v_t(t)}2=Y(t)\le Ct^{-1/2},\qquad
 \norm{\sqrt{\rho_0}(v(t)-u_*)}2
 \le\sqrt t\left(\int_0^t Y(s)^2\,\dd s\right)^{1/2}=o(\sqrt t).
$$
Thus the inertial term tends to zero. The pressure tensor
$R(\rho_0\Theta-J)A_u^\top$ converges strongly in $L^2$ to
$R(\rho_0\theta_0-1)I$ by the weighted trace and
$\norm{J-1}2\le C\int_0^t\norm{\nabla v}2\,\dd s=O(t)$.
Its pairing with $\nabla(v-u_*)$ vanishes in the limit.
Subtracting $a_{K_u}(u_*,v-u_*)=o(1)$ and using coercivity gives
$\nabla v(t)\to\nabla u_*$ in $L^2$. Inequality \eqref{poincare} at
$\rho_0$ gives $H^1$ convergence. Composition with $X_u^{-1}$ preserves
this limit by approximation of $u_*$ in $H^1$ and uniform convergence
of the flow and its derivative to the identity. Continuity for $t>0$
removes the exceptional times.

This also proves $m\in C_tH^1$ since $\rho_0u_*=\rho_0u_0$.

\subsection{Pressure and density traces}\label{pressuretrace}
Let $3/4<\beta\le1$, $h=1-\beta$ and $0<s\le1/2-2h$.
We use $X\le Ct^{-h/2}$, $A\le Ct^{-(1+h)/2}$ and
$\int_0^S(t^h A^2+t^{1+h}Z^2)\,\dd t\le C$ from
\eqref{sobweights} or the preceding estimates for $\beta=1$.
By \eqref{grad} and $\norm u\infty\le C\sqrt{XA}$,
$\norm{\nabla u_t}2\le C(Z+\sqrt{XA}\,A)$. Since
$tXA\le Ct^{1/2-h}$, we have
\begin{equation}\label{oneinc}
 \int_0^S t^{1+h}\norm{\nabla u_t}2^2\,\dd t
 \le C\int_0^S\big(t^{1+h}Z^2+t^h A^2\big)\,\dd t<\infty .
\end{equation}
Put $J_3=\norm{\nabla u}3^2=\norm{|\nabla u|^2}{3/2}$ and $b=1/2+h$.
On compact positive intervals $\nabla u\in L^\infty_tL^6\cap H^1_tL^2$.
The product rule in $L^{3/2}$ gives
$|J_3'|\le2\norm{\nabla u}6\norm{\nabla u_t}2$ a.e.
By \eqref{oneinc} and Cauchy--Schwarz,
$$
 \int_0^S t^b|J_3'|\,\dd t\le C
 \left(\int_0^S t^h A^2\,\dd t\right)^{1/2}
 \left(\int_0^S t^{1+h}\norm{\nabla u_t}2^2\,\dd t\right)^{1/2}<\infty .
$$
Integrating $J_3(t)\le J_3(S)+\int_t^S |J_3'(r)|\,\dd r$ gives
$$
 b\int_0^S t^{b-1}J_3(t)\,\dd t
 \le S^b J_3(S)+\int_0^S t^b |J_3'(t)|\,\dd t .
$$
The same bound for $J_3(t)$ and dominated convergence also give
$t^bJ_3(t)\to0$. By interpolation $\norm{\nabla u}{12/5}^2\le X\norm{\nabla u}3$, hence
$\norm{\nabla u}{12/5}^4\le X^2J_3\le Ct^{-h}J_3$. Since $1-s-h\ge b$ by the
assumption $s\le1/2-2h$, both $t^{-s-h}\le Ct^{b-1}$ and $t^{1-s-h}\le Ct^b$, and we obtain
\begin{equation}\label{heatforce}
 \int_0^S t^{-s}\norm{\nabla u}{12/5}^4\,\dd t<\infty,\qquad
 t^{1-s}\norm{\nabla u}{12/5}^4\longrightarrow0 .
\end{equation}

Suppose $\vartheta_0\in H^s$. For $0<\tau\le S$ let $g^{(\tau)}$ be the projection of
$\vartheta_0$ onto $|\xi|\le\tau^{-1/2}$ and put $G^{(\tau)}=\norm{\nabla g^{(\tau)}}2$. We keep the cutoff fixed throughout $[0,\tau]$.
We test the thermal equation of the limit solution on
$[\varepsilon,\tau]$ by $\vartheta-g^{(\tau)}$ and let $\varepsilon\downarrow0$
by means of the strong weighted trace. This argument requires
$\vartheta_0\in H^s$ only for the original data.
For $e=\norm{\sqrt\rho(\vartheta-g^{(\tau)})}2^2$ this gives
\begin{align*}
 \tfrac{c_v}2e'+\kappa\int\nabla\vartheta\cdot\nabla(\vartheta-g^{(\tau)})
 ={}&-c_v\int\rho\,(u\cdot\nabla g^{(\tau)})(\vartheta-g^{(\tau)})\\
 &+\int(Q-P\vd u)(\vartheta-g^{(\tau)}).
\end{align*}
The convection term is bounded by $C\sqrt e\,\norm u\infty G^{(\tau)}$.
For the heating term we use
$$
 C\norm{\nabla u}{12/5}^2\norm{\vartheta-g^{(\tau)}}6
 \le C\norm{\nabla u}{12/5}^2(H_{\vartheta}+G^{(\tau)}).
$$
For the pressure work we write $P=R\rho+R\rho\vartheta$ and obtain the bound
$C\sqrt e\,(X+\norm\vartheta6\norm{\nabla u}3)$. By Young's inequality,
$$
 e'+cH_{\vartheta}^2\le C\big[(G^{(\tau)})^2+\norm{\nabla u}{12/5}^4\big]
       +C\sqrt e\big(\norm u\infty G^{(\tau)}+X+H_{\vartheta}\norm{\nabla u}3\big).
$$
The projection gives $e(0)+\tau \big(G^{(\tau)}\big)^2\le C k_{\vartheta_0}(\tau)^2$,
and $\int_0^\tau(\norm u\infty G^{(\tau)}+X)\,\dd t\le C\sqrt\tau(G^{(\tau)}+1)$.
Integrating from zero and bounding $\sqrt e$ by its supremum, we get
\begin{align*}
 \sup_{(0,\tau]}e+c\int_0^\tau H_{\vartheta}^2\,\dd t\le{}&
 C\Big(e(0)+\tau \big(G^{(\tau)}\big)^2+\int_0^\tau\norm{\nabla u}{12/5}^4\,\dd t\Big)\\
 &+C\sup_{(0,\tau]}\sqrt e\,\Big[\sqrt\tau(G^{(\tau)}+1)
  +\Big(\int_0^\tau H_{\vartheta}^2\Big)^{1/2}\Big(\int_0^\tau\norm{\nabla u}3^2\Big)^{1/2}\Big]
\end{align*}
by the Cauchy--Schwarz inequality. Since $\int_0^\tau\norm{\nabla u}3^2$ tends to
zero, we may absorb the term containing $H_{\vartheta}$ for small $\tau$. Thus
\begin{equation}\label{thermalcomp}
 \sup_{0<t\le\tau} e(t)+\int_0^\tau H_{\vartheta}^2\,\dd t
 \le C\left(k_{\vartheta_0}(\tau)^2+\tau+
              \int_0^\tau\norm{\nabla u}{12/5}^4\,\dd t\right).
\end{equation}
By definition \eqref{size} and estimate \eqref{heatforce}, the right
side is $o(\tau^s)$ and integrable against $\tau^{-1-s}\dd\tau$.
For the term containing $k_{\vartheta_0}$ this follows from
$\int_0^S\tau^{-1-s}\min(1,\tau|\xi|^2)\,\dd\tau\le C_s|\xi|^{2s}$.
Tonelli's theorem now gives the integral estimate in \eqref{press}.

To obtain the pointwise gradient bound, we repeat the derivation of
\eqref{uprime}, now retaining the mixed products. Since
$\norm{\sqrt\rho\,\theta\vd u}2\le C(X+H_{\vartheta}\norm{\nabla u}3)$, we get
\begin{align*}
 U_\vartheta'+cD^2&\le C\big((L_u+\norm{\nabla u}3^2)H_{\vartheta}^2+X^2+
 H_{\vartheta}(\norm{\nabla u}3 Z+\norm{\nabla u}{18/5}^3)\big),\\
 |U_\vartheta-\kappa H_{\vartheta}^2/2|&\le \kappa H_{\vartheta}^2/4+C\norm{\nabla u}{12/5}^4 .
\end{align*}
Here the diffusion error is bounded by $CL_uH_{\vartheta}^2$, and the two mixed
products arise from the pairing of $\vartheta$ with $\bD Q$. On each compact interval in $(0,T]$, $\nabla u,\nabla\vartheta$
are in $L^\infty H^1\cap H^1_tL^2$, and the material derivatives
are in $L^2_tH^1$. Thus the integral of $\vartheta Q$ is absolutely
continuous by the product rule, using $\vartheta\in L^\infty H^2$
and $\nabla u\in L^\infty L^4$. Spatial integration by parts
and time regularization justify the test on that interval.

By the bounds on $X,A$ above and interpolation,
$$
 t^{2-s}(\norm{\nabla u}3 Z+\norm{\nabla u}{18/5}^3)^2\le C\big(t^{3/2-s-h}Z^2+t^{-s-3h}\big)\in L^1(0,S)
$$
since $3/2-s-h\ge1+h$ and $s+3h\le1/2+h<1$. Hence
the mixed products multiplied by $t^{1-s}$ are integrable by the Cauchy--Schwarz inequality and the integral bound in \eqref{press}.
We multiply the inequality for $U_\vartheta$ by $t^{1-s}$. The term
arising from the derivative of the weight is bounded by
$Ct^{-s}(H_{\vartheta}^2+\norm{\nabla u}{12/5}^4)\in L^1$. We choose $\eps\downarrow0$ along a sequence with
$\eps^{1-s}H_{\vartheta}^2(\eps)\to0$, possible since $t^{-s}H_{\vartheta}^2\in L^1$.
For $\eps\le t$, integrate the weighted inequality from $\eps$ to
each point of $[\eps,t]$ and take the supremum. We obtain
$$
 \begin{aligned}
 \sup_{\eps\le r\le t}r^{1-s}H_{\vartheta}^2(r)
 &\le C\eps^{1-s}|U_\vartheta(\eps)|+o(1)\\
 &\quad+C\sup_{\eps\le r\le t}r^{1-s}H_{\vartheta}^2(r)\int_0^t(L_u+\norm{\nabla u}3^2)\,\dd r .
 \end{aligned}
$$
The $o(1)$ is uniform in $\eps$ as $t\downarrow0$ by the integrability
just proved and the correction bound in \eqref{heatforce}. For small $t$ the last term can be absorbed. Letting $\eps\downarrow0$
along the chosen sequence, we conclude that $t^{1-s}H_{\vartheta}^2(t)=o(1)$.
Since $\sqrt t\,G^{(t)}\le k_{\vartheta_0}(t)=o(t^{s/2})$,
estimate \eqref{thermalcomp} with $\tau=t$ gives
$\norm{\rho(\vartheta-g^{(t)})}2=o(t^{s/2})$ and
$\norm{\nabla(\rho(\vartheta-g^{(t)}))}2\le C(H_{\vartheta}+G^{(t)})=o(t^{(s-1)/2})$.
Interpolation gives $\rho(\vartheta-g^{(t)})\to0$ in $H^s$.
Since $g^{(t)}\to\vartheta_0$ in $H^s$ and $\rho$ is continuous in the
multiplier norm on $H^s$, the identity $P-R=R(a+\rho\vartheta)$
gives the strong pressure trace.

We now prove the density estimate in \eqref{sobtr} for the full
range $1/2<\beta\le1$.
For $3<p\le q$, $p<p_\beta$, put $\alpha_p=3/2-3/p$.
By estimate \eqref{ell} and interpolation,
$$
 \norm{\nabla(F,\omega,\vartheta)}p\le
 C t^{-(h+\alpha_p)/2}(t^{h/2}A)^{1-\alpha_p}
             (t^{(1+h)/2}(Z+B_{\vartheta}))^{\alpha_p}.
$$
Indeed, $\norm{\nabla f}p\le\norm{\nabla f}2^{1-\alpha_p}\norm{\nabla f}6^{\alpha_p}$
for $f=F,\omega,\vartheta$, and the powers of $t$ in the two factors add up to
$h(1-\alpha_p)/2+(1+h)\alpha_p/2=(h+\alpha_p)/2$.
Both weighted quantities in parentheses are in $L^2(0,T)$ by
estimate \eqref{sobweights} if $\beta<1$, and by $A\in L^2(0,T)$
and estimate \eqref{Hone} if $\beta=1$. Their product with the
indicated powers belongs to $L^2(0,T)$. The remaining factor is
square integrable exactly when $\alpha_p<\beta$, that is, $p<p_\beta$.
Applying Gronwall's inequality to equation \eqref{trans} for the
approximations, we obtain $\nabla\rho\in L^\infty_t L^p$.
By the div--curl estimate, $\nabla^2 u\in L^1_tL^p$. It follows
from estimates \eqref{grad} and \eqref{poincare} and Sobolev
embedding that $u\in L^1_tW^{2,p}$.
The transport argument of Section~\ref{sec:limit} gives
$a\in C_tW^{1,p}$.

Suppose now that $p_\beta\le q$ and set $p=p_\beta$. We prove
continuity of the density gradient in $L^p$ by a potential identity
also used in Section~\ref{obstruction}.
For $m=\rho u$, put
$$
 \psi=\Delta^{-1}\vd m,\qquad \nabla\psi=\PG m,\qquad
 W=u\cdot \nabla\psi-\CZ_{ik}(u_i m_k),
$$
where $\PG=\nabla\Delta^{-1}\vd$, $\CZ_{ik}=\partial_i\partial_k
\Delta^{-1}$ as in Section~\ref{flow}. We take the
$L^6$ representative of $\psi$. We need only the continuity and
momentum equations, the density regularity in \eqref{reg} and the
positive-time regularity of $u,\vartheta$ in Definition~\ref{class}.
On any compact positive interval,
$\rho_t=-\vd m\in L^\infty L^2$ and $m_t\in L^2L^2$, so
$\psi_t\in L^2L^6$. Taking divergence of the conservative momentum
equation yields
$$
 \Delta\big(\psi_t-F+\CZ_{ik}(u_i m_k)\big)=0 .
$$
The expression in parentheses is in $L^6+L^2$ for a.e.\ time
since $P-R=R(a+\rho \vartheta)\in L^\infty L^2$. Its average over balls
of increasing radius tends to zero, so it vanishes by the mean
value property. In particular,
$$
 \dt\psi=F+W .
$$

We now work with the smooth approximations. Differentiating this
identity gives $\dt \nabla\psi=\nabla(F+W)-(\nabla u)^\top \nabla\psi$.
For $V_\rho=\nu\nabla\rho+\rho \nabla\psi$, equation \eqref{trans} cancels the
two terms containing $\rho\nabla F$ and gives
$$
 \dt V_\rho=-\big((\nabla u)^\top+(\vd u)I\big)V_\rho
              -\rho\nabla P+\rho\nabla W .
$$
Writing $\nu\nabla\rho=V_\rho-\rho \nabla\psi$ in the pressure term and setting
$M_1=-(\nabla u)^\top-(\vd u+P/\nu)I$, we obtain
\begin{equation}\label{corrected}
 \dt V_\rho=M_1 V_\rho+(P/\nu)\rho \nabla\psi+\rho\nabla W-R\rho^2\nabla \vartheta .
\end{equation}
The bounds for $m$ in $H^\beta$ above are uniform for the approximations
(the $H^1$ bound needs only bounded $X$). Thus $\norm{\nabla\psi}p\le C$.
Differentiating the products defining $W$, we get
$$
 \partial_lW=\partial_lu\cdot\nabla\psi+u\cdot\nabla\partial_l\psi
 -\CZ_{ik}(\partial_lu_i\,m_k+u_i\,\partial_lm_k).
$$
By the $L^p$ boundedness of $\CZ_{ik}$ and $\nabla\partial_l\psi=\PG\partial_lm$, we have
\begin{equation}\label{Wgrad}
 \norm{\nabla W}p\le C\big(L_u+\norm u\infty\norm{\nabla u}p+
                           \norm u\infty^2\norm{\nabla\rho}p\big).
\end{equation}
Indeed, $\norm{\nabla m}p\le C\norm{\nabla u}p+ \norm
u\infty\norm{\nabla\rho}p$. The two terms in which a derivative falls
on $u$ are bounded together by
$C L_u(\norm{\nabla\psi}p+\norm mp)\le C L_u$.
To estimate the middle term of \eqref{Wgrad}
at $p=p_\beta$, we use
$X\le C t^{-h/2}$ and $A\le C t^{-(1+h)/2}$ from
\eqref{sobweights} or, for $\beta=1$, from boundedness of $X$ and \eqref{Hone}.
Since $1/p_\beta=(1-\beta)/2+\beta/6$, interpolation gives
$\norm{\nabla u}p\le CX^{1-\beta}A^\beta$, and with $\norm u\infty\le C\sqrt{XA}$
$$
 \norm u\infty\norm{\nabla u}p
 \le C X^{3/2-\beta} A^{1/2+\beta}
 \le C t^{-1+(\beta-1/2)/2}\in L^1(0,S).
$$

If $\beta<1$, put $\alpha=\max(0,3/2-2\beta)$. We have
$t^{\alpha/2}H_{\vartheta}\in L^2$ and $t^{(1+h)/2} B_{\vartheta}\in L^2$.
By interpolation, $\norm{\nabla \vartheta}p\le C H_{\vartheta}^{1-\beta}B_{\vartheta}^\beta$, and
$$
 H_{\vartheta}^{1-\beta}B_{\vartheta}^\beta=t^{-[\alpha(1-\beta)+\beta(1+h)]/2}
   (t^{\alpha/2}H_{\vartheta})^{1-\beta}(t^{(1+h)/2}B_{\vartheta})^\beta .
$$
The product of the last two factors is in $L^2(0,S)$. The power of $t$ is also in
$L^2(0,S)$, since
$$
 1-\alpha(1-\beta)-\beta(1+h)=h(h-\alpha)>0 .
$$
Using $\norm{\nabla\rho}p\le C(1+\norm{V_\rho}p)$ and
$\norm u\infty^2+\norm{M_1}\infty\in L^1$, we apply Gronwall's
inequality to equation \eqref{corrected} along the flow and obtain
a uniform $L^\infty_t L^p$ bound on $V_\rho$.

For $\beta=1$ we have $p=6$. Set
$f=\nabla\Delta^{-1}(\rho \vartheta)$, so $\norm f6\le C W_\vartheta$. We have
$$
 \dt f=(\kappa/c_v)\nabla \vartheta+h_{\rm rem},\quad
 h_{\rm rem}=u\cdot\nabla f-\PG(\rho \vartheta u)
        +c_v^{-1}\nabla\Delta^{-1}(Q-P\vd u).
$$
Here $\norm{h_{\rm rem}}6\le C(\norm u\infty H_{\vartheta}+A^{3/2})\in L^1$ by
Sobolev embedding and the heat source bounds used to prove estimate \eqref{ellb}.
For $\widetilde V_\rho=V_\rho+(Rc_v/\kappa)\rho^2 f$ we use
$\dt(\rho^2)=-2\rho^2\vd u$. The $\nabla \vartheta$ terms cancel and
$$
 \dt\widetilde V_\rho=M_1\widetilde V_\rho+(P/\nu)\rho \nabla\psi+\rho\nabla W
 +\frac{Rc_v}{\kappa}\rho^2\big[h_{\rm rem}-(M_1+2(\vd u)I)f\big].
$$
The last term is bounded in $L^6$ by
$C[(L_u+\norm P\infty)\norm f6+\norm{h_{\rm rem}}6]$.
Since $f$ and $\nabla\psi$ are bounded in $L^6$, we have
$\norm{\nabla\rho}6\le C(1+\norm{\widetilde V_\rho}6)$. The initial
$L^6$ bound for $\widetilde V_\rho$ is uniform by $a_0\in W^{1,6}$,
$u_0\in H^1$ and inequality \eqref{jensen}.
In estimate \eqref{Wgrad} the coefficient of
$\norm{\widetilde V_\rho}6$ is integrable. Gronwall's inequality
therefore bounds $\widetilde V_\rho$ and $V_\rho$ in $L^\infty_tL^6$
without requiring $\nabla\vartheta\in L^1_tL^6$.

Weak-* compactness gives $\nabla\rho\in L^\infty_tL^p$ for the limit.
The identities just used
hold for the limit in distributions by the conservative equations
and the product rule on positive intervals. Their right sides,
using the corrected field in the case $\beta=1$, belong to
$L^1_t L^p$. The corresponding fields have the stated initial traces
in distributions by the regularity in \eqref{reg}, $m\in C_t H^\beta$ and, for
$\beta=1$, $\rho \vartheta\in C_t L^2$. The flow argument of
Section~\ref{sec:limit} gives continuity in $L^p$ of $V_\rho$ for
$\beta<1$ and of $\widetilde V_\rho$ for $\beta=1$. Subtraction gives
$\nabla\rho\in C_t L^p$ as required. The unweighted conclusions
follow by multiplication by $1/\rho$ when $\inf\rho_0>0$.

\subsection{Additional estimates at $\beta=1$}
To verify conclusion \eqref{strong1}, the bounds on $X,W_\vartheta$, the integrability
of $A^2$, \eqref{grad} and \eqref{Hone} give the stated $H^1$ and
$H^2$ estimates except for the supremum of $t B_{\vartheta}$. To estimate this supremum, we multiply inequality \eqref{dprime} by
$t^2$. The derivative of the weight contributes $2tD^2$, and we have
$t^2 L_0 A\le Ct$ and $t^2L_0^2 A^4\le Ct A^2$. Thus
$$
 \sup_{0<t\le S}t^2(D^2+B_{\vartheta}^2)+\int_0^S t^2 N^2\,\dd t\le C ,
$$
using estimate \eqref{ellb} for $B_{\vartheta}$. The calculation holds uniformly on
the approximations. By estimate \eqref{bsix},
$t^2\norm{\nabla^2 \vartheta}6^2\le Ct^2N^2+Ct g^2$, integrable by
conditions \eqref{reg}. For $p=q$, using $\nabla\rho\in L^\infty_t L^q$
already proved and $\alpha_q=3/2-3/q$, we have
$$
 \norm{\nabla^2u}q\le C\big(g+A^{1-\alpha_q}(Z+B_{\vartheta})^{\alpha_q}\big)
$$
by the div--curl estimate. This gives the weighted $W^{2,q}$ bound
by estimate \eqref{Hone}. The lower spatial orders follow by interpolation
and Sobolev embedding.
Finally,
$$
 \begin{aligned}
 \norm{\sqrt\rho\,u_t}2&\le Y+C\sqrt A,\qquad
 \norm{\sqrt\rho\,\vartheta_t}2\le D+CA^{3/2},\\
 \norm{\nabla \vartheta_t}2&\le N+C\sqrt A\,B_{\vartheta}.
 \end{aligned}
$$
These bounds follow from $\norm u\infty\le C\sqrt A$, $\norm{\nabla
u}3\le C\sqrt A$ and the product rule. Conclusion \eqref{strong1}
follows by squaring them, integrating with the indicated time weights
and applying \eqref{oneinc} with $h=0$ and \eqref{poincare}.
This completes the proof of Corollary~\ref{sob}.

\subsection{An obstruction at the half derivative}\label{obstruction}
\begin{proof}[Proof of Theorem~\ref{halfob}]
Assume the density bounds and momentum trace in condition \eqref{halfclass}
and either of the stated integrability conditions. We use $\psi,W$
and the identity $\dt\psi=F+W$ derived in Section~\ref{pressuretrace}.
Since $\rho\ge c>0$, we may add $\nu\dt\log\rho=-\nu\vd u$ to obtain
\begin{equation}\label{logpsi}
 \dt(\psi+\nu\log\rho)=R-P+W .
\end{equation}

For vacuum at infinity, J.~Li \cite[proof of Proposition 2.6,
(2.22)--(2.23)]{Li} used the corresponding identity with unshifted
pressure to bound the density from above. We use identity \eqref{logpsi}
backwards from a positive time to bound the initial potential
from below.

We estimate $W=\sum_{i,k}[u_i,\CZ_{ik}](m_k)$ under both alternatives.
Let $(p,q)=(3,\infty)$ or $(p,q)=(6,6)$, and put $\alpha=3/p=1-3/q$. For any $r>0$, averaging on $B_r(x)$
and applying Morrey's inequality gives
$$
 \norm u\infty\le C\big(r^\alpha\norm{\nabla u}q+r^{-\alpha}\norm up\big).
$$
The local multiple of the identity in $\CZ_{ik}$ cancels in the
commutator, so that with the kernel $k_{ik}$ of $\CZ_{ik}$, $|k_{ik}(y)|\le C|y|^{-3}$,
$$
 W(x)=\sum_{i,k}\int k_{ik}(x-y)\big(u_i(x)-u_i(y)\big)m_k(y)\,\dd y .
$$
Morrey's inequality gives $|u(x)-u(y)|\le C|x-y|^\alpha\norm{\nabla u}q$, and the
contribution of $|x-y|<r$ is at most
$$
 C\norm m\infty\norm{\nabla u}q\int_0^r s^{\alpha-1}\,\dd s
 \le C r^\alpha\norm\rho\infty\norm u\infty\norm{\nabla u}q .
$$
On $|x-y|\ge r$ we bound the difference of velocities by $2\norm
u\infty$, and we use $\norm mp\le\norm\rho\infty\norm up$ and the bound
$Cr^{-3/p}$ for the $L^{p'}$ norm of the kernel, where $p'=p/(p-1)$. Thus
$$
 \norm W\infty\le C\norm\rho\infty
          \big(r^\alpha\norm{\nabla u}q+r^{-\alpha}\norm up\big)^2 .
$$
We choose $r^{2\alpha}=\norm up/\norm{\nabla u}q$ if $\nabla u\ne0$ and obtain
$\norm W\infty\le C\norm\rho\infty\norm up\norm{\nabla u}q$.
For $p=6$ we also have $\norm u6\le C\norm{\nabla u}2$, as in the
commutator bound following inequality (2.23) of J.~Li \cite{Li}.
In either case $\norm W\infty$ is integrable in time.

Fix $t_*>0$ with $\psi(t_*)\in L^\infty$. Such times exist since
$\psi\in L^\infty W^{1,6}$ on compact positive intervals by
$\nabla\psi=\PG m$ and $\norm\psi6\le C\norm m2$.
For each $0<s<t_*$ we have $u\in L^1([s,t_*];W^{1,\infty})$
under either alternative. On this interval $\psi+\nu\log\rho\in C_tL^6$
by $\psi_t\in L^2_t L^6$ and the density bounds. Moreover, $R-P$ and $W$ belong to $L^1_t L^6$ by $P-R=R(a+\rho\vartheta)$ and the
$L^6$ boundedness of $\CZ_{ik}$. We may therefore integrate
\eqref{logpsi} along $X_{s,t}$ as in Section~\ref{sec:limit}.
Since $P\ge0$, for a.e.\ $x$ we obtain
$$
 \psi(s,x)\ge -\norm{\psi(t_*)}\infty-\nu\log(C/c)
               -Rt_*-\int_0^{t_*}\norm{W(t)}\infty\,\dd t .
$$
For each fixed $s$ the flow preserves null sets in both directions.
The lower bound is independent of $s$, even if the Lipschitz
constants of the flows diverge as $s\downarrow0$.
By the Sobolev inequality,
$$
 \norm{\psi(s)-\Delta^{-1}\vd u_0}6
 \le C\norm{m(s)-u_0}2\longrightarrow0 .
$$
Passing to a subsequence as $s\downarrow0$ gives
\begin{equation}\label{potreq}
 \mathop{\rm ess\,inf}_{\R^3}\Delta^{-1}\vd u_0>-\infty .
\end{equation}

Choose $0\le\phi\in C_c^\infty(B(0,2))$ equal to one on the unit
ball. Define
$$
 f=-\sum_{j\ge1}j^{-1}\phi(2^j\cdot),\qquad v=\nabla f .
$$
The series converges absolutely in $L^6$ and its gradient series
in $L^2$, since the corresponding norms of the unweighted
summands are $O(2^{-j/2})$. The Fourier transform of the $j$-th
unweighted gradient is $i\xi\,2^{-3j}\widehat\phi(2^{-j}\xi)$.
On $|\xi|\simeq2^k$ the square root of the volume contributes
$C2^{3k/2}$. Thus for $k\ge0$ and any $N>3$ we get
$$
 2^{k/2}\norm{\Delta_k\nabla[\phi(2^j\cdot)]}2
 \le C_N 2^{3(k-j)}(1+2^{k-j})^{-N}.
$$
The kernel on the right is summable in $k-j$. Convolution with
$(1/j)_{j\ge1}$ and the low frequency $L^2$ bound prove
$v\in B^{1/2}_{2,r}$ for every $r>1$, including $r=\infty$.
The choice $r=2$ gives $v\in H^{1/2}$.

For $u_0=\delta v$ we have $\Delta^{-1}\vd u_0=\delta f$ by
uniqueness in $L^6$. On $|x|\le2^{-n}$, a.e.,
$$
 \delta f(x)\le-\delta\sum_{j=1}^n j^{-1}.
$$
Each ball has positive measure and the partial sums diverge.
This contradicts \eqref{potreq} for every $\delta>0$. Moreover, for $w\in B^{1/2}_{2,1}$,
$$
 \norm{\Delta^{-1}\vd w}\infty
 \le C\norm w2+C\sum_{k\ge0}2^{k/2}\norm{\Delta_k w}2 .
$$
The low frequencies are estimated by the Cauchy--Schwarz inequality,
since $|\xi|^{-1}\in L^2_{\rm loc}(\R^3)$. On the annuli the operator gains a
factor $2^{-k}$ and Bernstein's inequality applies. Hence $v\notin B^{1/2}_{2,1}$.

Finally, a solution in Definition~\ref{class} with $\rho_0=1$
would satisfy $1/2\le\rho\le 3/2$ on a short interval $[0,T]$ by its
uniform density trace. Since $\sqrt\rho\to1$ in $L^\infty$,
the convergence of $\sqrt\rho\,u$ in $L^2$ implies that of
$m=\sqrt\rho\,(\sqrt\rho\,u)$ to $u_0$. Moreover, the time weights in \eqref{reg} give
$$
 \int_0^T\norm{\nabla u}2\norm{\nabla u}6\,\dd t
 \le \left(\int_0^T t^{-1/2}\norm{\nabla u}2^2\,\dd t\right)^{1/2}
     \left(\int_0^T t^{1/2}\norm{\nabla u}6^2\,\dd t\right)^{1/2}<\infty .
$$
Such a solution would therefore satisfy the second alternative, which
has just been excluded.
\end{proof}

For solutions in Definition~\ref{class} we also have
$\Delta^{-1}\vd(\rho_0u_0)\in C_0(\R^3)$, even in the presence of vacuum.
Indeed, $m=\sqrt\rho\,(\sqrt\rho\,u)\in C_tL^2$, so $\psi\in C_tL^6$.
For $t>0$, $m(t)\in L^6$ and $\nabla\psi(t)=\PG m(t)$, whence
$\psi(t)\in W^{1,6}\subset C_0(\R^3)$. By the commutator estimate above
with $p=q=6$ and the bounds in \eqref{reg},
$$
 \norm F\infty+\norm W\infty
 \le C\big(g+\norm{\nabla u}2\norm{\nabla u}6\big)\in L^1(0,T).
$$
Integrating $\dt\psi=F+W$ along the flow as in Section~\ref{approxsect}, we obtain
for $0<s<t\le T$
$$
 \norm{\psi(t)\circ X_{0,t}-\psi(s)\circ X_{0,s}}\infty
 \le\int_s^t\big(\norm F\infty+\norm W\infty\big)\,\dd r .
$$
The flow has bounded displacement, so these compositions belong to
$C_0(\R^3)$ and converge uniformly as $t\downarrow0$. They also converge
in $L^6$ to $\Delta^{-1}\vd(\rho_0u_0)$ by the momentum trace and
continuity of composition on $L^6$. This identifies the uniform limit.

\subsection{An obstruction for the temperature}\label{heatobstruction}
\begin{proof}[Proof of Theorem~\ref{heatob}]
Put $J_0=(1-\Delta)^{-1}$. Its convolution kernel
$\Gamma(x)=e^{-|x|}/(4\pi|x|)$ has integral one and satisfies
$$
 \Gamma(x)\le C|x|^{-1},\qquad |\nabla\Gamma(x)|\le C|x|^{-2},\qquad
 \Gamma(x)\ge c|x|^{-1}\quad(0<|x|\le4).
$$
We split the convolutions at $|x-y|=r$ and apply H\"older's inequality. This gives
$$
 \norm{J_0f}\infty\le C(r\norm f3+r^{-1}\norm f1),\quad
 \norm{J_0f}\infty\le C(r^{1/2}\norm f2+r^{-1/2}\norm f{6/5}),
$$
and $\norm{J_0\vd h}\infty\le C(r^{1/2}\norm h6+r^{-1/2}\norm h2)$.
Optimizing in $r$, we obtain
\begin{align*}
 \norm{J_0 f}\infty&\le C\big(\norm f1\norm f3\big)^{1/2},\qquad
 \norm{J_0 f}\infty\le C\big(\norm f{6/5}\norm f2\big)^{1/2},\\
 \norm{J_0\vd h}\infty&\le C\big(\norm h2\norm h6\big)^{1/2}.
\end{align*}
Put $X=\norm{\nabla u}2$, $X_6=\norm{\nabla u}6$ and
$H_{\vartheta}=\norm{\nabla\vartheta}2$. By \eqref{reg}, $t^{-1/4}X$, $t^{1/4}X_6$ and
$t^{1/4}H_{\vartheta}$ belong to $L^2(0,T)$, hence $XX_6\in L^1(0,T)$.
Since $J_0\Delta=J_0-\mathrm{Id}$, the conservative thermal
equation gives
\begin{equation}\label{heatpot}
 c_v\partial_tJ_0(\rho\vartheta)
 =\kappa(J_0\vartheta-\vartheta)+J_0 Q
  -J_0(P\vd u)-c_vJ_0\vd(\rho\vartheta u).
\end{equation}
Denote the right side of equation \eqref{heatpot} by $G_\vartheta$.
We first show that $\norm{G_\vartheta}\infty\in L^1(0,T)$.
The first term is bounded by $2\kappa\norm\vartheta\infty$, which is
integrable by \eqref{reg}. For the second,
$\norm Q1\le CX^2$ and $\norm Q3\le CX_6^2$ give $\norm{J_0 Q}\infty\le CXX_6$.
Write $P=R\rho+R\rho\vartheta$. The embedding $H^2\subset L^\infty$
gives $\norm{J_0(\rho\vd u)}\infty\le CX$. By Plancherel's theorem,
$\norm{\vd u}2\le X$, while $|\vd u|\le\sqrt3\,|\nabla u|$ pointwise.
By H\"older's inequality,
$$
 \norm{\rho\vartheta\vd u}{6/5}\le\norm{\rho\vartheta}3 X,\qquad
 \norm{\rho\vartheta\vd u}2\le\sqrt3\,\norm{\rho\vartheta}3 X_6 .
$$
It follows that
$$
 \norm{J_0(\rho\vartheta\vd u)}\infty
 \le C\norm{\rho\vartheta}3(XX_6)^{1/2}.
$$
This is integrable since $\rho\vartheta\in L^2_tL^3$. Finally,
$$
 \norm{\rho\vartheta u}2\le C\norm{\rho\vartheta}3X,\qquad
 \norm{\rho\vartheta u}6\le CH_{\vartheta}\norm u\infty\le CH_{\vartheta}(XX_6)^{1/2},
$$
and therefore
$$
 \norm{J_0\vd(\rho\vartheta u)}\infty
 \le C\norm{\rho\vartheta}3^{1/2}(t^{-1/4}X)^{1/2}
      (t^{1/4}H_{\vartheta})^{1/2}(XX_6)^{1/4}.
$$
Each of the four factors belongs to $L^4(0,T)$.

On every $[\tau,T]$ with $\tau>0$, $\rho\vartheta\in C([\tau,T];L^2)$
and $G_\vartheta\in L^\infty(\tau,T;H^2)$. Indeed,
$Q,P\vd u\in L^\infty(\tau,T;L^2)$ and $\rho\vartheta u\in L^\infty(\tau,T;H^1)$
by Definition~\ref{class} and the multiplier bound for $\rho$ on $H^1$.
Since $H^2\subset C_0(\R^3)$, $G_\vartheta$ is strongly measurable
with values in $C_0(\R^3)$ on each $[T/n,T]$, $n\ge2$, hence on $(0,T)$.
The preceding estimates thus give $G_\vartheta\in L^1(0,T;C_0(\R^3))$.
Integrating \eqref{heatpot} in $H^2$ for $0<s<t\le T$ gives
$$
 J_0(\rho\vartheta)(t)-J_0(\rho\vartheta)(s)
 =c_v^{-1}\int_s^t G_\vartheta(r)\,\dd r .
$$
As $s\downarrow0$, the integral converges in $C_0(\R^3)$, while
$J_0(\rho\vartheta)(s)\to J_0(\rho_0\vartheta_0)$ in $H^{3/2}$ by
\eqref{reg}. Passing to the limit in distributions shows that
$J_0(\rho_0\vartheta_0)\in C_0(\R^3)$ and that the identity holds in
$C_0(\R^3)$ also for $s=0$. This proves the asserted $W^{1,1}$ regularity.

Choose $0\le\chi\in C_c^\infty(B(0,1))$ equal to one on $B(0,1/2)$.
Set $w(0)=0$ and
$$
 w(x)=\sum_{j\ge1}j^{-1}2^{2j}\chi(2^jx),\qquad x\ne0.
$$
The series converges in $L^1$. For $2^{-n-1}<|x|\le2^{-n}$, $n\ge1$,
we have $w(x)\le C\sum_{j=1}^n 4^j/j\le C4^n/n$. Thus the integral
of $w^{3/2}$ over this annulus is at most $Cn^{-3/2}$. Since $w$
vanishes for $|x|>1/2$, we have $w\in L^{3/2}$.
By scaling, for $k\ge0$ and $N>1$,
$$
 2^{-k/2}\norm{\Delta_k[2^{2j}\chi(2^j\cdot)]}2
 \le C_N2^{k-j}(1+2^{k-j})^{-N},
$$
and the low frequency block of $2^{2j}\chi(2^j\cdot)$ has $L^2$ norm
$O(2^{-j})$. Convolution with $(1/j)_{j\ge1}$ gives
$w\in B^{-1/2}_{2,r}$ for every $r>1$, including $r=\infty$.
For $|x|\le2^{-n}$ and $1\le j\le n$, we have
$\chi(2^jy)=1$ and $|x-y|\le 3\cdot2^{-j-1}$ on $|y|\le2^{-j-1}$.
Integrating over this ball, we obtain
$$
 \int\Gamma(x-y)\chi(2^jy)\,\dd y\ge c2^{-2j},
 \qquad\text{hence}\qquad
 J_0 w(x)\ge c\sum_{j=1}^n j^{-1}.
$$
Since the lower bound holds on a ball of positive measure for every $n$,
$J_0w\notin L^\infty$. Thus $\delta J_0w$ has no representative
in $C_0(\R^3)$ for any $\delta>0$. This rules out a local solution
with $\rho_0\vartheta_0=\delta w$. Since $J_0$ maps $B^{-1/2}_{2,1}$
into $B^{3/2}_{2,1}\subset C_0(\R^3)$, we also have $w\notin B^{-1/2}_{2,1}$.
\end{proof}

\section{Decay and low frequencies}\label{decaysect}
\begin{proof}[Proof of Theorem~\ref{decay}]
We apply estimate \eqref{long} from a fixed time $t_0>0$ onwards. For
the classical solutions of Huang and Li \cite[Theorem 1.1]{HL},
take $t_0=1$. The bounds on $A_2,A_3,A_4$ in (3.6) and the
energy estimate (3.9) pass to their limit solution
\cite[p.~52, immediately before (5.25)]{HL}. As in Section~\ref{est},
these give \eqref{long}, since their time weight is one for $t\ge1$.

For $t\ge t_0$, \eqref{ell} and \eqref{ellb} give uniform bounds
on $\norm{\nabla u}6$ and $B_{\vartheta}$, hence also on $\norm u\infty$ and
$\norm \vartheta\infty$. For the variables in \eqref{cons} we claim that
\begin{equation}\label{compare}
 \mathcal N^2\asymp\E\asymp\norm U2^2 .
\end{equation}
Indeed, $\norm m2\le C\norm{\sqrt\rho\,u}2$ and $\norm{d_{\rm kin}}2\le C\norm m2$,
so that $\norm U2^2\le C\E$.
The identities $u=m-au$ and $\vartheta=z-a\vartheta-d_{\rm kin}$ give
$\mathcal N\le C\norm U2$ by the uniform supremum bounds.
Finally $\E\le C\mathcal N^2$ by boundedness of the density.

We have $X(t)\to0$. Indeed, integrating the transport term in
$\partial_t\nabla u=\nabla\dot u-\nabla(u\cdot\nabla u)$ by parts,
$$
 |(X^2)'|\le C XZ+C\norm{\nabla u}3^3\le CXZ+C X^{3/2}.
$$
On $[t,t+1]$ the integral of the right side tends to zero by
estimate \eqref{long}, and so does the average of $X^2$.
Testing by $u,\vartheta$ and using the density equation gives
$$
 \E'+\mu X^2+(\mu+\lambda)\norm{\vd u}2^2+\kappa H_{\vartheta}^2
 =\int \vartheta Q-R\int \rho \vartheta^2\vd u .
$$
To justify this identity in the presence of vacuum, for $\eta>0$ we
replace $G$ by the function $G_\eta$ with $G_\eta''(r)=(r+\eta)^{-1}$
and $G_\eta(1)=G_\eta'(1)=0$. Then $0\le G_\eta\le G$ and
$$
 rG_\eta'(r)-G_\eta(r)=\int_1^r\frac{v}{v+\eta}\,\dd v
 \longrightarrow r-1,\qquad
 |rG_\eta'(r)-G_\eta(r)|\le |r-1|.
$$
Passage to the limit $\eta\downarrow0$ in the integrated density
identity is therefore justified by dominated convergence, since $a\in L^\infty_t L^2$ and $\vd u\in L^2_t L^2$
on compact intervals.
The heating term is bounded by $CH_{\vartheta}X\norm{\nabla u}3$, which can be
absorbed for all large times. Indeed, $\norm{\nabla u}3^2\le CX\to0$, and Young's inequality gives
$CH_{\vartheta}X\norm{\nabla u}3\le C\norm{\nabla u}3(X^2+H_{\vartheta}^2)$. The pressure term is bounded by
$$
 C\norm{\sqrt\rho\,\vartheta}4^2X\le CW_\vartheta^{1/2}H_{\vartheta}^{3/2}X
 \le C\E^{1/4}H_{\vartheta}^{3/2}X\le\tfrac\kappa4H_{\vartheta}^2+CX^4\E .
$$
Thus for $t\ge t_1\ge t_0$ sufficiently large,
\begin{equation}\label{diss}
 \E'+c(X^2+H_{\vartheta}^2)\le CX^4\E .
\end{equation}

We next derive a dissipation estimate for the density.
As in Section~\ref{heatobstruction} let $J_0=(1-\Delta)^{-1}$. Set
$\mathcal T_0=(-\Delta)^{1/2}J_0^{1/2}$
and $K_c=\int m\cdot\nabla J_0 a$. Then $|K_c|\le C\E$.
We insert $m_t=\La u-R\nabla(a+\rho\vartheta)-\vd(m\otimes u)$ and
$a_t=-\vd m$ and integrate by parts, using
$-\langle\nabla a,\nabla J_0a\rangle=-\norm{\mathcal T_0a}2^2$ and
$-\int m\cdot\nabla J_0\vd m=\norm{J_0^{1/2}\vd m}2^2$. This gives
\begin{align*}
 K_c'={}&-R\norm{\mathcal T_0 a}2^2
 -R\langle\rho \vartheta,\mathcal T_0^2 a\rangle
 +\langle\La u,\nabla J_0a\rangle\\
 &+\langle m\otimes u,\nabla^2 J_0a\rangle
 +\norm{J_0^{1/2}\vd m}2^2 .
\end{align*}
Since $\norm{a}3$ is bounded, the Sobolev inequality gives
$\norm{au}2+\norm{a\vartheta}2\le C(X+H_{\vartheta})$.
We also have $\norm{m\otimes u}2+\norm{d_{\rm kin}}2\le C\norm u4^2
 \le C\norm u2^{1/2}X^{3/2}\le CX$.
We apply the inequality $\norm{\mathcal T_0 f}2\le\min(\norm
f2,\norm{\nabla f}2)$ to the individual terms of $m=u+au$ and $\rho
\vartheta=\vartheta+a\vartheta$. In particular
$\norm{\mathcal T_0(\rho\vartheta)}2+\norm{J_0^{1/2}\vd m}2
 \le C(\norm{\nabla\vartheta}2+\norm{a\vartheta}2+\norm{\nabla u}2+\norm{au}2)\le C(X+H_{\vartheta})$.
The operators $\mathcal T_0$ and $J_0^{1/2}$ have symbols
$|\xi|(1+|\xi|^2)^{-1/2}$ and $(1+|\xi|^2)^{-1/2}$, so that also
$$
 |\langle\La u,\nabla J_0a\rangle|\le CX\norm{\nabla^2J_0a}2 .
$$
Since $\norm{\nabla^2 J_0 a}2\le\norm{\mathcal T_0 a}2$, Young's inequality absorbs
the factors $\norm{\mathcal T_0a}2$, and it follows that
$$
 K_c'+\tfrac R2\norm{\mathcal T_0a}2^2\le C(X^2+H_{\vartheta}^2),\qquad
 \norm{\mathcal T_0 U}2^2\le C(\norm{\mathcal T_0 a}2^2+X^2+H_{\vartheta}^2).
$$
All identities here are valid on positive compact intervals by the
solution regularity, or by first smoothing the spatial pairings.
For $\delta>0$ small and $C_1$ large set
$$
 \mathcal L_*(t)=\exp\left(-C_1\int_{t_1}^t X^4\,\dd s\right)
                    (\E+\delta K_c).
$$
Since $X^4$ is integrable, the exponential is bounded above and below by positive
constants. For $\delta$ small the bound $|K_c|\le C\E$ gives
$\E+\delta K_c\asymp\E$, and by \eqref{diss}
$$
 (\E+\delta K_c)'+(c-C\delta)(X^2+H_{\vartheta}^2)+\tfrac{\delta R}2\norm{\mathcal T_0a}2^2
 \le CX^4\E\le C_1X^4(\E+\delta K_c).
$$
This and \eqref{compare} imply
\begin{equation}\label{decenerg}
 \mathcal L_*\asymp\norm U2^2,\qquad
 \mathcal L_*'+c(\norm{\mathcal T_0 a}2^2+X^2+H_{\vartheta}^2)\le0.
\end{equation}

We use the stress $\mathbb S$ and the flux matrix $\mathbb G$ defined
in Section~\ref{large} and set $\ell=\kappa/c_v$.
The total energy density $\rho(c_v\theta+|u|^2/2)=c_v(\rho+z)$ satisfies
$$
 c_v(\rho+z)_t+\vd\big(c_v(\rho+z)u+Pu\big)=\kappa\Delta\vartheta+\vd(\mathbb Su).
$$
We subtract $c_v$ times the mass equation and divide by $c_v$. Since
$P=R+Ra+R\rho\vartheta$ and $R/c_v=\gamma-1$, the flux becomes
$zu+c_v^{-1}Pu=(\gamma-1)m+(\gamma\rho\vartheta+d_{\rm kin})u$. We also write
$\vartheta=z-a\vartheta-d_{\rm kin}$ in the diffusion term, and in the momentum equation
$u=m-au$ and $P-R=R(a+z)-Rd_{\rm kin}$. This gives
\begin{equation}\label{linear}
 \begin{aligned}
 a_t+\vd m&=0,\\
 m_t-\La m+R\nabla(a+z)&=-\vd\mathbb G_m-\La(au),\\
 z_t+(\gamma-1)\vd m-\ell\Delta z
     &=-\vd\mathbb G_z-\ell\Delta(a\vartheta+d_{\rm kin}).
 \end{aligned}
\end{equation}
In particular the second-order errors each carry two powers of
frequency. For $t\ge t_1$,
$$
 N_f(t)=\norm{\mathbb G}1+\norm{au}1+\norm{a\vartheta+d_{\rm kin}}1
      \le C(\mathcal L_*(t)+X^2).
$$
This follows from \eqref{compare}, the uniform velocity bound and
$\norm{\mathbb S u}1\le CX\norm u2$. We also have $N_f\in L^1(0,t_1)$.
Indeed, near $t=0$ inequality \eqref{poincare} bounds $\norm u2$ by
$C(1+X)$ and $\norm \vartheta2$ by $C(W_\vartheta+H_{\vartheta})$, where $H_{\vartheta}\in
L^1(0,t_1)$. Since the kinetic energy is bounded, the thermal and
kinetic fluxes are bounded by $C W_\vartheta+C\norm u\infty$.
Finally $d_{\rm kin}(t)\to d_{{\rm kin},0}$ in $L^1$ by the weighted velocity trace.
Hence system \eqref{linear} has initial value $U_0$ in distributions.

Let $\mathsf A(\xi)$ be the Fourier evolution matrix for the homogeneous
part of system \eqref{linear}. For $h\in\mathbb C^5$ and $(b,v,w)=e^{t\mathsf A(\xi)}h$, we have
$$
 b_t=-i\xi\cdot v,\quad
 v_t=-\mu|\xi|^2v-(\mu+\lambda)\xi(\xi\cdot v)-iR\xi(b+w),\quad
 w_t=-(\gamma-1)i\xi\cdot v-\ell|\xi|^2w .
$$
We multiply these equations by $R\bar b$, $\bar v$ and $c_v\bar w$, respectively, and
take real parts. By the relation $c_v(\gamma-1)=R$ the terms of first order in $\xi$
cancel, and
$$
 \tfrac12\partial_t(R|b|^2+|v|^2+c_v|w|^2)
 =-\mu|\xi|^2|v|^2-(\mu+\lambda)|\xi\cdot v|^2-\kappa|\xi|^2|w|^2 .
$$
The right side lies between $-C|\xi|^2|(b,v,w)|^2$ and zero.
Hence, for $t\ge0$,
\begin{equation}\label{sg}
 c e^{-C|\xi|^2t}|h|\le |e^{t\mathsf A(\xi)}h|\le C|h| .
\end{equation}
Duhamel's formula is justified in distributions on each frequency
ball by the initial trace and time integrability just proved. For
$0<r\le1$ it gives
\begin{equation}\label{duha}
 \norm{\widehat U(t)-e^{t\mathsf A(\xi)}\widehat U_0}{L^2(B_r)}
 \le C r^{5/2}\left(1+\int_{t_1}^t\mathcal L_*(s)\,\dd s\right),
 \qquad t\ge t_1 .
\end{equation}
Indeed, the forcing is bounded by
$C(|\xi|+|\xi|^2)N_f$ and $\int_{t_1}^\infty X^2<\infty$.

We now use the Fourier splitting method of Schonbek \cite{Sch}.
To prove equivalence \eqref{deciff}, observe that on the complement
of $B_r$ the squared symbol of $\mathcal T_0$
is at least $r^2/2$. Hence
$$
 \norm{\mathcal T_0U}2^2\ge\tfrac{r^2}2
   \big(\norm{\widehat U}2^2-\norm{\widehat U}{L^2(B_r)}^2\big).
$$
Together with the bound for $\norm{\mathcal T_0U}2$ above, \eqref{decenerg} implies
\begin{equation}\label{split}
 \mathcal L_*'+c r^2\mathcal L_*\le
 Cr^2\norm{\widehat U(t)}{L^2(B_r)}^2 .
\end{equation}
Suppose that $\mathcal B_s(U_0)<\infty$. With $c$ from \eqref{split}, fix $\Lambda_*>0$ with $c\Lambda_*>5/2$ and let
$r^2=\Lambda_*/(1+t)$ for $t$ sufficiently large. By \eqref{sg} and \eqref{duha},
$$
 \norm{\widehat U(t)}{L^2(B_r)}^2\le C r^{2s}\mathcal B_s(U_0)^2
 +Cr^5\left(1+\int_{t_1}^t\mathcal L_*(v)\,\dd v\right)^2 .
$$
Inserting this into \eqref{split} and multiplying by $(1+t)^{c\Lambda_*}$, we get
$$
 \big((1+t)^{c\Lambda_*}\mathcal L_*\big)'\le C(1+t)^{c\Lambda_*-1}\left[(1+t)^{-s}
  +(1+t)^{-5/2}\left(1+\int_{t_1}^t\mathcal L_*(v)\,\dd v\right)^2\right].
$$
The integral on the right is nondecreasing in $t$, and $c\Lambda_*>5/2\ge s$. Integrating,
we obtain
\begin{equation}\label{iter}
 \mathcal L_*(t)\le C(1+t)^{-s}
  + C(1+t)^{-5/2}\left(1+\int_{t_1}^t\mathcal L_*(v)\,\dd v\right)^2 .
\end{equation}
Since $\mathcal L_*$ is bounded, the integral in \eqref{iter} is $O(t)$, and
\eqref{iter} gives $\mathcal L_*=O(t^{-\min(s,1/2)})$. If $s>1/2$, the integral is
therefore $O(t^{1/2})$, and a second application gives the
exponent $\min(s,5/2-1)=\min(s,3/2)$. If $s>3/2$, then $\mathcal L_*$ is integrable,
and a third application gives the
exponent $\min(s,5/2)=s$. Since $\mathcal N^2\asymp\mathcal L_*$, this proves
sufficiency. Conversely, suppose that
$\mathcal L_*(t)=O(t^{-s})$ and take $t=r^{-2}$ for small $r$. By estimates \eqref{sg} and \eqref{duha}, we have
$$
 \norm{\widehat U_0}{L^2(B_r)}
 \le C r^s+C r^{5/2}
       \left(1+\int_{t_1}^{r^{-2}}(1+v)^{-s}\,\dd v\right)
 \le C_s r^s .
$$
For $s<1$ the second term is $O(r^{1/2+2s})$, for $s=1$ it
is $O(r^{5/2}(1+|\log r|))$, and for $s>1$ it is $O(r^{5/2})$.
Larger radii are covered by $U_0\in L^1+H^{-1/2}$.
This proves equivalence \eqref{deciff}. For $0<s<5/2$ we also obtain
$$
 \mathcal N(t)=o(t^{-s/2})\quad\Longleftrightarrow\quad
 \norm{\widehat U_0}{L^2(B_r)}=o(r^s)\quad(r\downarrow0).
$$
Indeed, either hypothesis implies the big-$O$ estimate already proved,
so the error in estimate \eqref{duha} is $o(r^s)$ at $r^2=\Lambda_*/(1+t)$
and at $t=r^{-2}$. The implication from right to left follows from inequality \eqref{split}
with an integrating factor, and the converse follows from \eqref{sg}.

If $U_0\in L^1$, continuity of $\widehat U_0$ gives
$$
 \lim_{r\downarrow0} r^{-3/2}\norm{\widehat U_0}{L^2(B_r)}
 = |B_1|^{1/2}|\widehat U_0(0)|.
$$
The two criteria at $s=3/2$ give the decay bound and equivalence
\eqref{little}. In particular $N_f$ is integrable on $(0,\infty)$.
For $r^2=\Lambda_*/(1+t)$ the error in estimate \eqref{duha} is therefore
$O(r^{5/2})$. If $\int U_0\ne0$, the linear part has norm at least
$c_{\Lambda_*} r^{3/2}$ on $B_r$ by estimate \eqref{sg}, giving the lower bound.

Suppose, in addition, that $\int U_0=0$ and $|x|U_0\in L^1$.
Then $\widehat U_0(\xi)=O(|\xi|)$, so $s=5/2$ applies. More precisely,
\begin{equation}\label{moment}
 \begin{aligned}
 \mathcal N(t)=o(t^{-5/4})&\quad\Longleftrightarrow\quad \mathbf M=0,\\
 \mathbf M_{ik}&=\int x_k(U_0)_i\,\dd x+
      \int_0^\infty\!\int\mathbb G_{ik}(s,x)\,\dd x\,\dd s .
 \end{aligned}
\end{equation}
For fixed $t$,
Duhamel's formula supplies a continuous representative on each
frequency ball since $U_0\in L^1$ and $N_f\in L^1(0,t)$.
As $t\to\infty$, uniformly for $0<|\xi|\le\sqrt{\Lambda_*/(1+t)}$ we have
$$
 e^{-t\mathsf A(\xi)}\widehat U(t,\xi)
     =-i(2\pi)^{-3/2}\mathbf M\xi+o(|\xi|).
$$
Indeed, $\widehat U_0$ is differentiable at zero by the moment
assumption. Set $r=\sqrt{\Lambda_*/(1+t)}$. After division by $|\xi|$, the
error from replacing the first-order flux integral by its value
at zero frequency and infinite time is at most
$$
 \int_0^t\sup_{|\zeta|\le r}
 \big| e^{-s\mathsf A(\zeta)}\widehat{\mathbb G}(s,\zeta)
                   -\widehat{\mathbb G}(s,0)\big|\,\dd s
 +C\int_t^\infty N_f(s)\,\dd s .
$$
We extend the integrand by zero for $s>t$. For each fixed $s$
with $\mathbb G(s)\in L^1$, the supremum tends to zero. Estimate \eqref{sg} bounds the integrand by $C_{\Lambda_*} N_f(s)$
for $s\le t$, so both terms vanish. The second-order terms before
division are $O_{\Lambda_*}(|\xi|^2)$ since $N_f$ is integrable.
If $\mathbf M\ne0$, the linear function $\mathbf M\xi$ has norm
$c_{\mathbf M}r^{5/2}$ in $L^2(B_r)$ with $c_{\mathbf M}>0$.
Together with estimate \eqref{sg}, this gives a matching lower bound. If
$\mathbf M=0$, the low frequency norm is $o(r^{5/2})$, and \eqref{split} with $c\Lambda_*>5/2$
gives $\mathcal L_*=o(t^{-5/2})$, as claimed.
\end{proof}

The next example proves sharpness of the range $s\le5/2$
in equivalence \eqref{deciff}.
\begin{prop}\label{opt}
For every choice of the physical parameters there are arbitrarily
small smooth data satisfying the hypotheses of Theorem~\ref{main} and
of Huang and Li \cite[Theorem 1.1]{HL}, with
$\widehat U_0=0$ on $B_1$ and
$\mathcal N(t)\asymp t^{-5/4}$ as $t\to\infty$.
\end{prop}
\begin{proof}
Take a real Schwartz function $\phi$ with Fourier support in
$2<|\xi|<3$ and $v=(\partial_2\phi,-\partial_1\phi,0)\ne0$.
For small $\eps>0$ set
$$
 \rho_0=1,\qquad u_0=\eps v,\qquad
 \theta_0=1-\eps^2 |v|^2/(2c_v).
$$
Then $\theta_0\ge1/2$ and $U_0=(0,\eps v,0)$, since
$\vartheta_0$ cancels $d_{{\rm kin},0}$ in \eqref{cons}. In particular,
$\widehat U_0$ vanishes on $B_1$ although $\int\vartheta_0<0$.
We have $\Pi_{S_0}=O(\eps)$ by \eqref{profile} and
$\mathcal D_0+\E_{\rm HL}(0)=O(\eps^2)$. Both compatibility conditions of
Huang and Li \cite[Theorem 1.1]{HL} hold with Schwartz right
sides because $\rho_0=1$. Their Proposition 5.1 gives a global
smooth solution with a fixed initial gradient bound. It satisfies
Definition~\ref{class} and agrees with ours by uniqueness.
We prove $\mathbf M_{4,3}\ne0$ in \eqref{moment}. Row four
corresponds to the third momentum component $m_3$.

The estimates of Huang and Li
\cite[Proposition 5.1, (3.6), (3.9), (3.102) and Lemma 4.2, (4.22)]{HL}
give, uniformly in $\eps$,
$$
 \sup_{t\ge0}\big(X+\norm{\nabla u}6+\norm{\vartheta}{H^2}\big)
   +\int_0^\infty X^2\,\dd t\le C,\qquad
 \sup_{t\ge0}(\norm a2+W_\vartheta)=o(1).
$$
On $[0,1]$ this follows from (4.22), since the initial norms listed
after (4.3) in \cite{HL}, including both compatibility norms, are
uniformly bounded. For $t\ge1$ the time weight equals one, and we use
the bound on $A_3$ in (3.6) for $X$ and (3.102) for $\norm{\nabla
u}6+\norm{\vartheta}{H^2}$.
The last assertion follows from (3.9) and the bound on $A_2$ in (3.6).
By \eqref{poincare}, $\sup_t\norm{\vartheta}2=o(1)$, hence also
$\sup_t\norm{\vartheta}\infty=o(1)$ by interpolation.
Thus $|\int\vartheta Q|\le C\norm{\vartheta}\infty X^2$ is absorbed
in the energy inequality for all times. Estimates \eqref{compare}
and \eqref{decenerg} hold with $t_1=0$ and uniform constants, so
$$
 \sup_{t\ge0}\mathcal L_*(t)+\int_0^\infty X^2\,\dd t
 \le C\E(0)\le C\eps^2 .
$$
Put $E_\eps=\eps^{-2}\mathcal L_*$. Since
$N_f\le C(\mathcal L_*+X^2)$ and $\widehat U_0=0$ on $B_1$,
Duhamel's formula gives, for $0<r\le1$,
$$
 \eps^{-1}\norm{\widehat U(t)}{L^2(B_r)}
 \le C\eps r^{5/2}\left(1+\int_0^t E_\eps(v)\,\dd v\right).
$$
Dividing \eqref{split} by $\eps^2$ and using $\eps\le1$, we obtain
\eqref{iter} for $E_\eps$ with $s=5/2$ and constants independent of
$\eps$. The same three iterations give $E_\eps(t)\le C(1+t)^{-5/2}$.
Consequently
$$
 \int_0^\infty N_f\,\dd t\le C\eps^2,\qquad
 \int_T^\infty\norm u2^2\,\dd t\le C\eps^2(1+T)^{-3/2}\quad(T\ge0).
$$

We claim $u/\eps\to v_L=e^{\mu t\Delta}v$ in space-time $L^2$. On any fixed ball $B_K$, Duhamel's formula and \eqref{sg}
bound $\widehat m-\eps\widehat v_L$ uniformly by $C_K\eps^2$
since $v$ is solenoidal. Moreover, $\sup_t\norm{au}1\le C\eps^2$ by \eqref{compare} and the bound on $\mathcal L_*$.
For $K\ge3$ the Fourier support of $v_L$ lies in $B_K$.
The high frequency tail of $\widehat u/\eps$ in space-time $L^2$
is at most $C/K$ by the integral bound for $X^2$. Together with
the time tail estimate and the exponential decay of $v_L$, this gives
$$
 \norm{u/\eps-v_L}{L^2((0,\infty)\times\R^3)}
 \le C_K\sqrt T\,\eps+C/K+C(1+T)^{-3/4},\qquad T\ge1 .
$$
The claim follows on letting first $\eps\downarrow0$ and then
$K,T\to\infty$.
By this strong convergence, we may replace
$\rho(u/\eps)\otimes(u/\eps)$ by $\rho v_L\otimes v_L$
in space-time $L^1$ up to an $o(1)$ error, since $\rho$ is bounded.
Moreover,
$$
 \int_0^\infty\!\int |a||v_L|^2\,\dd x\,\dd t
 \le \sup_t\norm{a(t)}2\int_0^\infty\norm{v_L}4^2\,\dd t
 \le C\eps
$$
by the energy bounds and the Fourier support of $v$.
It follows from the definition of $\mathbf M$ in \eqref{moment} that
$$
 \lim_{\eps\downarrow0}\eps^{-2}\mathbf M_{4,3}
 =\int_0^\infty\!\int
      \left((v_L)_3^2-\frac{R}{2c_v}|v_L|^2\right)\dd x\,\dd t
 =-\frac R{2c_v}\int_0^\infty\norm{v_L}2^2\,\dd t<0 .
$$
The initial first moments vanish since $\widehat U_0=0$ near zero.
The lower bound following criterion \eqref{moment} completes the proof.
\end{proof}

\section*{Acknowledgments}
Thai Duong Do thanks the Department of Mathematics at the National
University of Singapore for its hospitality during his stay as a
Visiting Senior Research Fellow. He acknowledges financial support
from the Singapore National Academy of Science (SNAS) and the
National Research Foundation (NRF), Singapore, through the SG
Academies South-East Asia Fellowship (SASEAF) Programme for the project
\emph{Math, Sobolev Space} (Grant No.~\mbox{E-146-00-0039-01}).

\section*{Declaration of generative AI and AI-assisted technologies}
During the preparation of this work, the author(s) used Claude (Anthropic)
solely to improve academic phrasing, \LaTeX\ formatting, and surface-level
consistency of notation and cross-references, as well as to flag passages that
could benefit from clearer exposition. No AI tools were used to formulate
statements, construct or verify proofs, or certify mathematical validity. All
theorems, arguments, and proofs were independently derived and checked by the
author(s), who take full responsibility for the manuscript.

\section*{Data availability}
Data sharing is not applicable to this article as no datasets were generated or analysed during the current study.

\end{document}